\documentclass{article}

\usepackage{microtype}
\usepackage{graphicx}
\usepackage{booktabs}
\usepackage{longtable}
\usepackage{array}
\usepackage{multirow}
\usepackage{xcolor}
\usepackage{placeins}
\usepackage{float}
\usepackage[hyperfootnotes=false]{hyperref}

\usepackage[preprint]{icml2027} 

\usepackage{amsmath}
\usepackage{amssymb}
\usepackage{mathtools}
\usepackage{amsthm}
\usepackage{aliascnt}
\usepackage[capitalize,noabbrev]{cleveref}
\usepackage{algorithm}
\usepackage{algorithmic}

\newcommand{\sharedtheorem}[2]{%
  \newaliascnt{#1}{theorem}\newtheorem{#1}[#1]{#2}\aliascntresetthe{#1}%
  \expandafter\def\csname #1autorefname\endcsname{#2}}
\theoremstyle{plain}
\newtheorem{theorem}{Theorem}[section]
\sharedtheorem{proposition}{Proposition}
\sharedtheorem{lemma}{Lemma}
\sharedtheorem{corollary}{Corollary}
\theoremstyle{definition}
\sharedtheorem{definition}{Definition}
\newtheorem{assumption}{Assumption}

\theoremstyle{remark}
\sharedtheorem{remark}{Remark}

\newcommand{\R}{\mathbb{R}}
\newcommand{\E}{\mathbb{E}}
\newcommand{\Prob}{\mathbb{P}}
\newcommand{\T}{\top}
\newcommand{\norm}[1]{\lVert #1\rVert}
\newcommand{\abs}[1]{\lvert #1\rvert}
\newcommand{\ip}[2]{\langle #1,#2\rangle}
\DeclareMathOperator{\dist}{dist}
\DeclareMathOperator{\dom}{dom}
\DeclareMathOperator{\range}{range}
\DeclareMathOperator*{\argmin}{argmin}
\newcommand{\fstar}{f^{*}}
\newcommand{\Xstar}{X^{*}}
\newcommand{\Lev}{\mathcal{L}_0}
\newcommand{\eps}{\varepsilon}
\newcommand{\Hbar}{\bar H}
\newcommand{\Dec}{\mathcal{D}}
\newcommand{\eF}{e_F}
\newcommand{\eJ}{e_J}
\newcommand{\ef}{e_f}
\newcommand{\mhat}{\widehat m}
\newcommand{\fhat}{\widehat f}
\newcommand{\Fhat}{\widehat F}
\newcommand{\Jhat}{\widehat J}
\newcommand{\algname}[1]{\textsf{#1}}

\newenvironment{parts}{\begin{list}{}{\setlength{\leftmargin}{0pt}\setlength{\itemindent}{1.7em}%
  \setlength{\labelwidth}{1.4em}\setlength{\labelsep}{0.3em}\setlength{\itemsep}{2pt}%
  \setlength{\parsep}{0pt}\setlength{\topsep}{3pt}}}{\end{list}}

\icmltitlerunning{Accelerated Gauss--Newton Methods}

\begin{document}

\twocolumn[
\icmltitle{Accelerated Gauss--Newton Methods: Uniform Optimality with\texorpdfstring{\\}{ }%
Inexact, Sketched and Stochastic Linearizations}

\icmlsetsymbol{equal}{*}

\begin{icmlauthorlist}
\icmlauthor{Nikita Yudin}{equal,a,b}
\icmlauthor{Alexander Gasnikov}{equal,b,c}
\end{icmlauthorlist}
\icmlaffiliation{a}{HSE University}
\icmlaffiliation{b}{MIRAI}
\icmlaffiliation{c}{Innopolis University}
\icmlcorrespondingauthor{Nikita Yudin}{nikita.yudin.math@gmail.com}

\icmlkeywords{Gauss--Newton method, prox-linear method, acceleration, lower complexity bounds,
inexact oracle, heavy tails, hidden convexity, sketching}

\vskip 0.3in
]

\printAffiliationsAndNotice{\icmlEqualContribution}

\begin{abstract}
Gauss--Newton methods minimize a composition of a convex loss with a smooth map by linearizing the
map. The plain method is optimal for stationary points and near nondegenerate solutions, where it
converges quadratically, and the accelerated method is optimal when the linearized model lies below
the objective. We show that one comparison of two objective values per iteration unites the two:
the accelerated step is taken whenever the extrapolated point is at least as good as the current
iterate, and a plain step safeguards the iteration otherwise. The resulting method inherits every
one-step guarantee of the plain method that is monotone in the objective gap, keeps the accelerated
rate, adapts to the Lipschitz constant of the Jacobian, and is within a constant factor of the lower
complexity bounds in both regimes at once. With inexact linearizations, residual errors enter the
bounds linearly and Jacobian errors through their square or a step length, so a Jacobian of fixed
accuracy suffices near a nondegenerate root. For linearizations sampled with heavy-tailed noise,
this gives a number of residual samples that matches a lower bound up to a constant factor, with
logarithmically many Jacobian batches. The analysis extends to hidden convex problems and sketched
linearizations.
\end{abstract}

\section{Introduction}
\label{sec:intro}

Many fitting problems in machine learning and scientific computing are compositions
\begin{equation}\label{eq:problem}
 \min_{x\in\R^{n}}\ f(x)=\phi\bigl(F(x)\bigr)+g(x),
\end{equation}
where $F:\R^{n}\to\R^{m}$ is a smooth map with Jacobian $J$, $\phi$ is a convex Lipschitz loss and $g$ is a
convex regularizer. Systems of nonlinear equations and nonlinear least squares in residual-norm form
($\phi=\norm{\cdot}$, $g=0$), robust regression ($\phi=\norm{\cdot}_1$), minimax problems, Bellman
equations and $\ell_1$-regularized classification all have this form. The Gauss--Newton (GN) method,
in this generality also called the prox-linear method \citep{burke1995gauss,lewis2016proximal,
drusvyatskiy2019efficiency}, keeps $\phi$ and $g$ and linearizes only $F$:
\begin{equation}\label{eq:gn-step}
\begin{split}
 x^{+}=\argmin_{z}\Bigl\{&\phi\bigl(F(x)+J(x)(z-x)\bigr)+g(z)\\
 &+\frac H2\norm{z-x}^{2}\Bigr\}.
\end{split}
\end{equation}
A step needs one \emph{linearization}, the pair $(F(x),J(x))$, which is usually the expensive part of
the computation. We therefore measure complexity by the number of linearizations.

\begin{figure*}[t]
\centering
\includegraphics[width=0.9\textwidth]{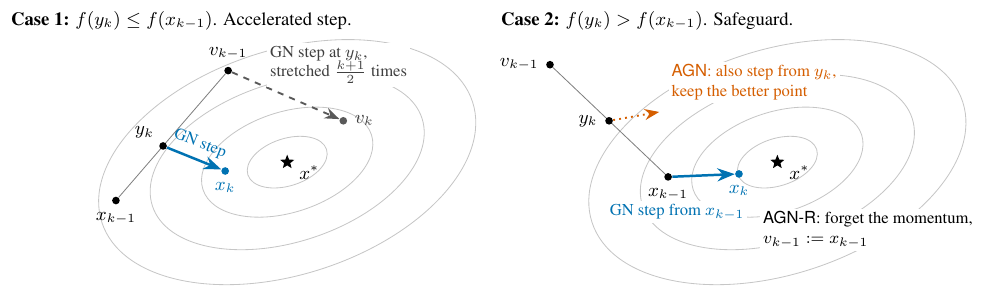}
\caption{One iteration of the proposed methods. The extrapolated point $y_k$ lies between the
iterate $x_{k-1}$ and the auxiliary point $v_{k-1}$, which carries the momentum. If $y_k$ is not
worse than $x_{k-1}$ (left), the GN step is taken from $y_k$; otherwise (right) a GN step from
$x_{k-1}$ is taken. In both cases the new iterate is at least as good as a GN step from a point that is
not worse than $x_{k-1}$.}
\label{fig:iteration}
\end{figure*}

\begin{table*}[t]
\caption{The results at a glance. Here $\eF$ and $\eJ$ bound the errors of the residual and the
Jacobian, $\kappa$ is the constant of \cref{def:leb} (for a system $F(x)=0$: a lower bound on the
singular values of the Jacobian), and $t\in(1,2]$ is the order of the finite moment of the noise.}
\label{tab:overview}
\centering\small
\renewcommand{\arraystretch}{1.1}
\begin{tabular}{@{}>{\raggedright\arraybackslash}p{0.118\textwidth}>{\raggedright\arraybackslash}p{0.262\textwidth}>{\raggedright\arraybackslash}p{0.272\textwidth}>{\raggedright\arraybackslash}p{0.265\textwidth}@{}}
\toprule
 & \textbf{Known before} & \textbf{This paper} & \textbf{Obstacle and idea}\\
\midrule
\textbf{Exact linearizations} (\cref{sec:guarantees}) &
GN: optimal for stationarity and on nondegenerate systems. Accelerated prox-linear: optimal on
convex-like problems. &
One method, \algname{AGN}, within a constant factor of the lower bounds of \cref{tab:det} (last
column: with restarts), without knowing $L$ (\cref{thm:transfer,thm:accel,thm:restart}). &
A momentum step need not descend. Comparing $f(y_k)$ with $f(x_{k-1})$ restores the one-step
bounds; acceleration needs only $f(x_k)$.\\
\midrule
\textbf{Inexact linearizations} (\cref{sec:inexact}) &
One accuracy level $\delta$ for the whole model, which accelerated methods accumulate as $O(N\delta)$
over $N$ iterations. &
$\eF$ enters linearly, $\eJ$ only squared or times a step length, necessarily so. Near a
nondegenerate root a \emph{fixed} $\eJ<\kappa/2$ suffices (\cref{thm:inexact}). &
Descent arguments leave a floor of order $\eJ^{2}/L$. A bound on the length of the inexact step
removes it (\cref{lem:nd-step}).\\
\midrule
\textbf{Sampled linearizations at a root} (\cref{sec:root}) &
Stochastic approximation: the order $\sigma_F^{2}/\eps^{2}$ asymptotically, for light tails, with one
Jacobian sample per residual sample. &
For every $t$: $O\bigl((\sigma_F/\eps)^{\frac{t}{t-1}}\log\frac1\delta\bigr)$ residual samples as
$\eps\to0$, optimal up to a constant factor, and $O(\log\frac1\eps)$ Jacobian batches
(\cref{thm:root}). &
Residual batches grow geometrically, the Jacobian batch stays fixed, and the largest batches use
the fewest blocks.\\
\midrule
\textbf{Hidden convexity} (\cref{sec:hidden}) &
Projected (sub)gradient methods: $\widetilde O(\eps^{-3})$ steps, and $\widetilde O(\eps^{-1})$ under
hidden strong convexity. &
GN with exact linearizations: $O(\eps^{-1})$, linear under hidden strong convexity, quadratic at the
end under hidden sharpness (\cref{prop:hidden}). &
The preimage of a segment in the hidden variables replaces the error-bound point of the one-step
argument.\\
\bottomrule
\end{tabular}
\end{table*}

\paragraph{Two regimes, two methods.} What is known about \eqref{eq:gn-step} depends on the regime.
Let $L$ be the Lipschitz constant of $J$, $\Delta=f(x_0)-\fstar$ the initial gap and $R$ the distance
from $x_0$ to the solution set.

\emph{Nondegenerate regime.} For a system $F(x)=0$ whose Jacobian has smallest singular value at
least $\kappa$, the GN method needs about $\frac{L\Delta}{\kappa^{2}}$ steps to come close to a root and
then converges quadratically \citep{nesterov2007modified}. No method of \emph{GN type}, that is, no
method whose iterates stay in the span of the rows of the observed Jacobians, can improve on this by
more than a constant factor \citep{yudin2026optimal}.

\emph{Convex-like regime.} If the linearized model never exceeds the objective, as for an affine
map $F$, the GN method is slow: it needs about $\frac{LR^{2}}{\eps}$ steps. Momentum repairs this.
The accelerated prox-linear method of \citet{drusvyatskiy2019efficiency} needs about
$\sqrt{LR^{2}/\eps}$ steps, which is optimal.

Each method fails in the other regime. The plain method is slow on convex-like problems. The
accelerated method has no guarantee on nondegenerate systems: its extrapolated points can increase
$f$, and in practice it loses the quadratic convergence (\cref{fig:regimes}c). Without knowing the
regime, or when it changes on the way, one has to choose.

\paragraph{This paper: one comparison is enough.} We show that the choice is unnecessary. Our
method, \algname{AGN}, uses the extrapolation of the accelerated prox-linear method and adds one
comparison of two objective values per iteration (\cref{fig:iteration}). If the extrapolated point
is not worse than the current iterate, $f(y_k)\le f(x_{k-1})$, the method takes the accelerated step
from $y_k$. Otherwise it also takes a plain GN step from $x_{k-1}$ and keeps the better of the two
points. A cheaper variant, \algname{AGN-R}, drops the momentum in the second case and uses one
linearization per iteration. Both methods estimate $L$ by backtracking.

\paragraph{Results.} \Cref{tab:overview} states our results next to what was known and names the
idea behind each of them; \cref{tab:det} gives the rates for exact linearizations. Formal proofs in
Lean~4 accompany the paper (\cref{app:lean}).

\begin{table*}[t]
\caption{Iterations that guarantee the goal with exact linearizations and a known $L$; with
backtracking, the bounds of our row hold with $2L$ in place of $L$. Every method uses one
linearization per iteration, \algname{AGN} at most two. $B$ is the diameter of $\dom g$, $\kappa$
the constant of \cref{def:leb}, and $\ell\ell$ a term of at most
$\log_2\log_2\frac{2\kappa^{2}}{L\eps}+2$. The lower bounds are for methods of GN type
\citep{yudin2026optimal}.}
\label{tab:det}
\centering\small
\renewcommand{\arraystretch}{1.36}
\begin{tabular}{@{}>{\raggedright\arraybackslash}p{3.55cm}cccc@{}}
\toprule
 & \textbf{Any problem} & \textbf{Error bound $\kappa$} & \textbf{Convex-like} & \textbf{Convex-like and sharp}\\[-5pt]
 & stationarity $\norm{G_L(x)}\le\eps$ & $f(x)-\fstar\le\eps$ & $f(x)-\fstar\le\eps$ & $f(x)-\fstar\le\eps$, \ $\fstar$ known\\
\midrule
GN (prox-linear)$^{\,a}$ & $\dfrac{2L\Delta}{\eps^{2}}$ & $\dfrac{2L\Delta}{\kappa^{2}}+\ell\ell$ & $\dfrac{LR^{2}}{2\eps}$ & $\dfrac{2L\Delta}{\kappa^{2}}+\ell\ell$\\
Accelerated prox-linear$^{\,b}$ & $O\Bigl(\dfrac{L^{2}B^{2}}{\eps^{2}}\Bigr)$ & no bound known & $\sqrt{\dfrac{2LR^{2}}{\eps}}$ & $(4+2\sqrt2)\sqrt{\dfrac{L\Delta}{\kappa^{2}}}+\ell\ell$\\
\midrule
\textbf{This paper} (\algname{AGN})$^{\,c}$ & $\dfrac{2L\Delta}{\eps^{2}}$ & $\dfrac{2L\Delta}{\kappa^{2}}+\ell\ell$ & $\sqrt{\dfrac{2LR^{2}}{\eps}}$ & $4\sqrt2\,\sqrt{\dfrac{L\Delta}{\kappa^{2}}}+\ell\ell$\\
\midrule
Lower bound & $\dfrac{L\Delta}{816\,\eps^{2}}$ & $\dfrac{L\Delta}{51\,\kappa^{2}}$ & $\sqrt{\dfrac{3LR^{2}}{32\,\eps}}-1$ & $\sqrt{\dfrac{L\Delta}{6\,\kappa^{2}}}$\\
\bottomrule
\end{tabular}

\vspace{3pt}
\parbox{\textwidth}{\raggedright\footnotesize $^{a}$\,\citet{nesterov2007modified,
drusvyatskiy2019efficiency,yudin2026optimal}. \ $^{b}$\,\citet{drusvyatskiy2019efficiency} for the
first and third columns (the latter with a constant larger than $L$); \citet{yudin2026optimal} for
the stated constants of the third column and, with restarts, of the fourth. \ $^{c}$\,\cref{thm:transfer,thm:accel,thm:restart}; the fourth column uses restarts, and \algname{AGN-R} attains the
first two columns with one linearization per iteration. The lower bound of the second column holds
already for nondegenerate systems, that of the fourth is for the accuracy $\eps=\Delta/7$.}
\end{table*}

\paragraph{Related work.} Safeguards that compare an extrapolated point with a plain step are
classical for proximal gradient methods \citep{beck2009fast,li2015accelerated}. New here is what the
comparison transfers: the whole one-step theory of the GN method, including its quadratic
convergence. \Cref{app:related} gives a detailed comparison.

\section{The Gauss--Newton Step and Two Problem Classes}
\label{sec:setting}

Norms are Euclidean for vectors and spectral for matrices. We write $\fstar=\inf f$,
$\Xstar=\argmin f$, $\Delta=f(x_0)-\fstar$ and $R=\dist(x_0,\Xstar)$, and we call
$\{x\in\dom g:\ f(x)\le f(x_0)\}$ the \emph{level set} of $x_0$ (all notation: \cref{tab:notation}).

\begin{assumption}[Composite objective]\label{ass:standing}
The loss $\phi:\R^m\to\R$ is convex and $1$-Lipschitz: $|\phi(p)-\phi(q)|\le\norm{p-q}$ for all
$p,q\in\R^m$. The function $g:\R^n\to\R\cup\{+\infty\}$ is proper, closed and convex, and
$\fstar>-\infty$. There exist $L>0$ and an open convex set $U\supset\dom g$ on which $F$ is
differentiable with an $L$-Lipschitz Jacobian $J=DF$: $\norm{J(x)-J(y)}\le L\norm{x-y}$ for all
$x,y\in U$.
\end{assumption}

For an $\ell$-Lipschitz loss, $L$ is replaced by $\ell L$ below, and the errors of
\cref{sec:inexact} are multiplied by $\ell$.

\begin{definition}[Linearization and Gauss--Newton step]\label{def:linearization}
For $y\in\dom g$, the \emph{linearization} is the pair $(F(y),J(y))$. Its \emph{model} and
\emph{step}, for $H>0$, are
\begin{align}
 m_y(z)&=\phi\bigl(F(y)+J(y)(z-y)\bigr)+g(z),\label{eq:model}\\
 T_H(y)&=\argmin_{z\in\dom g}\Bigl\{m_y(z)+\tfrac H2\norm{z-y}^{2}\Bigr\}.\label{eq:step}
\end{align}
\end{definition}

The model is convex, coincides with $f$ at $y$, and is accurate to second order,
\begin{equation}\label{eq:model-accuracy}
 \bigl|f(z)-m_y(z)\bigr|\le\frac L2\norm{z-y}^{2}\qquad\text{for all }z\in\dom g,
\end{equation}
so for $H\ge L$ the step minimizes an upper bound on $f$.

\begin{definition}[Stationarity and gradient mapping]\label{def:stationarity}
A point $y\in\dom g$ is \emph{stationary} if it minimizes its own model: $m_y(y)\le m_y(z)$ for all
$z\in\dom g$. For each $H>0$ the \emph{gradient mapping} is
\[
 G_H(y)=H\bigl(y-T_H(y)\bigr),
\]
and $y$ is \emph{$\eps$-stationary at curvature $H$} if $\norm{G_H(y)}\le\eps$.
\end{definition}

A point is stationary exactly when $G_H(y)=0$ for some, and then for every, $H>0$.

\paragraph{Unknown $L$: accepted steps.} All our methods accept a step $z=T_H(y)$ only if it passes
the test
\begin{equation*}
 f(z)\le m_y(z)+\frac H2\norm{z-y}^{2}.\tag{T}\label{eq:test}
\end{equation*}
By \eqref{eq:model-accuracy} the test holds whenever $H\ge L$. Backtracking starts from half of the
last accepted curvature and doubles it until \eqref{eq:test} holds, so the curvature can grow and
shrink, and every accepted value is at most $\max\{H_0,2L\}$. In the main text we assume
$H_0\le2L$, so that \emph{all accepted curvatures are at most $2L$} (general statements:
\cref{app:facts}).

\paragraph{Two problem classes.} The two regimes of the introduction correspond to two properties
of the linearized model.

\begin{definition}[Convex-like problem]\label{def:minorizing}
The model is \emph{minorizing}, and the problem \emph{convex-like}, if
\begin{equation}\label{eq:minorizing}
 \forall y,z\in\dom g,\qquad m_y(z)\le f(z).
\end{equation}
\end{definition}

In words: every linearization gives a global lower model of the objective, as a tangent plane does
for a convex function. Then $f$ is convex (\cref{lem:pair}). Examples are affine maps $F$, and
coordinatewise nondecreasing losses $\phi$ of maps with convex components $F_i$: minimax problems
$\max_iF_i(x)$, convex inequalities, and regularized empirical risks written as
$\max\{F(x),0\}+g(x)$ with a positive convex $F$.

\begin{definition}[Error bound]\label{def:leb}
The problem satisfies the \emph{error bound with constant $\kappa>0$} if for every $u\in\dom g$
with $f(u)\le f(x_0)$ there is a point $w\in\dom g$ such that
\begin{equation}\label{eq:leb}
 m_u(w)\le\fstar\qquad\text{and}\qquad\norm{w-u}\le\frac{f(u)-\fstar}{\kappa}.
\end{equation}
\end{definition}

In words: the linearization at $u$ predicts a point of optimal value at a distance proportional to
the current gap. Two classes satisfy the definition (\cref{lem:leb-examples}).

\begin{figure}[h]
\centering
\includegraphics[width=0.84\columnwidth]{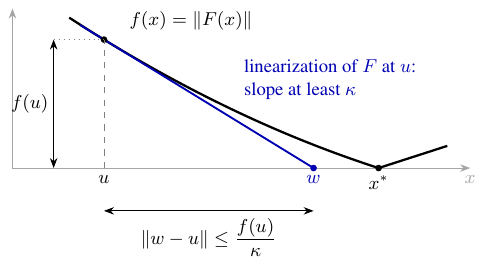}
\caption{What $\kappa$ measures, for one equation $F(x)=0$. The linearization at $u$ vanishes at the
Newton point $w$, at the distance $f(u)$ divided by the slope.}
\label{fig:kappa}
\end{figure}

\emph{Nondegenerate systems.} Let $g=0$ and $\phi=\norm\cdot$, so that the problem is the system
$F(x)=0$. We call it nondegenerate with constant $\kappa$ if $J(u)J(u)^{\T}\succeq\kappa^{2}I$ on the
level set of $x_0$, that is, if all singular values of the Jacobian are at least $\kappa$ there.
Then $\fstar=0$, and $w$ is the Newton point $u-J(u)^{+}F(u)$, the root of the linearization
(\cref{fig:kappa}).

\emph{Sharp convex-like problems.} If the model is minorizing and
$f(x)-\fstar\ge\kappa\dist(x,\Xstar)$ on the level set of $x_0$, then $w$ is the minimizer nearest
to $u$.

\paragraph{Why $\kappa$ gives two phases.} The model is convex, so on the segment from $u$ to $w$ it
interpolates between $f(u)$ and a value of at most $\fstar$, while the quadratic term of the step
charges the squared length of the move. An accepted step $z$ with curvature $H$ therefore satisfies
\begin{equation}\label{eq:leb-step}
\begin{split}
 f(z)-\fstar\le\min_{0\le t\le1}\Bigl\{&(1-t)\bigl(f(u)-\fstar\bigr)\\
 &+\frac{Ht^{2}}{2\kappa^{2}}\bigl(f(u)-\fstar\bigr)^{2}\Bigr\}.
\end{split}
\end{equation}
Far from the solution, where $H(f(u)-\fstar)>\kappa^{2}$, the best move is short ($t<1$) and the
gap decreases by at least the fixed amount $\frac{\kappa^{2}}{2H}$; this phase lasts at most
$\frac{2H\Delta}{\kappa^{2}}$ steps. Close to the solution the full move $t=1$ is best, and the gap
is squared up to the factor $\frac{H}{2\kappa^{2}}$. The ratio $L\Delta/\kappa^{2}$ thus plays the role
of a condition number, and it is this number that appears in \cref{tab:det}.

\section{Accelerated Gauss--Newton Methods}
\label{sec:method}

The accelerated methods keep two sequences. The iterates $x_k$ carry the objective values, and the
auxiliary points $v_k$ carry the momentum. With the weights $a_k=\frac{2}{k+1}$, the GN step is
taken from the \emph{extrapolated point} $y_k=(1-a_k)\,x_{k-1}+a_k\,v_{k-1}$, as in the accelerated
prox-linear method of \citet{drusvyatskiy2019efficiency}. The auxiliary point moves by the
\emph{momentum step}
\begin{multline}\label{eq:aux}
 V_{M,a}(y,v)=\argmin_{w}\Bigl\{\phi\bigl(F(y)+aJ(y)(w-v)\bigr)\\
 +a\,g(w)+\frac{Ma^{2}}{2}\norm{w-v}^{2}\Bigr\},
\end{multline}
which uses the linearization at $y$ a second time. For $g=0$ it has the closed form
$V_{M,a}(y,v)=v+\frac1a\bigl(T_M(y)-y\bigr)$: the auxiliary point takes the GN direction computed at
$y$, stretched by the factor $\frac1a=\frac{k+1}{2}$. These long steps make the method fast on
convex-like problems and can make it overshoot elsewhere.

\begin{algorithm}[ht]
\caption{\algname{AGN}: accelerated Gauss--Newton method}
\label{alg:agn}
\begin{algorithmic}[1]
\STATE {\bfseries Input:} $x_0\in\dom g$, $H_0>0$. Set $v_0=x_0$, $M_0=0$.
\FOR{$k=1,2,\dots$}
\STATE $a_k=\frac{2}{k+1}$, \ $y_k=(1-a_k)x_{k-1}+a_kv_{k-1}$
\STATE linearize at $y_k$: compute $F(y_k)$ and $J(y_k)$
\STATE backtrack from $\frac12H_{k-1}$: find $H_k$ such that $z_k=T_{H_k}(y_k)$ passes \eqref{eq:test}
\STATE $M_k=\max\{M_{k-1},H_k\}$, \ $v_k=V_{M_k,a_k}(y_k,v_{k-1})$
\IF{$f(y_k)\le f(x_{k-1})$}
\STATE $x_k=z_k$
\ELSE
\STATE linearize at $x_{k-1}$, backtrack from $\frac12H_k$: $w_k=T_{H'}(x_{k-1})$ passes \eqref{eq:test}
\STATE $x_k=$ the better of $z_k$ and $w_k$
\ENDIF
\ENDFOR
\end{algorithmic}
\end{algorithm}

\begin{algorithm}[ht]
\caption{\algname{AGN-R}: the restart variant}
\label{alg:agnr}
\begin{algorithmic}[1]
\STATE {\bfseries Input:} $x_0\in\dom g$, $H_0>0$. Set $v_0=x_0$, $M_0=0$, $k=0$.
\FOR{$i=1,2,\dots$}
\STATE $k\gets k+1$, \ $a_k=\frac2{k+1}$, \ $y=(1-a_k)x_{i-1}+a_kv_{i-1}$
\STATE compute the residual $F(y)$
\IF{$f(y)>f(x_{i-1})$}
\STATE restart: $k\gets1$, \ $a_k=1$, \ $y=v_{i-1}=x_{i-1}$, \ $M_{i-1}=0$
\ENDIF
\STATE compute $J(y)$; backtrack from $\frac12H_{i-1}$: $H_i$ and $x_i=T_{H_i}(y)$
\STATE $M_i=\max\{M_{i-1},H_i\}$, \ $v_i=V_{M_i,a_k}(y,v_{i-1})$
\ENDFOR
\end{algorithmic}
\end{algorithm}

\paragraph{\Cref{alg:agn}: compare, then safeguard.} The method needs $F(y_k)$ for its
linearization anyway, so the comparison in line~7 is free. If it succeeds, the iteration is that of
the accelerated prox-linear method. If it fails, a second linearization gives a plain GN step from
$x_{k-1}$, and the better of the two points is kept.

\paragraph{\Cref{alg:agnr}: compare, then restart.} The method looks at the residual at the
extrapolated point before it computes a Jacobian. If the point is worse than the current iterate,
the momentum is dropped and the iteration is a plain GN step. Each iteration therefore uses exactly
one Jacobian.

\paragraph{Two curvatures.} The GN step uses the curvature $H_k$ found by backtracking, which
follows the local behavior of the Jacobian and may decrease. The momentum step uses the largest
accepted curvature $M_k$, which never decreases. Backtracking costs one residual evaluation per
trial, about two trials per iteration on average (\cref{lem:backtracking}); for systems both
updates share one factorization (\cref{app:implementation}).

\section{Guarantees with Exact Linearizations}
\label{sec:guarantees}

Throughout this section \cref{ass:standing} holds, linearizations are exact and $H_0\le2L$, so that
all accepted curvatures are at most $2L$. In iteration $k$ we denote by $u_k$ the base of a GN step
whose value bounds $f(x_k)$ from above: $u_k=y_k$ if the comparison succeeded and $u_k=x_{k-1}$
otherwise. In both cases
\begin{equation}\label{eq:not-worse}
 f(u_k)\le f(x_{k-1}),
\end{equation}
and this single property drives the first theorem. In iteration bounds, $\log_2\log_2 b$ denotes the
nonnegative count $\log_2(\max\{1,\log_2 b\})$ for $b>0$.

\begin{figure*}[t]
\centering
\includegraphics[width=\textwidth]{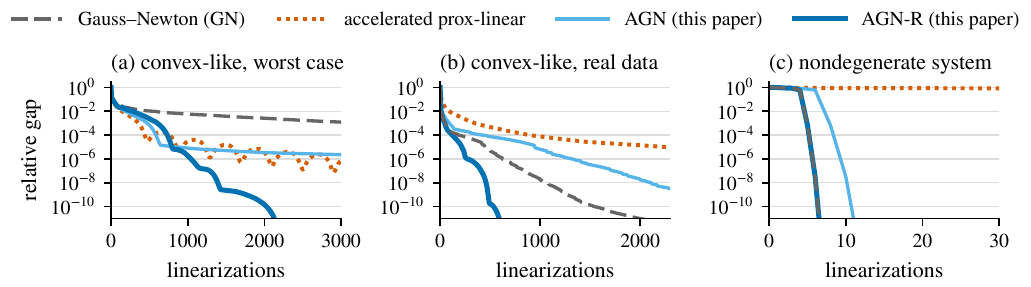}
\caption{The two regimes: relative gap $(f(x)-\fstar)/(f(x_0)-\fstar)$ against linearizations.
(a) Nesterov's worst-case convex function, a convex-like problem: GN is slow, the accelerated
methods are fast. (b) $\ell_1$-regularized logistic regression (WDBC data): the restart variant is
the fastest. (c) Soft Bellman equations, a nondegenerate system: GN converges quadratically, our
methods keep this speed, the accelerated prox-linear method does not.}
\label{fig:regimes}
\end{figure*}

\subsection{Never worse than Gauss--Newton}

\begin{theorem}[Transfer]\label{thm:transfer}
The iterates of \cref{alg:agn,alg:agnr} have the following properties.
\begin{parts}
\item[(a)] \emph{Transfer principle.} Let $\Gamma$ be a nondecreasing function such that every
accepted GN step $z=T_H(u)$ with $H\le2L$ from a point $u$ with $f(u)\le f(x_0)$ satisfies
$f(z)-\fstar\le\Gamma\bigl(f(u)-\fstar\bigr)$. Then for all $k\ge1$
\begin{equation*}
 f(x_k)-\fstar\le\Gamma\bigl(f(x_{k-1})-\fstar\bigr).
\end{equation*}
\item[(b)] \emph{Stationarity.} For every $N\ge1$,
\begin{equation*}
 \min_{1\le k\le N}\norm{G_{2L}(u_k)}^{2}\le\frac{4L\Delta}{N}.
\end{equation*}
\item[(c)] \emph{Error bound.} Under the error bound with constant $\kappa$, we have
$f(x_N)-\fstar\le\eps$ for all
\begin{equation*}
 N\ \ge\ \frac{4L\Delta}{\kappa^{2}}+\log_2\log_2\frac{\kappa^{2}}{L\eps}+1 ,
\end{equation*}
and the convergence is quadratic at the end: once $2L\bigl(f(x_k)-\fstar\bigr)<\kappa^{2}$,
\begin{equation*}
 f(x_{k+1})-\fstar\le\frac{L}{\kappa^{2}}\bigl(f(x_k)-\fstar\bigr)^{2}.
\end{equation*}
\end{parts}
\end{theorem}

\paragraph{Why it is true.} Part (a) takes one line. The point $x_k$ is at least as good as an
accepted GN step from $u_k$, so its gap is at most $\Gamma$ of the gap of $u_k$, and by
\eqref{eq:not-worse} and the monotonicity of $\Gamma$ this is at most $\Gamma$ of the gap of
$x_{k-1}$. The plain method is thus analyzed once, by any argument that ends with a monotone
function of the gap, and both accelerated methods inherit the result. Part (c) is the instance
\eqref{eq:leb-step}, and part (b) holds because every iteration decreases $f$ by at least the
decrease that the model predicts at $u_k$.

\paragraph{What it gives.} For a nondegenerate system, part (c) is the classical two-phase behavior
of the GN method \citep{nesterov2007modified}, now for an accelerated method that does not know
$L$; the accelerated prox-linear method has no such bound (\cref{fig:regimes}c).
Polyak--{\L}ojasiewicz conditions transfer too (\cref{thm:transfer-general}).

\subsection{Faster on convex-like problems}

\begin{theorem}[Accelerated rate]\label{thm:accel}
Let the model be minorizing and let $x^{*}$ be the point of $\Xstar$ closest to $x_0$. After $K$ iterations of
\cref{alg:agn},
\begin{equation}\label{eq:accel}
 f(x_K)-\fstar\le\frac{2M_K\norm{x_0-x^{*}}^{2}}{(K+1)^{2}}\le\frac{4LR^{2}}{(K+1)^{2}},
\end{equation}
where $M_K\le2L$ is the largest curvature accepted so far.
\end{theorem}

\paragraph{What is new in the proof.} The proof is the potential argument of
\citet{drusvyatskiy2019efficiency} applied to
\begin{equation*}
 P_k=\frac{f(x_k)-\fstar}{M_ka_k^{2}}+\frac12\norm{v_k-x^{*}}^{2},
\end{equation*}
which does not increase along the iterations. Two points are new. First, dividing by the running
maximum $M_k$ makes the potential telescope although the curvature $H_k$ of the GN step may
decrease. Second, the comparison replaces $z_k$ by a point that is at least as good, and $P_k$
depends on $x_k$ only through $f(x_k)$, so the safeguard costs nothing in the analysis, and at most
a second linearization per iteration in practice. Without the minorizing property
\eqref{eq:accel} holds with an additional term that measures the nonconvexity
(\cref{thm:accel-general}); stationarity is then covered by \cref{thm:transfer}(b).

\subsection{Sharp convex-like problems and restarts}

If the model is minorizing and $f(x)-\fstar\ge\kappa\dist(x,\Xstar)$, then
$R\le\Delta/\kappa$, and \eqref{eq:accel} shows that about $4\sqrt{L\Delta}/\kappa$ iterations
divide the gap by four. When $\fstar$ is known, for instance $\fstar=0$ for a consistent system,
this can be repeated. The \emph{quarter-restart} method runs \cref{alg:agn} without the comparison
from a point $\hat x$ until the gap has dropped to a quarter of its value at $\hat x$, and then
restarts from the current iterate with fresh momentum.

\begin{theorem}[Quarter restarts]\label{thm:restart}
Let the model be minorizing, let $f(x)-\fstar\ge\kappa\dist(x,\Xstar)$ on the level set of $x_0$, and
let $\fstar$ be known. The quarter-restart method reaches $f(x)-\fstar\le\eps$ after at most
\begin{equation*}
 8\sqrt{\frac{L\Delta}{\kappa^{2}}}+\log_2\log_2\frac{\kappa^{2}}{L\eps}
\end{equation*}
iterations with one linearization each. If $L$ is known and used as the curvature, the first term
is $4\sqrt2\sqrt{L\Delta/\kappa^{2}}$.
\end{theorem}

The stages before the quadratic phase have lengths that halve from stage to stage, which gives the
first term; afterwards every stage is a single GN step. A decrease by a general factor $q$ gives
the constant $\sqrt{2/q}\,/(1-\sqrt q)$ in place of $4\sqrt2$, which is minimal at $q=\frac14$;
halving gives $4+2\sqrt2$.

\paragraph{Uniform optimality.} With a known $L$, the leading linearization counts of \algname{AGN}
are within the factors $3264$, $204$ and $9.3$ of the lower bounds for stationarity, for
nondegenerate systems and, as $\eps\to0$, for convex-like problems; the quarter-restart method is
within the factor $13.9$ on sharp convex-like problems (\cref{cor:uniform}). The factors are crude
because the lower bounds have small constants. What matters is that \emph{one} method is within a
constant factor of the first three lower bounds at once. On nondegenerate systems no method of GN
type beats the GN method by more than a constant: acceleration there cannot gain, it must only not
lose, and this is what the transfer principle guarantees.

\section{How Accurate Must a Linearization Be?}
\label{sec:inexact}

Residuals and Jacobians often come from numerical integration, from samples, or from a sketch.

\begin{definition}[Inexact linearization]\label{def:inexact-linearization}
At every queried $u\in\dom g$, an inexact linearization returns $(\Fhat(u),\Jhat(u))$ with
\begin{equation}\label{eq:errors}
 \norm{\Fhat(u)-F(u)}\le\eF,\qquad \norm{\Jhat(u)-J(u)}\le\eJ .
\end{equation}
For all feasible $z$, the measured model and value are
\begin{align*}
 \mhat_u(z)&=\phi\bigl(\Fhat(u)+\Jhat(u)(z-u)\bigr)+g(z),\\
 \fhat(u)&=\mhat_u(u).
\end{align*}
\end{definition}

The methods use the measured model in their steps and the measured values in their comparisons.
We state the result for the fixed curvature $2L$; the adaptive version also covers inexact
solutions of the subproblems (\cref{thm:inexact-adaptive}).

\begin{theorem}[Inexact linearizations]\label{thm:inexact}
Let \cref{ass:standing} hold, and run \cref{alg:agn} or \cref{alg:agnr} with the fixed curvature
$2L$ and inexact linearizations \eqref{eq:errors}.
\begin{parts}
\item[(a)] \emph{Stationarity.} For every $N\ge1$,
\begin{equation*}
 \min_{1\le k\le N}\norm{G_{2L}(u_k)}^{2}\le\frac{8L\Delta}{N}+48L\,\eF+8\,\eJ^{2}.
\end{equation*}
\item[(b)] \emph{Error bound.} If \eqref{eq:leb} holds at $u$, the step $z$ from $u$ satisfies, for
every $t\in[0,1]$,
\begin{equation*}
\begin{split}
 f(z)-\fstar\le{}&\Bigl(1-t+t\,\frac{\eJ}{\kappa}\Bigr)\bigl(f(u)-\fstar\bigr)\\
 &+\frac{Lt^{2}}{\kappa^{2}}\bigl(f(u)-\fstar\bigr)^{2}+2\eF+\frac{\eJ^{2}}{2L}.
\end{split}
\end{equation*}
For a system with $\phi=\norm\cdot$, $g=0$ and $J(u)J(u)^\T\succeq\kappa^2 I$ and
$\kappa>\eJ$, moreover,
\begin{equation}\label{eq:nd-local}
\begin{split}
 \norm{F(z)}\le{}&\eF+\frac{\eJ}{\kappa-\eJ}\bigl(\norm{F(u)}+\eF\bigr)\\
 &+\frac{L}{(\kappa-\eJ)^{2}}\bigl(\norm{F(u)}+\eF\bigr)^{2}.
\end{split}
\end{equation}
\item[(c)] \emph{Convex-like problems.} Let the model be minorizing and let $B$ bound the distances
$\norm{v_k-x^{*}}$. After $K$ iterations of \cref{alg:agn},
\begin{equation*}
\begin{split}
 f(x_K)-\fstar\le{}&\frac{4LR^{2}}{(K+1)^{2}}+\frac{K+3}{3}\Bigl(4\eF+\frac{\eJ^{2}}{2L}\Bigr)\\
 &+\frac98\,\eJ B .
\end{split}
\end{equation*}
\end{parts}
\end{theorem}

\paragraph{Reading the theorem.} A residual error \emph{shifts} the model by a constant, so $\eF$
enters every bound linearly. A Jacobian error \emph{tilts} the model, by $\eJ$ times the length of
the step, so $\eJ$ appears either squared, when the quadratic term of the step absorbs the tilt, or
multiplied by a distance. Three consequences follow (constants: \cref{tab:accuracy}).

\emph{Stationarity.} For $\norm{G_{2L}}\le\eps$ the residual must be accurate to order $\eps^{2}/L$,
the Jacobian only to order $\eps$.

\emph{Near a nondegenerate root.} In \eqref{eq:nd-local} the Jacobian error multiplies the current
residual. A fixed $\eJ<\kappa/2$ therefore turns the quadratic convergence into a linear one and
leaves no floor: the final accuracy is determined by $\eF$ alone. Descent alone gives the floor of
order $\eJ^{2}/L$ seen in the first bound of (b); it is removed by a bound on the length of the
inexact step, $\norm{z-u}\le(\norm{F(u)}+\eF)/(\kappa-\eJ)$ (\cref{lem:nd-step}).

\emph{Acceleration.} In (c) the residual errors add up over the iterations, as for every
accelerated method with an inexact oracle \citep{devolder2014first}. The first-order effect of the
Jacobian error does not add up.

\paragraph{These accuracies are necessary.} The orders $\eF\sim\eps^{2}/L$ and $\eJ\sim\eps$ for
stationarity, and $\eF\sim\eps$ at a root, cannot be improved (\cref{prop:necessary}): residuals of
error $\eF$ cannot tell certain pairs of one-dimensional systems apart, and a Jacobian error $\eJ$
can keep every method of GN type at a point with $\norm{G_M}\ge\eJ$.

\paragraph{Relative errors and sketching.} If the errors are proportional to the measured quantity,
the floors disappear at a root (\cref{cor:relative}). A sketched linearization $(SF,SJ)$ with a
subspace embedding $S$ of distortion $\eta$ is an example: its steps satisfy the bounds of the exact
step up to the factor $\frac{1+\eta}{1-\eta}$, so the convergence at a root stays quadratic, while
for $\fstar>0$ a floor of order $\eta\fstar$ remains (\cref{app:sketch}).

\section{Sampled Linearizations and Hidden Convexity}
\label{sec:stochastic}

Let $F=\E_\zeta F(\cdot,\zeta)$ and $J=\E_\zeta J(\cdot,\zeta)$, and let a linearization be estimated
from independent samples of the residual and of the Jacobian. We assume only a moment of order
$t\in(1,2]$:
\begin{equation}\label{eq:moments}
\begin{split}
 \E\norm{F(x,\zeta)-F(x)}^{t}&\le\sigma_F^{t},\\
 \E\norm{J(x,\zeta)-J(x)}_{\rm F}^{t}&\le\sigma_J^{t}.
\end{split}
\end{equation}
For $t=2$ this is a bounded variance, and $t<2$ allows heavy tails. A \emph{median-of-means}
estimate from $k$ blocks of $b$ samples has error at most $6\cdot8^{1/t}\sigma\,b^{-(1-1/t)}$ with
probability at least $1-2^{-k/2}$ (\cref{lem:mom}). An accuracy $e$ thus costs of the order of
\begin{equation}\label{eq:price}
 \Bigl(\frac{\sigma}{e}\Bigr)^{\frac{t}{t-1}}\ \text{samples},\qquad\text{that is }\frac{\sigma^{2}}{e^{2}}\text{ for }t=2,
\end{equation}
and the accuracies of \cref{sec:inexact} translate directly into batch sizes. For stationary points
and $t=2$ this gives the sample counts of mini-batch stochastic GN methods
\citep{trandinh2020stochastic}; we add heavy tails and high probability (\cref{prop:batch}).

\subsection{Roots of nondegenerate systems: an optimal method}
\label{sec:root}

Near a nondegenerate root the situation is better, because \eqref{eq:nd-local} applies: the
residual accuracy only has to follow the current residual, and the Jacobian accuracy may stay
fixed. Consider the GN method with curvature $2L$ and the following schedule. The Jacobian is
estimated to the accuracy $\frac{\kappa}{10}$. The residual is estimated to the accuracy
$\frac{\kappa^{2}}{200L}$ until the guaranteed bound on $\norm{F(x_k)}$ has dropped to
$\frac{\kappa^{2}}{12L}$, and afterwards to $\frac1{16}$ of this bound, which halves in every
iteration. All estimates are medians of means (\cref{app:root}).

\begin{theorem}[Sampled linearizations at a root]\label{thm:root}
Let $g=0$ and $\phi=\norm\cdot$, let $J$ be $L$-Lipschitz with $J(u)J(u)^\T\succeq\kappa^2 I$ throughout the level set of $x_0$, and let \eqref{eq:moments} hold. Supply the schedule with $\Delta=\norm{F(x_0)}$. For every $\eps>0$ and
$\delta\in(0,\frac12)$, with probability at least
$1-\delta$ the method above reaches $\norm{F(x)}\le\eps$ after
\begin{equation*}
 N\le\frac{16}{3}\cdot\frac{L\Delta}{\kappa^{2}}+\log_2\frac{\kappa^{2}}{12L\eps}+4
\end{equation*}
linearizations (the logarithm counts as $0$ if it is negative), and the numbers $n_F$ and $n_J$ of
residual and Jacobian samples that it uses satisfy
\begin{align*}
 n_F&\le c\,\log\frac{1}{\delta}\,\Bigl(\frac{c\,\sigma_F}{\eps}\Bigr)^{\frac{t}{t-1}}\\
 &\quad+c\,\log\frac{N}{\delta}\,\biggl[\frac{L\Delta}{\kappa^{2}}\Bigl(\frac{c\,\sigma_FL}{\kappa^{2}}\Bigr)^{\frac{t}{t-1}}+N\biggr],\\
 n_J&\le c\,\log\frac{N}{\delta}\;N\,\biggl[\Bigl(\frac{c\,\sigma_J}{\kappa}\Bigr)^{\frac{t}{t-1}}+1\biggr],
\end{align*}
where $c$ is an absolute constant. If $\Delta\le\eps$, the initial point suffices and $N=n_F=n_J=0$. Conversely, for $\eps<\sigma_F/2$, every
method that finds a point with $\norm{F(x)}\le\eps$ with probability $1-\delta$ on all such problems
needs at least
\begin{equation*}
 \frac{1}{2^{\frac{t}{t-1}}}\Bigl(\frac{\sigma_F}{\eps}\Bigr)^{\frac{t}{t-1}}\log\frac1{2\delta}
\end{equation*}
residual samples.
\end{theorem}

\paragraph{Reading the theorem.} As $\eps\to0$ the first term of $n_F$ dominates. For
$\delta\le\frac14$ it exceeds the lower bound by at most the factor $2c\,(2c)^{\frac{t}{t-1}}$,
which depends only on $t$: \emph{the number of residual samples is optimal up to a constant factor,
for every $t\in(1,2]$.} The constants $L$ and $\kappa$ enter only the second term, the cost of the
burn-in. The Jacobian is estimated $N=O(\log\frac1\eps)$ times, each time from a number of samples
that depends on $\eps$ only through the confidence factor $\log\frac N\delta$.

\paragraph{Two ideas.} The first is the schedule: by \eqref{eq:nd-local}, halving the residual
needs a residual estimate twice as accurate and a Jacobian estimate no more accurate than before,
so the cost is dominated by the last residual batches. The second concerns
confidence. A union bound over all $N$ estimates would put the factor $\log\frac N\delta$ on the
leading term. We let the number of blocks decrease along the local phase: the early, cheap batches
are made very reliable, and the last and largest ones use only $O(\log\frac1\delta)$ blocks.
Averaged stochastic approximation \citep{polyak1992acceleration} has the same order
$\sigma_F^{2}/\eps^{2}$ asymptotically for finite variance; the GN structure adds a nonasymptotic
high-probability bound under heavy tails and logarithmically many Jacobian batches.

\subsection{Hidden convexity}
\label{sec:hidden}

\begin{definition}[Hidden convexity {\citep{fatkhullin2024hidden}}]\label{def:hidden}
Let $X=\dom g$. A hidden convex representation consists of a bijection $c:X\to c(X)$ onto a
convex set, a convex function $\mathcal H$ on $c(X)$, and a constant $\mu_c>0$ such that
\begin{align*}
 &\forall x\in X,\qquad f(x)=\mathcal H(c(x)),\\
 &\forall x,y\in X,\qquad \norm{c(x)-c(y)}\ge\mu_c\norm{x-y}.
\end{align*}
We assume that $\mathcal H$ attains its minimum at $c(x^*)$.
\end{definition}

In words: the problem is convex after an invertible change of variables, which the GN method need
not know. The preimage of the segment from $c(u)$ to $c(x^{*})$ plays the role of the
segment to the error-bound point in \eqref{eq:leb-step}, with $\norm{c(u)-c(x^{*})}/\mu_c$ in place
of the distance $(f(u)-\fstar)/\kappa$. By the transfer principle, \cref{alg:agn,alg:agnr} then
reach the gap $\frac{6LD^{2}}{\mu_c^{2}(N+3)}$ after $N$ iterations if $\norm{c(u)-c(x^{*})}\le D$ on
the level set of $x_0$, converge linearly if $\mathcal H$ grows quadratically around its minimizer,
and have the two phases of \cref{thm:transfer}(c) if it grows sharply (\cref{prop:hidden}).
Projected (sub)gradient methods, which treat $f$ as a black box, have the bounds
$\widetilde O(\eps^{-3})$ and, under hidden strong convexity, $\widetilde O(\eps^{-1})$
\citep{fatkhullin2024hidden}; our oracle is stronger, exact linearizations of the composition
(\cref{app:hidden}).

\section{Experiments}
\label{sec:experiments}

We count linearizations and compare with the GN method, the accelerated prox-linear method
\citep{drusvyatskiy2019efficiency} and MINPACK's Levenberg--Marquardt code
\citep{more1978levenberg}; \cref{app:experiments} has the protocol and all results.
The code of the experiments is in the GitHub repository\footnote{\url{https://github.com/neyudin/Accelerated-Gauss-Newton-Methods}}.

\paragraph{Two regimes (\cref{fig:regimes}).} On the worst-case convex-like instance, the relative
gap after $1000$ linearizations is $5.7\cdot10^{-3}$ for the GN method and $8\cdot10^{-6}$ for
\algname{AGN}. On real data, \algname{AGN-R} reaches the relative gap $10^{-8}$ after $460$
linearizations, the GN method after $1063$, and \algname{AGN}, whose comparison fails in almost
every iteration, after $2112$. On the nondegenerate system GN and \algname{AGN-R} need $7$
linearizations, \algname{AGN} $12$, and accelerated prox-linear $344$.

\paragraph{Benchmark and inexact oracles.} On $27$ instances (\cref{tab:summary}), \algname{AGN-R}
is the only method that solves all three $\ell_1$-regularized problems, and on systems and least
squares it needs about as many linearizations as the GN method.
\algname{AGN} pays for its second linearization: it is the method with the complete theory, and
\algname{AGN-R} is the one we recommend in practice. In a Lotka--Volterra fit, raising the tolerance
of the Jacobian from $10^{-10}$ to $10^{-4}$ does not change the number of linearizations, while the
same tolerance for the residuals misses the target (\cref{thm:inexact}). With sampled
linearizations the GN method stays within the factor $1.25$ of the error $\sigma_F/\sqrt n$ of the
mean of all $n$ residual samples and uses $2\cdot10^{3}$ Jacobian samples where tuned stochastic
gradient descent uses $2\cdot10^{6}$ (\cref{fig:sampling}).

\section{Conclusion}
\label{sec:conclusion}

One comparison of two objective values per iteration makes an accelerated Gauss--Newton method
inherit the guarantees of the plain one and puts it within a constant factor of the lower bounds in
both regimes at once (\cref{tab:det}). Residuals and Jacobians need very different
accuracies, which near a nondegenerate root yields an optimal number of residual samples.

\paragraph{Limitations.} The accelerated rate needs a minorizing model; for general nonconvex
problems the bound has a term that does not vanish. \Cref{alg:agn} may use two linearizations per
iteration, and the cheaper \cref{alg:agnr} has no accelerated guarantee. The restarts of
\cref{thm:restart} need $\fstar$, and the schedule of \cref{thm:root} needs $L$, $\kappa$, the
initial residual and the noise levels. For stationary points the optimal total number of samples is
open. Levenberg--Marquardt is faster on small Euclidean problems in our experiments.
\Cref{app:future} discusses extensions.

\FloatBarrier
\section*{Impact Statement}
This paper presents work whose goal is to advance the field of Machine Learning. Faster and
better-understood Gauss--Newton methods lower the cost of fitting models to data and of solving
nonlinear systems in science and engineering. A method stopped at an accuracy floor that it does
not report can make an inaccurate fit look converged; the error accounting of
\cref{sec:inexact} makes such floors explicit. We do not see other consequences that must be
specifically highlighted here.

\section*{AI Disclosure Statement}
The text, the proofs in the appendices and the code of the experiments were drafted with an AI assistant working from the referenced works and the instructions of the authors. Bibliographic data were checked against the records of the publishers or of the preprint servers. The AI assistant was used to write the Lean~4 files, \Cref{app:lean} states which results are covered by the Lean files, and \cref{app:resources} lists the data, software and hardware. The code of the Lean 4 formalization is in the GitHub repository\footnote{\url{https://github.com/neyudin/Accelerated-Gauss-Newton-Methods}}. The authors take full responsibility for the content.

\bibliography{references}
\bibliographystyle{icml2027}

\appendix
\crefalias{section}{appendix}
\crefalias{subsection}{appendix}
\crefalias{subsubsection}{appendix}
\onecolumn
\raggedbottom
\section{Overview of the Appendix}
\label{app:overview}

\Cref{tab:roadmap} lists the appendices. \Cref{app:related} reviews the literature in more detail than
\cref{sec:intro} and states what is new, \cref{tab:det-full,tab:det-hidden} extend \cref{tab:det} to all problem
classes of the paper, and \cref{tab:notation} collects the notation.

\begin{table}[H]
\caption{Roadmap of the appendix.}
\label{tab:roadmap}
\centering\small
\begin{tabular}{@{}l>{\raggedright\arraybackslash}p{0.55\textwidth}>{\raggedright\arraybackslash}p{0.27\textwidth}@{}}
\toprule
Appendix & Content & Related results\\
\midrule
\ref{app:facts} & general form of the methods, model and step, backtracking, error bounds and PL inequalities & \cref{sec:setting}\\
\ref{app:proofs} & transfer, accelerated rate, quarter restarts, uniform optimality, three squares &
\cref{thm:transfer,thm:accel,thm:restart,cor:uniform}\\
\ref{app:inexact} & inexact linearizations: adaptive methods, fixed curvature, nondegenerate systems, relative errors &
\cref{thm:inexact}\\
\ref{app:stochastic} & sampling without replacement, median of means, batch rule, roots of nondegenerate systems, control variates &
\cref{thm:root}\\
\ref{app:hidden} & hidden convexity & \cref{prop:hidden}\\
\ref{app:sketch} & sketch-and-solve, Gaussian embeddings, sketch-and-precondition & \cref{sec:inexact}\\
\ref{app:lower} & accuracy and sample barriers, exact minimax accuracy with mixed errors, finite populations &
\cref{prop:necessary,thm:root}\\
\ref{app:implementation} & subproblem solvers, differences between code and algorithms, baselines &
\cref{sec:experiments}\\
\ref{app:experiments} & setups, results for every instance, additional figures, reproduction & \cref{sec:experiments}\\
\ref{app:lean} & formal verification: scope, build and audit & \\
\ref{app:resources} & data, software, hardware & \\
\ref{app:future} & open problems & \cref{sec:conclusion}\\
\bottomrule
\end{tabular}
\end{table}

\subsection{Related work and what is new}
\label{app:related}

\paragraph{Gauss--Newton and Levenberg--Marquardt methods.} Damped GN steps go back to \citet{levenberg1944method} and
\citet{marquardt1963algorithm}, and MINPACK's implementation \citep{more1978levenberg} is still the reference code.
Global complexity bounds of order $\eps^{-2}$ for the gradient of $\frac12\norm F^{2}$ or for a stationarity measure of
the composite problem were proved by \citet{ueda2010global}, \citet{cartis2011evaluation},
\citet{bergou2020convergence} and \citet{marumo2023majorization}. \citet{nesterov2007modified} minimized $\norm F$
instead of its square and obtained a global linear phase and local quadratic convergence for nondegenerate systems,
and \citet{bellavia2010convergence} analyzed a regularized Euclidean residual method. Local quadratic convergence
without nonsingularity, under a local error bound, is due to \citet{yamashita2001rate} and \citet{fan2005quadratic};
\citet{fischer2024levenberg} survey the theory. The method of three squares
\citep{nesterov2020flexible,yudin2021flexible} replaces $\norm F$ by a quadratic upper model with an explicit damping.
\citet{yudin2026optimal} proved lower bounds for all methods of GN type and showed that the plain method is optimal up
to constant factors for stationarity, on nondegenerate systems and under the PL inequality
\citep{polyak1963gradient,lojasiewicz1963propriete,karimi2016linear}; they also gave an accelerated method for
minorizing models with a known $L$. \emph{This paper} shows that a single accelerated method with adaptive curvature
keeps all these bounds (\cref{thm:transfer}, \cref{cor:uniform}).

\paragraph{Prox-linear methods.} For \eqref{eq:problem}, GN steps are prox-linear steps. \citet{burke1995gauss}
proved local quadratic convergence under weak sharp minima, \citet{lewis2016proximal} analyzed a proximal variant, and
\citet{drusvyatskiy2018error} related error bounds, quadratic growth and linear convergence.
\citet{drusvyatskiy2019efficiency} gave the complexity of the prox-linear method for the gradient mapping and an
accelerated prox-linear method. With $B$ the diameter of $\dom g$, its bound for the squared gradient mapping is
$(LB)^{2}\cdot O(k^{-3}+c_2k^{-2}+c_1k^{-1})$ with constants $0\le c_1\le c_2\le1$ that measure the nonconvexity, and in the
minorizing case it has the rate $2\tilde\mu R^{2}/(k+1)^{2}$ with a curvature $\tilde\mu>L$. Its backtracking can only
increase the curvature, and no nondegenerate, PL or local quadratic bound is known for it. \emph{This paper} adds a
comparison (or a restart) to their extrapolation, a curvature that can decrease, and a potential normalized by the
largest accepted curvature.

\paragraph{Safeguarded acceleration.} Monotone variants of accelerated proximal gradient methods compare the
extrapolated step with a plain step: MFISTA \citep{beck2009fast}, and the monotone accelerated proximal gradient method
of \citet{li2015accelerated} for nonconvex problems, which computes both steps in every iteration. Restarting the
momentum when the objective increases is the heuristic of \citet{odonoghue2015adaptive}. Our comparison is of this
family. What is specific to the GN setting is the conclusion: because the plain GN step has one-step bounds that are
monotone functions of the objective gap, among them a quadratically convergent one, the safeguard transfers the whole
GN theory and not only monotonicity (\cref{thm:transfer}); and the second step is computed only when the comparison
fails, or not at all in \cref{alg:agnr}.

\paragraph{Acceleration with inexact information.} Accelerated methods with inexact first-order information
\citep{devolder2014first} accumulate an oracle error $\delta$ as $O(N\delta)$, unlike the primal gradient method. Models
with errors were treated by \citet{nesterov2013gradient}, \citet{gasnikov2019fast}, \citet{stonyakin2021inexact} and
\citet{yudin2024regularization}, and the accelerated GN method of \citet{yudin2026optimal} accumulates $2N\delta$. The
gradient method keeps its linear rate under relative gradient errors of size less than one
\citep{polyak1987introduction}, and accelerated methods tolerate relative errors of order $\sqrt{\mu/L}$
\citep{vasin2021accelerated,kornilov2025intermediate}. Relative scale in the sense of
\citet{nesterov2009unconstrained} measures accuracy relative to the optimal value. \emph{This paper} separates the error
of the residual from that of the Jacobian (\cref{thm:inexact,thm:inexact-adaptive}): residual errors accumulate with
the factor $\frac{K+3}3$, the first-order effect of Jacobian errors does not accumulate, and near a nondegenerate root
a fixed Jacobian error below half the surjectivity bound preserves local contraction (\cref{lem:nd-step}). For relative
errors it shows that no floor appears at a root (\cref{cor:relative}), and it computes the exact minimax accuracy for
mixed errors in one dimension (\cref{thm:interval}).

\paragraph{Lower bounds.} Information-based complexity goes back to \citet{nemirovski1983problem}. Lower bounds for
stationary points are due to \citet{carmon2020lower} and for PL functions to \citet{yue2023lower}. The lower bounds of
\citet{yudin2026optimal} for methods of GN type apply to all our oracles (\cref{app:lower}). The accuracy barriers of
\cref{prop:necessary} and the sample barrier of \cref{thm:root} are new in this form; the latter uses the two-point
construction known for heavy-tailed mean estimation \citep{bubeck2013bandits,lugosi2019mean}. The finite-population
bound extends the minimax property of the sample mean \citep{bickel1981minimax} to adaptive designs
(\cref{prop:finite-minimax}).

\paragraph{Stochastic Gauss--Newton methods and stochastic approximation.} Stochastic model-based methods for weakly
convex and composite problems were analyzed by \citet{duchi2018stochastic} and \citet{davis2019stochastic}; the latter
proved the sample complexity $O(\eps^{-4})$ known for the stochastic gradient method \citep{ghadimi2013stochastic}.
For compositions $\phi(\E F(x,\zeta))$, \citet{wang2017stochastic} proposed stochastic compositional gradient methods,
\citet{trandinh2020stochastic} analyzed stochastic GN methods with mini-batches and with recursive estimators and
counted residual and Jacobian samples separately, and \citet{zhang2022stochastic} obtained, with variance reduction, the
sample complexities $O(\eps^{-5/2})$ for residuals and $O(\eps^{-3/2})$ for Jacobians in their accuracy measure. Loopless variance reduction is due to \citet{kovalev2020dont} and
\citet{li2021page}. Growing batches were proposed by \citet{byrd2012sample} and \citet{friedlander2012hybrid}, and
\citet{davis2024stochastic} showed that geometrically decaying step sizes give local linear convergence of stochastic
subgradient and model-based methods on sharp weakly convex problems in which the expectation is taken outside the loss. For roots of equations,
stochastic approximation \citep{robbins1951stochastic} with averaging \citep{polyak1992acceleration} and its
Newton-type variant \citep{ruppert1985newton} attain the optimal asymptotic covariance. Heavy-tailed mean estimation
by medians of means goes back to \citet{nemirovski1983problem}; see \citet{minsker2015geometric},
\citet{hsu2016loss} and the survey of \citet{lugosi2019mean}. \emph{This paper} has two results. For stationary points,
the batch rule of \cref{prop:batch} is of the mini-batch type of \citet{trandinh2020stochastic}; it adds heavy tails,
high probability and sampling without replacement, and it does not improve the orders for finite variance. For roots
of nondegenerate systems, \cref{thm:root} gives a nonasymptotic bound with high probability under heavy tails whose
leading residual sample count matches a lower bound. The number of Jacobian batches is logarithmic in $1/\eps$; their block size is fixed and the number of blocks depends on the confidence level.

\paragraph{Hidden convexity.} \citet{fatkhullin2024hidden} study problems that are convex after an invertible change
of variables that need not be known, and prove sample complexities for projected stochastic (sub)gradient methods.
\Cref{prop:hidden} shows that the same structure gives the GN method the rates $O(1/\eps)$, linear and quadratic for
compositions with hidden convexity, hidden strong convexity and hidden sharpness, and \cref{app:hidden} compares the
two sets of results.

\paragraph{Sketching.} Sketch-and-solve for least squares goes back to \citet{sarlos2006improved}, with fast
transforms \citep{tropp2011improved} and sparse embeddings \citep{clarkson2017low}; sketch-and-precondition to
\citet{rokhlin2008fast}, \citet{avron2010blendenpik} and \citet{meng2014lsrn}. See also \citet{woodruff2014sketching}
and \citet{martinsson2020randomized}. The Newton sketch \citep{pilanci2017newton} sketches second-order information in
smooth problems. \emph{This paper} shows that sketched GN steps inherit the one-step bounds of the exact step up to the
factor $\frac{1+\eta}{1-\eta}$, with no floor at a root and a floor of order $\eta\fstar$ otherwise (\cref{prop:sketch}).

\paragraph{Restarts.} Restarting accelerated methods on sharp or uniformly convex problems goes back to
\citet{nemirovskii1985optimal}. Adaptive and parameter-free schemes are due to \citet{odonoghue2015adaptive},
\citet{roulet2020sharpness} and \citet{renegar2022simple}. With a known $\fstar$, \citet{yudin2026optimal} restart
GN-type acceleration when the gap halves, with the constant $4+2\sqrt2$. \emph{This paper} restarts when the gap drops by
the factor four, which gives $4\sqrt2$, the best constant of this argument (\cref{thm:restart}).

\subsection{All deterministic bounds}

\Cref{tab:det-full} states the bounds of \cref{tab:det} with all constants and adds the PL classes, and
\cref{tab:det-hidden} covers hidden convexity. In each block, prior results come first and ours follow.

\begin{table}[H]
\caption{Iterations that guarantee the goal with exact linearizations, for the problem classes of \cref{tab:det} and
under the PL inequality. The goal is $\norm{G(x)}\le\eps$ in the first block and $f(x)-\fstar\le\eps$ in the others.
Prior bounds are for a known $L$. Our bounds hold for \cref{alg:agn,alg:agnr} with the curvature bound $\Hbar$ of
\eqref{eq:Hbar} ($\Hbar=L$ if $L$ is known, $\Hbar=2L$ with backtracking), except where a method is named. PL rows:
$\phi=\norm\cdot$, $g=0$ and $\norm{J^{\T}F}^{2}\ge\mu(f^{2}-(\fstar)^{2})$.}
\label{tab:det-full}
\centering\small
\newcommand{\rowstrut}{\rule[-9.5pt]{0pt}{24.5pt}}
\begin{tabular}{@{}>{\raggedright\arraybackslash}p{0.2\textwidth}>{\raggedright\arraybackslash}p{0.17\textwidth}l>{\raggedright\arraybackslash}p{0.12\textwidth}@{}}
\toprule
Class & Source & Iterations & Convergence\\
\midrule
Any problem & plain GN (prior) & \rowstrut$\dfrac{2L\Delta}{\eps^{2}}$ & sublinear\\
 & \textbf{This paper} & \rowstrut$\dfrac{2\Hbar\Delta}{\eps^{2}}$ & \\
 & lower bound & \rowstrut$\dfrac{L\Delta}{816\,\eps^{2}}$ & \\
\midrule
Error bound $\kappa$ & plain GN (prior) & \rowstrut$\dfrac{2L\Delta}{\kappa^{2}}+\log_2\log_2\dfrac{\kappa^{2}}{L\eps}+2$ & linear, then quadratic\\
 & \textbf{This paper} & \rowstrut$\dfrac{2\Hbar\Delta}{\kappa^{2}}+\log_2\log_2\dfrac{2\kappa^{2}}{\Hbar\eps}+1$ & \\
 & lower bound & \rowstrut$\dfrac{L\Delta}{51\,\mu}$ \ (nondegenerate systems, $\kappa^{2}=\mu$) & \\
\midrule
PL, $\fstar=0$ & plain GN (prior) & \rowstrut$\dfrac{4L\Delta}{\mu}+\log_2\log_2\dfrac{\mu}{L\eps}+1$ & linear, then quadratic\\
 & \textbf{This paper} & \rowstrut$\dfrac{4\Hbar\Delta}{\mu}+\log_2\log_2\dfrac{\mu}{\Hbar\eps}+1$ & \\
 & lower bound & \rowstrut$\dfrac{L\Delta}{51\,\mu}$ & \\
\midrule
PL, $\fstar>0$ & plain GN (prior) & \rowstrut$\dfrac{36L\Delta}{\mu}+\Bigl(18+\dfrac{32L\fstar}{\mu}\Bigr)\ln\dfrac{\max\{\fstar,\mu/L\}}{\eps}$ & linear\\
 & \textbf{This paper} & \rowstrut$\dfrac{36\Hbar\Delta}{\mu}+\Bigl(18+\dfrac{32\Hbar\fstar}{\mu}\Bigr)\ln\dfrac{\max\{\fstar,\mu/\Hbar\}}{\eps}$ & \\
 & lower bound & \rowstrut$\Omega\Bigl(\dfrac{L\fstar}{\mu}\ln\dfrac{\Delta}{\eps}\Bigr)$ & \\
\midrule
Minorizing model & plain GN (prior) & \rowstrut$\dfrac{LR^{2}}{2\eps}$ & sublinear\\
 & accelerated (prior) & \rowstrut$\sqrt{\dfrac{2LR^{2}}{\eps}}$ & \\
 & \textbf{This paper} & \rowstrut$\sqrt{\dfrac{2\Hbar R^{2}}{\eps}}$ \ (\cref{alg:agn}) & \\
 & lower bound & \rowstrut$\sqrt{\dfrac{3LR^{2}}{32\,\eps}}-1$ & \\
\midrule
Minorizing and sharp, $\fstar$ known & restarts (prior) & \rowstrut$(4+2\sqrt2)\sqrt{\dfrac{L\Delta}{\kappa^{2}}}+\log_2\log_2\dfrac{\kappa^{2}}{L\eps}+1$ & linear, then quadratic\\
 & \textbf{This paper} & \rowstrut$4\sqrt2\,\sqrt{\dfrac{\Hbar\Delta}{\kappa^{2}}}+\log_2\log_2\dfrac{2\kappa^{2}}{\Hbar\eps}$ \ (quarter restarts) & \\
 & lower bound & \rowstrut$\sqrt{\dfrac{L\Delta}{6\,\kappa^{2}}}$ \ (for $\eps=\Delta/7$) & \\
\bottomrule
\end{tabular}
\end{table}

\begin{table}[H]
\caption{Hidden convexity (\cref{sec:hidden}): iterations that guarantee $f(x)-\fstar\le\eps$ with exact first-order
information. The prior bounds are those of the projected subgradient method for nonsmooth weakly convex objectives; ours
are for \cref{alg:agn,alg:agnr} on compositions \eqref{eq:problem}. $D$ bounds $\norm{c(x)-c(x^{*})}$, and $G_F$ bounds
the subgradients.}
\label{tab:det-hidden}
\centering\small
\newcommand{\rowstrut}{\rule[-9.5pt]{0pt}{24.5pt}}
\begin{tabular}{@{}>{\raggedright\arraybackslash}p{0.2\textwidth}>{\raggedright\arraybackslash}p{0.2\textwidth}l>{\raggedright\arraybackslash}p{0.12\textwidth}@{}}
\toprule
Class & Source & Iterations & Convergence\\
\midrule
Hidden convex & subgradient method (prior) & \rowstrut$\widetilde O\Bigl(\dfrac{LD^{2}}{\mu_c^{2}\eps}+\dfrac{LD^{4}G_F^{2}}{\mu_c^{4}\eps^{3}}\Bigr)$ & sublinear\\
 & \textbf{This paper} & \rowstrut$\dfrac{2(\Hbar+L)D^{2}}{\mu_c^{2}\,\eps}$ & sublinear\\
\midrule
Hidden strongly convex & subgradient method (prior) & \rowstrut$\widetilde O\Bigl(\dfrac{L}{\mu_c^{2}\mu_{\mathcal H}}+\dfrac{LG_F^{2}}{\mu_c^{4}\mu_{\mathcal H}^{2}\,\eps}\Bigr)$ & sublinear\\
 & \textbf{This paper} & \rowstrut$\max\Bigl\{2,\dfrac{4(\Hbar+L)}{\mu_{\mathcal H}\mu_c^{2}}\Bigr\}\ln\dfrac{\Delta}{\eps}$ & linear\\
\midrule
Hidden sharp & \textbf{This paper} & \rowstrut$\dfrac{2(\Hbar+L)\Delta}{\gamma_{\mathcal H}^{2}\mu_c^{2}}+\log_2\log_2\dfrac{2\gamma_{\mathcal H}^{2}\mu_c^{2}}{(\Hbar+L)\eps}+1$ & linear, then quadratic\\
\bottomrule
\end{tabular}
\end{table}

\paragraph{Sources and hard instances.} The plain GN bounds and the lower bounds are those of
\citet{yudin2026optimal}, stated there for $\phi=\norm\cdot$ and a known $L$; the bound for nondegenerate systems goes
back to \citet{nesterov2007modified}. The lower bounds hold for every method of GN type: on $\phi=\norm\cdot$, $g=0$ for
the first four classes (the PL class with $\fstar>0$ by reduction to \citealp{yue2023lower}), and on $m=1$ with
$\phi(u)=u$ \citep[Theorem~2.1.7]{nesterov2018lectures} or $\phi(u)=\max\{u,0\}$ for the minorizing classes. The bounds
for the subgradient method in \cref{tab:det-hidden} are Theorems~2 and~3 of \citet{fatkhullin2024hidden}, for a gap of
the Moreau envelope and in our notation ($D$ is the diameter of $c(X)$ there); no lower bounds are known to us for
these classes. Our bounds follow from
\cref{thm:transfer-general,thm:accel-general,thm:restart-general} and \cref{prop:hidden}, and \cref{cor:uniform}
compares them with the lower bounds.

\subsection{Notation}

\begin{table}[H]
\caption{Notation.}
\label{tab:notation}
\centering\small
\begin{tabular}{@{}l>{\raggedright\arraybackslash}p{0.55\textwidth}l@{}}
\toprule
Symbol & Meaning & Defined in\\
\midrule
$f=\phi\circ F+g$, $J$ & objective, residual map and its Jacobian & \eqref{eq:problem}\\
$\fstar$, $\Xstar$, $\Lev$ & infimum, set of minimizers, level set of $x_0$ & \cref{sec:setting}, \cref{app:facts}\\
$\Delta$, $R$ & initial gap $f(x_0)-\fstar$, distance from $x_0$ to $\Xstar$ & \cref{sec:setting}\\
$\Delta(u)$, $\Delta_k$ & gaps $f(u)-\fstar$ and $f(x_k)-\fstar$ (appendix) & \cref{app:facts}\\
$m_y$, $T_H$, $G_H$ & model, GN step, gradient mapping & \eqref{eq:model}, \eqref{eq:step}\\
$\Dec_H$ & model decrease (appendix) & \cref{app:facts}\\
$L$ & Lipschitz constant of $J$ & \cref{ass:standing}\\
$\kappa$; $\mu$, $\gamma$ & error-bound constant; nondegeneracy and sharpness constants, $\kappa=\gamma\sqrt\mu$ & \cref{def:leb}\\
$H_k$, $M_k$, $\Hbar$ & accepted curvature, largest accepted curvature, their bound (appendix) & \cref{alg:agn}, \eqref{eq:Hbar}\\
$\theta$, $\sigma$ & parameters of the general test and backtracking (appendix) & \cref{app:facts}\\
$r$, $\rho$ & pair constant and weak convexity constant (appendix) & \eqref{eq:pair}\\
$a_k$, $y_k$, $v_k$, $V_{M,a}$ & weight $\frac2{k+1}$, extrapolated point, auxiliary point, momentum step & \cref{sec:method}\\
$B$ & bound on the distances $\norm{v_k-x^{*}}$, or diameter of $\dom g$ & \cref{thm:inexact}\\
$\eF$, $\eJ$ & errors of the residual and of the Jacobian & \eqref{eq:errors}\\
$\ef$, $\xi^{x}$, $\xi^{v}$, $\beta$ & errors of values and of the subproblem solutions, test allowance (appendix) & \cref{def:inexact}\\
$\sigma_F$, $\sigma_J$, $t$ & noise levels and the order of the finite moment & \eqref{eq:moments}\\
$b_F$, $b_J$, $\delta$ & batch sizes, failure probability & \cref{sec:stochastic}\\
$c$, $\mathcal H$, $\mu_c$, $D$ & hidden map, hidden convex function, modulus, radius in the hidden variables & \cref{sec:hidden}\\
$\eta$ & relative error level; distortion of a sketch & \cref{cor:relative}, \cref{prop:sketch}\\
\bottomrule
\end{tabular}
\end{table}

\section{Basic Facts}
\label{app:facts}

\paragraph{General form of the methods.} The main text states the methods with the test \eqref{eq:test}
and a backtracking that starts from half of the last accepted curvature. All proofs are given for the
following more general rule with two parameters $\theta\in[0,1)$ and $\sigma\ge1$. A step $z=T_H(y)$ is
accepted if
\begin{equation}\label{eq:test-theta}
 f(z)\le m_y(z)+(1-\theta)\frac H2\norm{z-y}^{2},
\end{equation}
and the backtracking of iteration $k$ starts from $H_{k-1}/\sigma$ and doubles the curvature until
\eqref{eq:test-theta} holds. The main text is the case $\theta=0$, $\sigma=2$. We write
\begin{equation}\label{eq:Hbar}
 \Hbar=\max\Bigl\{H_0,\frac{2L}{1-\theta}\Bigr\}
\end{equation}
for the bound on the accepted curvatures (\cref{lem:backtracking}); $\Hbar=2L$ in the setting of the main
text, and $\Hbar=L$ if $L$ is known and used as a fixed curvature. In this appendix ``the test'' means
\eqref{eq:test-theta}.

\paragraph{Notation.} For $u\in\dom g$ we write $\Delta(u)=f(u)-\fstar$ for the objective gap,
$\Delta_k=\Delta(x_k)$, so that $\Delta_0=\Delta$, and $\Lev=\{x\in\dom g:\ f(x)\le f(x_0)\}$ for the level set of
$x_0$. The linearized loss is $\phi_y(z)=\phi\bigl(F(y)+J(y)(z-y)\bigr)$, so that $m_y=\phi_y+g$, and
\[
 Q_{u,H}(w)=m_u(w)+\frac H2\norm{w-u}^{2},\qquad T_H(u)=\argmin Q_{u,H},\qquad \Dec_H(u)=f(u)-\min Q_{u,H}.
\]
We call $\Dec_H(u)$ the \emph{model decrease}. For $u\in\dom g$ the function $Q_{u,H}$ is proper, closed
and $H$-strongly convex, so $T_H(u)$ exists and is unique. The \emph{upper-model inequality} of
\cref{lem:basic}(e) is the only property of an accepted step that most proofs use.

\begin{lemma}[Model and step]\label{lem:basic}
Let \cref{ass:standing} hold, $u\in\dom g$ and $0<H\le H'$.
\begin{enumerate}\itemsep1pt
\item[(a)] $\abs{f(z)-m_u(z)}\le\frac L2\norm{z-u}^{2}$ for $z\in\dom g$, and
$Q_{u,H}(w)\ge Q_{u,H}(T_H(u))+\frac H2\norm{w-T_H(u)}^{2}$ for all $w$.
\item[(b)] $\Dec_H(u)\ge\frac H2\norm{T_H(u)-u}^{2}=\frac{\norm{G_H(u)}^{2}}{2H}$.
\item[(c)] $\Dec_{H'}(u)\le\Dec_H(u)$ and $H'\Dec_{H'}(u)\ge H\Dec_H(u)$.
\item[(d)] $\norm{T_{H'}(u)-u}\le\norm{T_H(u)-u}$ and $\norm{G_H(u)}\le\norm{G_{H'}(u)}$.
\item[(e)] If $z=T_H(u)$ passes the test, then $f(z)\le f(u)-\Dec_H(u)-\theta\frac H2\norm{z-u}^{2}$ and
$f(z)\le m_u(w)+\frac H2\norm{w-u}^{2}$ for every $w$ (upper-model inequality).
\end{enumerate}
\end{lemma}

\begin{proof}
(a) For $z\in\dom g$ the segment $[u,z]$ lies in the open convex set of \cref{ass:standing}, and
$F(z)-F(u)-J(u)(z-u)=\int_0^1\bigl(J(u+s(z-u))-J(u)\bigr)(z-u)\,ds$ has norm at most
$\int_0^1Ls\norm{z-u}^{2}ds=\frac L2\norm{z-u}^{2}$. Since $\phi$ is $1$-Lipschitz, $\abs{\phi(F(z))-\phi_u(z)}\le\frac
L2\norm{z-u}^{2}$, and $g$ cancels in $f-m_u$. The second claim is the quadratic growth of an $H$-strongly convex function at its minimizer.

(b) Take $w=u$ in (a): $f(u)=m_u(u)=Q_{u,H}(u)\ge Q_{u,H}(T_H(u))+\frac H2\norm{u-T_H(u)}^{2}$.

(c) The first inequality holds because $Q_{u,H}\le Q_{u,H'}$ pointwise. For the second, let $T=T_H(u)$ and
$w=u+\frac{H}{H'}(T-u)$. By convexity of $m_u$ and $m_u(u)=f(u)$,
\[
 \Dec_{H'}(u)\ge f(u)-m_u(w)-\frac{H'}2\norm{w-u}^{2}\ge\frac H{H'}\bigl(f(u)-m_u(T)\bigr)-\frac{H}{H'}\cdot\frac
 H2\norm{T-u}^{2}=\frac H{H'}\Dec_H(u).
\]

(d) Let $d=T_H(u)-u$ and $d'=T_{H'}(u)-u$. Adding $Q_{u,H}(u+d)\le Q_{u,H}(u+d')$ and
$Q_{u,H'}(u+d')\le Q_{u,H'}(u+d)$ gives $(H'-H)(\norm{d'}^{2}-\norm{d}^{2})\le0$, hence $\norm{d'}\le\norm{d}$ (trivially if
$H'=H$). The optimality conditions $-Hd\in\partial m_u(u+d)$, $-H'd'\in\partial m_u(u+d')$ and monotonicity of
$\partial m_u$ give $(H+H')\ip{d}{d'}\ge H\norm{d}^{2}+H'\norm{d'}^{2}$. With the Cauchy--Schwarz inequality,
$(\norm{d}-\norm{d'})(H\norm{d}-H'\norm{d'})\le0$. If $\norm d>\norm{d'}$ this gives $H\norm d\le H'\norm{d'}$; if
$\norm d=\norm{d'}$ the same holds because $H\le H'$. Thus $\norm{G_H(u)}=H\norm d\le H'\norm{d'}=\norm{G_{H'}(u)}$.

(e) By \eqref{eq:test-theta}, $f(z)\le Q_{u,H}(z)-\theta\frac H2\norm{z-u}^{2}$, and $Q_{u,H}(z)=\min Q_{u,H}=f(u)-\Dec_H(u)\le
Q_{u,H}(w)$.
\end{proof}

\begin{definition}[Pair and weak convexity constants]\label{def:pair-constants}
The \emph{pair constant} is the smallest $r\ge0$ with
\begin{equation}\label{eq:pair}
 m_y(z)\le f(z)+\frac r2\norm{z-y}^{2}\qquad\text{for all }y,z\in\dom g,
\end{equation}
and the \emph{weak convexity constant} is the smallest $\rho\ge0$ for which $\Phi=\phi\circ F$ satisfies the chord
inequality
\[
 \Phi((1-a)x+az)\le(1-a)\Phi(x)+a\Phi(z)+\frac\rho2a(1-a)\norm{x-z}^{2}
 \qquad (x,z\in\dom g,\ 0\le a\le1).
\]
\end{definition}
The model is
minorizing in the sense of \eqref{eq:minorizing} if and only if $r=0$.

\begin{lemma}[Pair constant]\label{lem:pair}
Under \cref{ass:standing}, \eqref{eq:pair} holds with $r=L$, and \eqref{eq:pair} with constant $r$ implies the chord
inequality for $\Phi=\phi\circ F$ with constant $r$. Hence $\rho\le r\le L$. If $r=0$, then $f$ is convex.
\end{lemma}

\begin{proof}
The first claim is \cref{lem:basic}(a). Let $x,z\in\dom g$, $a\in[0,1]$ and $w=(1-a)x+az$. The function $\phi_w$ is convex
and $\phi_w(w)=\Phi(w)$, and \eqref{eq:pair} with $y=w$ reads $\phi_w(\cdot)\le\Phi(\cdot)+\frac r2\norm{\cdot-w}^{2}$.
Since $\norm{x-w}=a\norm{x-z}$ and $\norm{z-w}=(1-a)\norm{x-z}$,
\[
 \Phi(w)\le(1-a)\phi_w(x)+a\phi_w(z)\le(1-a)\Phi(x)+a\Phi(z)+\frac r2\bigl((1-a)a^{2}+a(1-a)^{2}\bigr)\norm{x-z}^{2},
\]
and $(1-a)a^{2}+a(1-a)^{2}=a(1-a)$. For $r=0$ this is convexity of $\Phi$,
and $g$ is convex.
\end{proof}

If $\phi$ is nondecreasing in each coordinate and every $F_i$ is convex, then $F(z)\ge F(y)+J(y)(z-y)$ componentwise and
$\phi(F(z))\ge\phi_y(z)$, so $r=0$; for affine $F$, $\phi_y=\Phi$.

\begin{lemma}[Backtracking]\label{lem:backtracking}
The test \eqref{eq:test-theta} holds for every $H\ge L/(1-\theta)$. Every curvature accepted by \cref{alg:agn,alg:agnr}, and
hence every $M_k$, is at most $\bar H=\max\{H_0,2L/(1-\theta)\}$. In $N$ iterations of \cref{alg:agnr} the number of
trial steps, each costing one residual evaluation, is at most $N(1+\log_2\sigma)+\log_2^{+}(\bar H/H_0)$. In
\cref{alg:agn} the same bound holds for the trials at the points $y_k$, and a second step from $x_{k-1}$, taken when the comparison fails, costs at most
$1+\log_2(\sigma\bar H/H_k)$ trials.
\end{lemma}

\begin{proof}
By \cref{lem:basic}(a), $f(z)\le m_u(z)+\frac L2\norm{z-u}^{2}\le m_u(z)+(1-\theta)\frac H2\norm{z-u}^{2}$ if
$(1-\theta)H\ge L$. A backtracking that starts from $H_{\rm s}$ either accepts $H_{\rm s}$ or accepts $H=2H'$ after
rejecting $H'<L/(1-\theta)$. Thus the accepted value is at most $\max\{H_{\rm s},2L/(1-\theta)\}$. Since
$H_{\rm s}=H_{k-1}/\sigma\le H_{k-1}$, induction over $k$ gives $H_k\le\bar H$, and the start $H_k/\sigma$ of the second step is
covered in the same way. In iteration $t$ of \cref{alg:agnr} the accepted value is $H_t=2^{j_t}H_{t-1}/\sigma$ after
$j_t+1$ trials, so $j_t=\log_2(\sigma H_t/H_{t-1})$ and
\[
 \sum_{t=1}^{N}(j_t+1)=N(1+\log_2\sigma)+\log_2\frac{H_N}{H_0}\le N(1+\log_2\sigma)+\log_2^{+}\frac{\bar H}{H_0}.
\]
A second step started from $H_k/\sigma$ and accepted at $H'\le\bar H$ needs $1+\log_2(\sigma H'/H_k)$ trials.
\end{proof}

The threshold $L/(1-\theta)$ cannot be lowered in general. Take $F(x)=1-x+\frac L2x^{2}$ on $\R$, whose derivative is
$L$-Lipschitz, $\phi=\abs\cdot$, $g=0$, $u=0$ and $\theta=\frac12$. For $H\ge1$ the step is $T_H(0)=1/H$, and the test reads
$\abs{1-\frac1H+\frac L{2H^{2}}}\le\abs{1-\frac1H}+\frac H4\cdot\frac1{H^{2}}$. This holds if and only if $H\ge2L=L/(1-\theta)$.

\subsection{Error bounds and PL inequalities}

\begin{definition}[Sharp loss]\label{def:sharp-loss}
For $0<\gamma\le1$, a loss $\phi$ is $\gamma$-sharp if
\[
 \phi(0)=0,\qquad \forall v\in\R^m,\qquad \phi(v)\ge\gamma\norm v.
\]
\end{definition}
The
norm $\phi=\norm\cdot$ is $1$-sharp. ``LEB'' abbreviates the error bound of \cref{def:leb}, which is a bound on
the linearized problem.

\begin{lemma}[Classes with the error bound]\label{lem:leb-examples}
\begin{enumerate}\itemsep1pt
\item[(a)] Let $g=0$, $\phi$ be $\gamma$-sharp and $J(u)J(u)^{\T}\succeq\mu I_m$ for $u\in\Lev$. Then $\fstar=0$ and the
LEB holds with $\kappa=\gamma\sqrt\mu$ and $w=u-J(u)^{+}F(u)$.
\item[(b)] Let the model be minorizing, $\Xstar\ne\emptyset$ and $f(x)-\fstar\ge\kappa\dist(x,\Xstar)$ on $\Lev$. Then the
LEB holds with constant $\kappa$ and $w$ the projection of $u$ onto $\Xstar$.
\end{enumerate}
\end{lemma}

\begin{proof}
(a) Let $u\in\Lev$, $J=J(u)$ and $w=u-J^{\T}(JJ^{\T})^{-1}F(u)$. Then $F(u)+J(w-u)=0$, so $m_u(w)=\phi(0)=0$, and
$\norm{w-u}^{2}=\ip{(JJ^{\T})^{-1}F(u)}{F(u)}\le\norm{F(u)}^{2}/\mu\le f(u)^{2}/(\gamma^{2}\mu)$. Thus $w$ satisfies the
LEB with the level $0$ in place of $\fstar$. The argument of \cref{thm:transfer-general}(c) below uses only this property, so with
$0$ in place of $\fstar$ the plain step with $H=L$ from $u\in\Lev$ stays in $\Lev$ and satisfies
$f(T_L(u))\le\Gamma(f(u))$, where $\Gamma$ is the function of \cref{thm:transfer-general}(c) with $L$ for $\bar H$. Since
$\Gamma(s)\le s-\frac{\kappa^{2}}{2L}$ for $Ls\ge\kappa^{2}$ and $\Gamma(s)\le s/2$ otherwise, the
values along the plain iteration from $x_0$ tend to $0$. Hence $\fstar\le0$, and $f\ge0$ gives $\fstar=0$.

(b) The set $\Xstar$ is closed and convex because $f$ is closed and convex (\cref{lem:pair}). For its projection $w$ of $u$,
$m_u(w)\le f(w)=\fstar$ because $r=0$, and $\norm{w-u}=\dist(u,\Xstar)\le(f(u)-\fstar)/\kappa$.
\end{proof}

The meaning of the constant $\kappa$ and the two phases of the GN method that it implies are discussed after
\cref{def:leb}; see \cref{fig:kappa} and \eqref{eq:leb-step}. Polyak--{\L}ojasiewicz conditions on $\norm F$ lead to
one-step bounds of the same kind (\cref{lem:pl-examples}). The following level-set curve lemma is due to \citet{yudin2026optimal}.

\begin{lemma}[Distance to a lower level]\label{lem:curve}
Let $\phi=\norm{\cdot}$, $g=0$, $\mu>0$, $c\ge0$ and $f(x)>c$, and let $\norm{J(y)^{\T}F(y)}^{2}\ge\mu(f(y)^{2}-c^{2})$ for every $y$
with $f(y)\le f(x)$. Then for every $b\in[c,f(x))$ there is $z$ with $f(z)=b$ and
\[
 \norm{z-x}\le\frac{\sqrt{f(x)^{2}-c^{2}}-\sqrt{b^{2}-c^{2}}}{\sqrt\mu}.
\]
\end{lemma}

\begin{proof}
Let $h(y)=\sqrt{\max\{f(y)^{2}-c^{2},0\}}$, $a=\sqrt\mu$ and $t=\sqrt{b^{2}-c^{2}}$, so $0\le t<h(x)$ and $h$ is
continuous. At every $y$ with $t<h(y)\le h(x)$ we have $c<f(y)\le f(x)$, $h$ is differentiable with $\nabla
h(y)=J(y)^{\T}F(y)/h(y)$, and $\norm{\nabla h(y)}\ge a$. Let $R=(h(x)-t)/a$ and let $B$ be the closed ball of radius $R$
around $x$. Suppose that $h\ne t$ on $B$. Then $h>t$ on $B$ by continuity along segments from $x$. Let $w$ minimize $h$
on $B$, put $\eta=(h(w)-t)/(2a)>0$, and let $z$ minimize $\Psi(y)=h(y)+a\sqrt{\norm{y-x}^{2}+\eta^{2}}$ on $B$. Comparison
with $x$ gives $\Psi(z)\le h(x)+a\eta$, hence $h(z)\le h(x)$. On the boundary of $B$,
$\Psi(y)>h(w)+aR=h(x)+2a\eta$, so $z$ is interior, $\Psi$ is differentiable at $z$ and $\nabla\Psi(z)=0$, which gives
$\norm{\nabla h(z)}=a\norm{z-x}/\sqrt{\norm{z-x}^{2}+\eta^{2}}<a$, a contradiction. Hence some $w\in B$ has $h(w)=t$, so
$f(w)\le b$, and by continuity of $f$ on $[x,w]$ some $z\in B$ has $f(z)=b$. Finally $\norm{z-x}\le R$.
\end{proof}

\begin{definition}[Model PL inequality]\label{def:mpl}
The problem satisfies the model PL inequality with $\lambda\in(0,1]$ at the curvature $H_{\rm ref}$ if
$\Dec_{H_{\rm ref}}(u)\ge\lambda\,\Delta(u)$ for all $u\in\Lev$.
\end{definition}

This is the counterpart of the proximal PL inequality of \citet{karimi2016linear} for the model
\eqref{eq:model}. The next lemma shows that the PL inequality for $\norm F$ used by \citet{yudin2026optimal}
implies it, both for $\fstar=0$ and for $\fstar>0$.

\begin{lemma}[PL systems]\label{lem:pl-examples}
Let $\phi=\norm{\cdot}$, $g=0$, $\mu>0$ and $\norm{J(y)^{\T}F(y)}^{2}\ge\mu(f(y)^{2}-(\fstar)^{2})$ for $y\in\Lev$. Let $u\in\Lev$,
$f=f(u)$, $\Delta_u=f-\fstar$ its gap, and let $z=T_H(u)$ with $H\le\bar H$ pass the test.
\begin{enumerate}\itemsep1pt
\item[(a)] If $\fstar=0$, then $f(z)\le f-\frac{\mu}{4\bar H}$ for $f\ge\frac{\mu}{2\bar H}$ and $f(z)\le\frac{\bar
H}{\mu}f^{2}$ otherwise, and $\Dec_{\bar H}(u)\ge\lambda f$ with $\lambda=\min\{\frac12,\frac{\mu}{4\bar Hf(x_0)}\}$.
\item[(b)] In general, $f(z)-\fstar\le\bigl(1-\frac{\mu}{16\bar Hf+2\mu}\bigr)\Delta_u$ and $\Dec_{\bar H}(u)\ge\lambda\Delta_u$
with $\lambda=\min\{\frac12,\frac{\mu}{16\bar Hf(x_0)}\}$.
\end{enumerate}
Both one-step bounds are nondecreasing functions of $\Delta_u$. If $f(x_0)=0$, every point in $\Lev$ is a root and one may take $\lambda=1$.
\end{lemma}

\begin{proof}
By \cref{lem:basic}(a),(e) and $L\le\bar H$, for every $w$,
\begin{equation}\label{eq:upper-H}
 \max\bigl\{f(z),\,f(u)-\Dec_{\bar H}(u)\bigr\}\le m_u(w)+\frac{\bar H}2\norm{w-u}^{2}\le f(w)+\bar H\norm{w-u}^{2}.
\end{equation}
(a) For $\delta\in(0,f]$, \cref{lem:curve} with $c=0$ gives $w$ with $f(w)=f-\delta$ and $\norm{w-u}\le\delta/\sqrt\mu$, so
both quantities in \eqref{eq:upper-H} are at most $f-\delta+\bar H\delta^{2}/\mu$. If $f\ge\frac{\mu}{2\bar H}$, take
$\delta=\frac{\mu}{2\bar H}$; otherwise take $\delta=f$, which gives $\frac{\bar H}{\mu}f^{2}\le\frac f2$. Hence
$\Dec_{\bar H}(u)\ge\min\{\frac{\mu}{4\bar H},\frac f2\}\ge\lambda f$ because $f\le f(x_0)$.

(b) Let $\Delta_u>0$ and $s(\tau)=\sqrt{\tau^{2}-(\fstar)^{2}}$. For $\delta\in(0,\Delta_u]$, \cref{lem:curve} with $c=\fstar$
gives $w$ with $f(w)=f-\delta$ and, since $s(f)^{2}-s(f-\delta)^{2}\le2f\delta$ and $s(f)^{2}\ge\Delta_uf$,
\[
 \norm{w-u}^{2}\le\frac{\bigl(s(f)-s(f-\delta)\bigr)^{2}}{\mu}\le\frac1\mu\Bigl(\frac{2f\delta}{s(f)}\Bigr)^{2}\le\frac{4f}{\mu\Delta_u}\delta^{2}.
\]
With $\nu=\frac{4\bar Hf}{\mu\Delta_u}$, both quantities in \eqref{eq:upper-H} are at most $f-\delta+\nu\delta^{2}$. If
$\frac1{2\nu}\le\Delta_u$, the choice $\delta=\frac1{2\nu}$ gives the decrease $\frac1{4\nu}=\frac{\mu}{16\bar Hf}\Delta_u$;
otherwise $\delta=\Delta_u$ gives at most $\fstar+\nu\Delta_u^{2}<\fstar+\frac12\Delta_u$. Since
$\max\{1-\frac{\mu}{16\bar Hf},\frac12\}\le1-\frac{\mu}{16\bar Hf+2\mu}$, both claims follow.

Monotonicity: in (a) the two branches are increasing and agree at $f=\frac{\mu}{2\bar H}$; in (b) the function
$\delta\mapsto\delta-\mu\delta/(16\bar H(\fstar+\delta)+2\mu)$ has derivative at least
$1-\mu(16\bar H\fstar+2\mu)/(16\bar H\fstar+2\mu)^{2}\ge\frac12$.
\end{proof}

The same argument, with \eqref{eq:upper-H} in place of the fixed-curvature model bound, applies to the
three-squares bounds of \citet{yudin2026optimal}: under the nondegeneracy assumption the accepted three-squares step
satisfies $f(z)\le f\bigl(1-\frac{\mu}{2(\mu+\bar Hf)}\bigr)$, and, if $\bar Hf\le\mu$, also $f(z)\le\frac{3\bar H}{2\mu}f^{2}$
(the second bound uses the explicit step $-J^{\T}(JJ^{\T}+Hf I)^{-1}F$ with $H\le\bar H$ and the true constant $L\le\bar
H/2$). The minimum of these bounds is nondecreasing in $f$ and continuous at $\bar Hf=\mu$.

\section{Proofs for Section~\ref{sec:guarantees}}
\label{app:proofs}

We prove the results of \cref{sec:guarantees} for the general rule of \cref{app:facts}, with the curvature
bound $\Hbar$ of \eqref{eq:Hbar}. The statements of the main text are the case $\Hbar=2L$. In complexity
bounds, $\log_2\log_2t$ stands for $\max\{0,\log_2\log_2t\}$ if $t>1$ and for $0$ otherwise, and
$\ln^{+}t=\max\{0,\ln t\}$.

\subsection{The transfer theorem}

In iteration $k$ of either method let $u_k$ be the point and $H_k'$ the curvature of the accepted step that
certifies $x_k$: $(u_k,H_k')=(y_k,H_k)$ if the comparison succeeded and $(u_k,H_k')=(x_{k-1},H')$ otherwise; in
\cref{alg:agnr}, $u_k$ is the point $y$ of line~8 and $H_k'$ the curvature accepted there. We say that the plain step has the \emph{one-step bound}
$\Gamma:[0,\infty)\to\R$ if every step $z=T_H(u)$ with $H\le\Hbar$ from $u\in\Lev$ that passes the test satisfies
$\Delta(z)\le\Gamma(\Delta(u))$.

\begin{theorem}[General form of \cref{thm:transfer}]\label{thm:transfer-general}
Let \cref{ass:standing} hold. The iterates of \cref{alg:agn,alg:agnr} satisfy:
\begin{enumerate}\itemsep1pt
\item[(a)] \emph{Transfer.} If $\Gamma$ is a nondecreasing one-step bound, then $\Delta_k\le\Gamma(\Delta_{k-1})$ for all
$k\ge1$, and hence $\Delta_N\le\Gamma^{N}(\Delta)$.
\item[(b)] \emph{Stationarity.} $f(x_k)\le f(x_{k-1})-\Dec_{H_k'}(u_k)$, and the iteration $k^\star\le N$ with the smallest
computed decrease $\Dec_{H_k'}(u_k)$ satisfies $\norm{G_{\Hbar}(u_{k^\star})}^{2}\le2\Hbar\Delta/N$.
\item[(c)] \emph{Error bound.} Under the error bound with constant $\kappa$, (a) holds with
\[
 \Gamma(s)=s-\frac{\kappa^{2}}{2\Hbar}\ \text{ for }\Hbar s\ge\kappa^{2},\qquad
 \Gamma(s)=\frac{\Hbar s^{2}}{2\kappa^{2}}\ \text{ otherwise.}
\]
Hence $\Delta_N\le\eps$ for all $N\ge\frac{2\Hbar\Delta}{\kappa^{2}}+\log_2\log_2\frac{2\kappa^{2}}{\Hbar\eps}+1$, and
$\Delta_{k+1}\le\frac{\Hbar}{2\kappa^{2}}\Delta_k^{2}$ once $\Hbar\Delta_k<\kappa^{2}$.
\item[(d)] \emph{PL.} Under the model PL inequality (\cref{def:mpl}),
$\Delta_k\le\bigl(1-\lambda\min\{1,H_{\rm ref}/\Hbar\}\bigr)\Delta_{k-1}$. For $\phi=\norm\cdot$, $g=0$ and
$\norm{J^{\T}F}^{2}\ge\mu(f^{2}-(\fstar)^{2})$ on $\Lev$, we have $\Delta_N\le\eps$ for all
\[
 N\ge\frac{4\Hbar\Delta}{\mu}+\log_2\log_2\frac{\mu}{\Hbar\eps}+1\quad\text{if }\fstar=0,\qquad
 N\ge\frac{36\Hbar\Delta}{\mu}+\Bigl(18+\frac{32\Hbar\fstar}{\mu}\Bigr)\ln^{+}\frac{\max\{\fstar,\mu/\Hbar\}}{\eps}\quad\text{if }\fstar>0 .
\]
\end{enumerate}
\end{theorem}

Let $\bar z_k=T_{H_k'}(u_k)$ be the accepted step that certifies $x_k$: $\bar z_k=z_k$ if the comparison
succeeded and $\bar z_k=w_k$ otherwise in \cref{alg:agn}, and $\bar z_k=x_k$ in \cref{alg:agnr}. The points $v_k$ lie in
$\dom g$ because they minimize objectives that contain $a_kg$, so $y_k\in\dom g$. In both methods
\begin{equation}\label{eq:certify}
 f(u_k)\le f(x_{k-1}),\qquad H_k'\le\bar H,\qquad \bar z_k\ \text{passes the test},\qquad f(x_k)\le f(\bar z_k),
\end{equation}
by the comparison or the restart, \cref{lem:backtracking} and $x_k\in\{z_k,w_k\}$ with the smaller value. By
\cref{lem:basic}(e),
\begin{equation}\label{eq:certified-decrease}
 f(x_k)\le f(\bar z_k)\le f(u_k)-\Dec_{H_k'}(u_k)\le f(x_{k-1})-\Dec_{H_k'}(u_k),
\end{equation}
so $f(x_k)$ is nonincreasing and all $x_k$ and $u_k$ lie in $\Lev$.

\begin{proof}[Proof of \cref{thm:transfer-general}]
(a) By \eqref{eq:certify}, the definition of $\Gamma$ and its monotonicity,
$\Delta_k\le\Delta(\bar z_k)\le\Gamma(\Delta(u_k))\le\Gamma(\Delta_{k-1})$. Induction with the monotonicity of $\Gamma$ gives
$\Delta_N\le\Gamma^{N}(\Delta)$.

(b) Summing \eqref{eq:certified-decrease} over $k\le N$ gives $\sum_{k\le N}\Dec_{H_k'}(u_k)\le f(x_0)-f(x_N)\le\Delta$, so the
smallest term is at most $\Delta/N$. By \cref{lem:basic}(b),(c) and $H'_k\le\bar H$,
$\norm{G_{\bar H}(u_k)}^{2}\le2\bar H\Dec_{\bar H}(u_k)\le2\bar H\Dec_{H_k'}(u_k)$ for every $k$, in particular for $k^\star$.

(c) Let $u\in\Lev$, $H\le\bar H$, let $z=T_H(u)$ pass the test, and let $w$ be the point of the LEB. For
$w_t=u+t(w-u)$, $t\in[0,1]$, convexity of $m_u$ and $m_u(u)=f(u)$ give $m_u(w_t)\le(1-t)f(u)+t\fstar$, and
$\norm{w_t-u}\le t\Delta(u)/\kappa$. By \cref{lem:basic}(e),
\begin{equation}\label{eq:leb-family}
 \Delta(z)\le(1-t)\Delta(u)+\frac{\bar Ht^{2}\Delta(u)^{2}}{2\kappa^{2}}\qquad\text{for all }t\in[0,1].
\end{equation}
The choice $t=\min\{1,\kappa^{2}/(\bar H\Delta(u))\}$ gives $\Delta(z)\le\Gamma(\Delta(u))$ with $\Gamma$ as stated. Both
pieces of $\Gamma$ are increasing and they agree, with value $\kappa^{2}/(2\bar H)$, at $\bar Hs=\kappa^{2}$, so $\Gamma$ is
nondecreasing and (a) applies.

For the count let $\nu_k=\bar H\Delta_k/\kappa^{2}$. If $\nu_k\ge1$, then $\nu_{k+1}\le\nu_k-\frac12$; if $\nu_k<1$, then
$\nu_{k+1}\le\nu_k^{2}/2$. Since $\nu_k$ is nonincreasing, the indices with $\nu_k\ge1$ are $0,\dots,K-1$ for some $K$, and if
$K\ge1$ then $1\le\nu_{K-1}\le\nu_0-\frac{K-1}{2}$, so $K\le\max\{0,2\nu_0-1\}$. For $k\ge K$ the numbers $\omega_k=\nu_k/2<\frac12$
satisfy $\omega_{k+1}\le\omega_k^{2}$, so $\omega_{K+j}\le2^{-2^{j}}$, that is, $\Delta_{K+j}\le\frac{2\kappa^{2}}{\bar
H}2^{-2^{j}}$, which is at most $\eps$ for $j\ge\log_2\log_2\frac{2\kappa^{2}}{\bar H\eps}$. As $\Delta_k$ is nonincreasing, every
$N\ge\max\{0,2\nu_0-1\}+\bigl\lceil\log_2\log_2\frac{2\kappa^{2}}{\bar H\eps}\bigr\rceil$ gives $\Delta_N\le\eps$, and the bound of
the theorem is larger. Once $\bar H\Delta_k<\kappa^{2}$, $\Delta_{k+1}\le\frac{\bar
H}{2\kappa^{2}}\Delta_k^{2}$.

(d) By \eqref{eq:certified-decrease} and \cref{lem:basic}(c),
$\Delta_k\le\Delta(u_k)-\Dec_{\bar H}(u_k)$. If $H_{\rm ref}\le\bar H$, \cref{lem:basic}(c) gives $\bar H\Dec_{\bar H}\ge H_{\rm
ref}\Dec_{H_{\rm ref}}$; otherwise $\Dec_{\bar H}\ge\Dec_{H_{\rm ref}}$. Hence $\Dec_{\bar H}(u_k)\ge\lambda\min\{1,H_{\rm ref}/\bar
H\}\Delta(u_k)$, and $\Delta_k\le(1-\lambda\min\{1,H_{\rm ref}/\bar H\})\Delta(u_k)\le(1-\lambda\min\{1,H_{\rm ref}/\bar
H\})\Delta_{k-1}$. For the PL systems, \cref{lem:pl-examples} gives nondecreasing one-step bounds with $\bar H$ for $L$, and
(a) applies. The counts follow as in \citet{yudin2026optimal}. We repeat the argument. Let $f_k=f(x_k)$.

\emph{$\fstar=0$.} With $q_k=\bar Hf_k/\mu$, at most $K\le\max\{0,\frac{4\bar H\Delta}{\mu}-1\}$ indices have $q_k\ge\frac12$,
because each of them decreases $f$ by $\frac{\mu}{4\bar H}$ while $f$ stays at least $\frac{\mu}{2\bar H}$. Afterwards
$q_{k+1}\le q_k^{2}$ and $q_K<\frac12$, so $q_{K+j}\le2^{-2^{j}}\le\frac{\bar H\eps}{\mu}$ for
$j=\lceil\log_2\log_2\frac{\mu}{\bar H\eps}\rceil$, and $K+j\le\frac{4\bar H\Delta}{\mu}+\log_2\log_2\frac{\mu}{\bar H\eps}+1$.

\emph{$\fstar>0$.} Let $c_{\bar H}=\max\{\fstar,\mu/\bar H\}$ and let $K$ count the indices with $f_k\ge\max\{2\fstar,\mu/\bar H\}$.
For them $\Delta_k\ge f_k/2$ and $16\bar Hf_k+2\mu\le18\bar Hf_k$, so $\Delta_k-\Delta_{k+1}\ge\frac{\mu}{36\bar H}$ and $K\le\frac{36\bar
H\Delta}{\mu}$. For $k\ge K$, $16\bar Hf_k+2\mu\le32\bar H\fstar+18\mu$ and $\Delta_K<c_{\bar H}$, so
$\Delta_{K+j}\le\bigl(1-\frac{1}{18+32\bar H\fstar/\mu}\bigr)^{j}c_{\bar H}\le\eps$ for $j\ge(18+\frac{32\bar
H\fstar}{\mu})\ln^{+}\frac{c_{\bar H}}{\eps}$.
\end{proof}

\subsection{The accelerated rate}

\begin{theorem}[General form of \cref{thm:accel}]\label{thm:accel-general}
Let \cref{ass:standing} hold, let $x^{*}\in\Xstar$ and $R=\norm{x_0-x^{*}}$, let $r$ and $\rho$ be the constants of
\cref{lem:pair}, and let $B\ge\sup_k\max\{\norm{x_k-x^{*}},\norm{v_k-x^{*}}\}$ (for instance, the diameter of $\dom g$). After
$K$ iterations of \cref{alg:agn},
\begin{equation}\label{eq:accel-general}
 \Delta_K\le\frac{2M_KR^{2}}{(K+1)^{2}}+\frac{M_K}{M_1}\Bigl(\frac{2rB^{2}}{K+1}+\frac{\rho B^{2}}{2}\Bigr).
\end{equation}
If the model is minorizing, the last term vanishes, no $B$ is needed, and $\Delta_K\le2\Hbar R^{2}/(K+1)^{2}$.
\end{theorem}

For $\rho>0$ the last term of \eqref{eq:accel-general} does not vanish as $K$ grows. The bound is then informative
only when $\rho B^{2}$ is small compared with the target accuracy, and stationarity is covered by
\cref{thm:transfer-general}(b). For the accelerated prox-linear method, \citet{drusvyatskiy2019efficiency} have the
constant $\tilde\mu>L$ in place of $M_K$, and $\max\{(\alpha t_0)^{-1},(\alpha\eta)^{-1}L\}$ with their backtracking
($\alpha,\eta\in(0,1)$), which does not decrease the curvature.

\begin{proof}
Fix $k\ge1$ and write $a=a_k$, $y=y_k$, $M=M_k$, $H=H_k$, $\psi_k$ for the objective of \eqref{eq:aux} at
$(y,v_{k-1})$ with $M$, $\hat w=(1-a)x_{k-1}+av_k$ and $\hat w^{*}=(1-a)x_{k-1}+ax^{*}$. Then
$\hat w-y=a(v_k-v_{k-1})$ and $\hat w^{*}-y=a(x^{*}-v_{k-1})$.

\emph{Step 1 (the step is dominated by the objective of the momentum step).} By the upper-model inequality of
\cref{lem:basic}(e) at $w=\hat w$, convexity of $g$ and $H\le M$,
\[
 f(z_k)\le\phi_y(\hat w)+g(\hat w)+\frac H2\norm{\hat w-y}^{2}\le\psi_k(v_k)+(1-a)g(x_{k-1}).
\]

\emph{Step 2 (strong convexity).} $\psi_k$ is $Ma^{2}$-strongly convex with minimizer $v_k$, so
$\psi_k(v_k)\le\psi_k(x^{*})-\frac{Ma^{2}}{2}\norm{x^{*}-v_k}^{2}$, and $\psi_k(x^{*})=\phi_y(\hat
w^{*})+ag(x^{*})+\frac{Ma^{2}}2\norm{x^{*}-v_{k-1}}^{2}$.

\emph{Step 3 (pair and chord).} By \eqref{eq:pair} at $(y,\hat w^{*})$ and the chord inequality of $\Phi$,
\[
 \phi_y(\hat w^{*})\le\Phi(\hat w^{*})+\frac r2a^{2}\norm{x^{*}-v_{k-1}}^{2}\le(1-a)\Phi(x_{k-1})+a\Phi(x^{*})+\frac
 r2a^{2}B^{2}+\frac\rho2a(1-a)B^{2}.
\]

\emph{Step 4 (one iteration).} Combining Steps 1--3 with $f(x_k)\le f(z_k)$ and writing $D_k=\norm{x^{*}-v_k}^{2}$,
\begin{equation}\label{eq:one-iter}
 \Delta_k\le(1-a_k)\Delta_{k-1}+\frac{M_ka_k^{2}}2(D_{k-1}-D_k)+e_k,\qquad e_k=\frac r2a_k^{2}B^{2}+\frac\rho2a_k(1-a_k)B^{2}.
\end{equation}

\emph{Step 5 (telescoping).} Let $P_k=\Delta_k/(M_ka_k^{2})+\frac12D_k$. For $k\ge2$,
$\frac{1-a_k}{a_k^{2}}=\frac{(k-1)(k+1)}{4}\le\frac{k^{2}}4=\frac1{a_{k-1}^{2}}$ and $M_k\ge M_{k-1}$, so dividing
\eqref{eq:one-iter} by $M_ka_k^{2}$ and using $\Delta_{k-1}\ge0$ gives $P_k\le P_{k-1}+e_k/(M_ka_k^{2})$. For $k=1$
we have $a_1=1$ and $P_1\le\frac12R^{2}+e_1/M_1$. Since $M_k\ge M_1$ and $\frac{1-a_k}{a_k}=\frac{k-1}2$,
\[
 P_K\le\frac{R^{2}}2+\frac{B^{2}}{M_1}\sum_{k=1}^{K}\Bigl(\frac r2+\frac{\rho(k-1)}4\Bigr)=\frac{R^{2}}2+\frac{B^{2}}{M_1}\Bigl(\frac{rK}2+\frac{\rho K(K-1)}8\Bigr).
\]
Finally $\Delta_K\le M_Ka_K^{2}P_K$ with $a_K^{2}=\frac4{(K+1)^{2}}$, and $\frac{K}{(K+1)^{2}}\le\frac1{K+1}$,
$\frac{K(K-1)}{(K+1)^{2}}\le1$ give \eqref{eq:accel-general}. If $r=0$, then $\rho=0$ by \cref{lem:pair}, $B$ is not used, and $M_K\le\bar H$ by
\cref{lem:backtracking}.
\end{proof}

The proof uses the comparison of \cref{alg:agn} only through $f(x_k)\le f(z_k)$, so it also holds for the method without
the comparison, which is used in the restarts below.

\subsection{Quarter restarts}

The quarter-restart method runs \cref{alg:agn} without the comparison (lines~7--12 become $x_k=z_k$) from a point
$\hat x_s$, stops the stage at the first $k$ with $f(x_k)-\fstar\le\frac14\bigl(f(\hat x_s)-\fstar\bigr)$, and restarts from
$\hat x_{s+1}=x_k$ with $v=\hat x_{s+1}$ and $M=0$.

\begin{theorem}[General form of \cref{thm:restart}]\label{thm:restart-general}
Let the model be minorizing, let $f(x)-\fstar\ge\kappa\dist(x,\Xstar)$ on $\Lev$, and let $\fstar$ be known. The
quarter-restart method reaches $f(x)-\fstar\le\eps$ after at most
\[
 4\sqrt2\,\sqrt{\frac{\Hbar\Delta}{\kappa^{2}}}+\log_2\log_2\frac{2\kappa^{2}}{\Hbar\eps}
\]
iterations, with one linearization each. Restarting after a decrease by the factor $q\in(0,1)$ instead gives the
constant $\sqrt{2/q}\,/(1-\sqrt q)$ in place of $4\sqrt2$, which is minimal at $q=\frac14$; halving gives $4+2\sqrt2$.
\end{theorem}

\begin{proof}
Let $\hat\Delta_s=f(\hat x_s)-\fstar$ and $c_s=\bar H\hat\Delta_s/\kappa^{2}$. Within stage $s$, \cref{thm:accel-general} with $r=0$ and
$x^{*}$ the projection of $\hat x_s$ onto $\Xstar$ gives, after $k$ iterations,
$f(x_k)-\fstar\le2\bar H\dist(\hat x_s,\Xstar)^{2}/(k+1)^{2}\le2\bar H\hat\Delta_s^{2}/(\kappa^{2}(k+1)^{2})$. This is at most
$\hat\Delta_s/4$ as soon as $(k+1)^{2}\ge8c_s$. Hence a stage has length $1$ if
$c_s\le\frac12$, and length less than $\sqrt{8c_s}$ otherwise. In both cases
$\hat\Delta_{s+1}\le\hat\Delta_s/4$, so $c_s\le4^{-s}c_0$.

\emph{Stages with $c_s>\frac12$.} Their total length is at most $\sum_{s\ge0}\sqrt{8c_04^{-s}}=2\sqrt{8c_0}=4\sqrt2\sqrt{\bar
H\Delta/\kappa^{2}}$.

\emph{Stages with $c_s\le\frac12$.} Each is one plain step from $\hat x_s$, because $a_1=1$ and $y_1=v_0=\hat x_s$. The model
is minorizing and the growth condition holds, so the LEB holds with constant $\kappa$ (\cref{lem:leb-examples}(b)), and
\eqref{eq:leb-family} with $t=1$ gives $\hat\Delta_{s+1}\le\frac{\bar H}{2\kappa^{2}}\hat\Delta_s^{2}$. The numbers
$\omega_s=c_s/2\le\frac14$ satisfy $\omega_{s+1}\le\omega_s^{2}$, so after $j$ such stages $\omega\le4^{-2^{j}}=2^{-2^{j+1}}$, which
is at most $\frac{\bar H\eps}{2\kappa^{2}}$ for $j+1\ge\log_2\log_2\frac{2\kappa^{2}}{\bar H\eps}$. Hence at most $\log_2\log_2\frac{2\kappa^{2}}{\bar H\eps}$ such stages are needed
(none if this number is not positive).

\emph{Other restart factors.} If a stage ends at the factor $q\in(0,1)$, its length is at most $\sqrt{2c_s/q}$ and
$c_s\le q^{s}c_0$, so the first phase costs at most $\sqrt{2/q}\,\sqrt{c_0}\sum_{s}q^{s/2}=\frac{\sqrt{2/q}}{1-\sqrt
q}\sqrt{c_0}$. With $\tau=\sqrt q$ this constant is $\sqrt2/(\tau(1-\tau))$, minimal at $\tau=\frac12$, that is $q=\frac14$,
where it equals $4\sqrt2$. At $q=\frac12$ it is $\frac{2}{1-1/\sqrt2}=4+2\sqrt2$.
\end{proof}

If the comparison of \cref{alg:agn} is kept inside each stage, \cref{thm:accel-general} still applies to every stage, the values $f(x_k)$
do not increase across restarts, and every iteration starts its step from a point not worse than the previous iterate. The
method then also inherits \cref{thm:transfer-general}, at the price of at most two linearizations per iteration.

\subsection{Uniform optimality}

\begin{corollary}\label{cor:uniform}
With a known $L$, the leading terms of the numbers of linearizations of \cref{alg:agn} exceed the
lower bounds of \cref{tab:det} for methods of GN type by at most the factor $3264$ for stationarity,
$204$ for nondegenerate systems and, as $\eps\to0$, $9.3$ for convex-like problems. \Cref{alg:agnr} has
half of the first two factors. The quarter-restart method is within the factor $13.9$ on sharp
convex-like problems at the lower-bound accuracy $\eps=\Delta/7$. Without knowledge of $L$ the factors are at most twice as large.
\end{corollary}

The factors are crude because the lower bounds have small constants. What matters is that one
method, \cref{alg:agn}, is within a constant factor of the first three lower bounds at once. The plain method
needs $\Omega(LR^{2}/\eps)$ linearizations on convex-like problems \citep{nesterov2018lectures},
and the accelerated prox-linear method has no bound on nondegenerate systems.

\paragraph{Limits of acceleration.} The lower bound of the second column of \cref{tab:det} shows that
on nondegenerate systems no method of GN type is faster than the GN method by more than a
constant. The purpose of acceleration there is not to gain but not to lose, and this is what the
transfer principle guarantees. The same holds for the methods \algname{ATS} and \algname{ATS-R}
with the one-step bounds of the method of three squares (\cref{app:ats}).

\subsection{Constants of \cref{cor:uniform}}

\begin{proof}[Proof of \cref{cor:uniform}]
\Cref{alg:agn} uses at most two linearizations per iteration and \cref{alg:agnr} one. Let $\Hbar=cL$, so that $c=1$ if
$L$ is known and $c=2$ in the setting of the main text, and let $\kappa^{2}=\mu$ for nondegenerate systems. We divide
the leading terms of our bounds by the lower bounds of \cref{tab:det}. For stationarity,
$2\cdot\frac{2cL\Delta}{\eps^{2}}\big/\frac{L\Delta}{816\eps^{2}}=3264\,c$. For nondegenerate systems,
$2\cdot\frac{2cL\Delta}{\mu}\big/\frac{L\Delta}{51\mu}=204\,c$. For minorizing models, as $\eps\to0$,
$2\sqrt{2cLR^{2}/\eps}\big/\sqrt{3LR^{2}/(32\eps)}=16\sqrt{c/3}<9.3\sqrt c$. Without the factor $2$ in front, the first
two numbers are the constants of \cref{alg:agnr}. For quarter restarts and the accuracy $\eps=\Delta/7$,
$4\sqrt2\sqrt c\big/\sqrt{1/6}=8\sqrt3\sqrt c<13.9\sqrt c$. Under the PL inequality with $\fstar=0$ the same computation
gives $2\cdot\frac{4cL\Delta}{\mu}\big/\frac{L\Delta}{51\mu}=408\,c$.
\end{proof}

\subsection{Accelerated three squares}
\label{app:ats}

\begin{lemma}[Three-squares defect]\label{lem:ts-defect}
For $\tau>0$ and $u\in\R^{m}$, $\norm u\le\frac\tau2+\frac{\norm u^{2}}{2\tau}=\norm u+\frac{(\tau-\norm u)^{2}}{2\tau}$. If
$\tau=\norm{F(y)}$ and $u=F(y)+aJ(y)(w-v)$, then $\frac\tau2+\frac{\norm u^{2}}{2\tau}\le\norm u+\frac{a^{2}\norm{J(y)}^{2}\norm{w-v}^{2}}{2\norm{F(y)}}$.
\end{lemma}

\begin{proof}
The identity is $\frac{\tau}{2}+\frac{\ell^{2}}{2\tau}-\ell=\frac{(\tau-\ell)^{2}}{2\tau}$ with $\ell=\norm u$, and
$\abs{\norm u-\norm{F(y)}}\le a\norm{J(y)}\norm{w-v}$.
\end{proof}

For \algname{ATS} the test and both steps use the upper model $q_\tau(F(y)+J(y)(z-y))$ with
$q_\tau(u)=\frac\tau2+\frac{\norm u^{2}}{2\tau}$. Since $q_\tau\ge\norm\cdot$, the model bound of \cref{lem:basic}(a) shows that the test with $q_\tau$ holds for every
$H\ge L/(1-\theta)$, so \cref{lem:backtracking} holds. Steps 1 and 2 of the proof of \cref{thm:accel-general} hold verbatim with $q_{\tau_k}$ in
place of $\phi$. In Step 3, \cref{lem:ts-defect} at $w=x^{*}$, $v=v_{k-1}$ adds
$\frac12a_k^{2}\norm{J(y_k)}^{2}B^{2}/\norm{F(y_k)}$, which is the pair term with $r$ replaced by
$r+\norm{J(y_k)}^{2}/\norm{F(y_k)}$. Hence \cref{thm:accel-general} holds for
\algname{ATS} with $r+\sup_k\norm{J(y_k)}^{2}/\norm{F(y_k)}$ in place of $r$: the accelerated rate survives away from
roots. The transfer argument uses only \eqref{eq:certify} and the one-step bounds of the three-squares step
(\cref{lem:pl-examples} and the remark after it), so \cref{thm:transfer-general}(a) holds for \algname{ATS} and
\algname{ATS-R}. For example, on a nondegenerate system the accepted three-squares step satisfies
$f(z)\le f-\frac{\mu}{4\Hbar}$ as long as $\Hbar f\ge\mu$, and $\frac{\Hbar f(z)}{\mu}\le\frac34\cdot\frac{\Hbar f}{\mu}$ and
$\frac{3\Hbar f(z)}{2\mu}\le\bigl(\frac{3\Hbar f}{2\mu}\bigr)^{2}$ afterwards. After at most $\frac{4\Hbar\Delta}{\mu}+2$
iterations the number $\frac{3\Hbar f(x_k)}{2\mu}$ is therefore at most $\frac{27}{32}$, and from then on it is squared in
every iteration.

\section{Proofs for Section~\ref{sec:inexact}}
\label{app:inexact}

\Cref{app:inexact-adaptive} treats the adaptive methods with a general inexact oracle, \cref{app:inexact-fixed}
proves \cref{thm:inexact}, \cref{app:nd-step} proves the bound \eqref{eq:nd-local} for nondegenerate systems, and
\cref{app:relative} treats relative errors.

\subsection{Adaptive methods with a general inexact oracle}
\label{app:inexact-adaptive}

\begin{definition}[Inexact oracle]\label{def:inexact}
A call at $u$ returns $\Fhat(u)$, $\Jhat(u)$ with $\norm{\Fhat(u)-F(u)}\le\eF$ and $\norm{\Jhat(u)-J(u)}\le\eJ$. The
\emph{measured model} $\mhat_u$ is \eqref{eq:model} with $\Fhat,\Jhat$. A value call at $z$ returns $\fhat(z)$ with
$\abs{\fhat(z)-f(z)}\le\ef$; if the values are computed from measured residuals, $\fhat=\phi(\Fhat)+g$, then
$\ef\le\eF$. The step $z$ minimizes $\mhat_u(\cdot)+\frac H2\norm{\cdot-u}^{2}$ up to $\xi^{x}$ in value, and the
momentum step $v$ minimizes the objective $\psi$ of \eqref{eq:aux}, built from $\Fhat,\Jhat$, in the sense
$\psi(v)+\frac{Ma^{2}}2\norm{w-v}^{2}\le\psi(w)+\xi^{v}$ for all $w$. The methods use measured values in the
comparisons and the test with an allowance $\beta\ge0$:
\begin{equation}\label{eq:test-inexact}
 \fhat(z)\le\mhat_u(z)+(1-\theta)\frac H2\norm{z-u}^{2}+\beta .
\end{equation}
\end{definition}

The error levels may change from call to call. In the bounds below they denote their maxima over the run, and
versions for a single iteration hold with the levels of that iteration. Since $\phi$ is $1$-Lipschitz, for all $w$,
\begin{equation}\label{eq:model-error}
 \abs{\mhat_u(w)-m_u(w)}\le\eF+\eJ\norm{w-u},\qquad
 \abs{\phi(\Fhat(y)+a\Jhat(y)(w-v))-\phi(F(y)+aJ(y)(w-v))}\le\eF+a\eJ\norm{w-v} .
\end{equation}

\begin{theorem}[Adaptive methods with inexact linearizations]\label{thm:inexact-adaptive}
Let \cref{ass:standing} hold, let $c>0$, $\beta\ge\eF+\ef+\frac{\eJ^{2}}{2c}$ and
$\bar H_c=\max\bigl\{H_0,\frac{2(L+c)}{1-\theta}\bigr\}$.
\begin{enumerate}\itemsep1pt
\item[(a)] The test \eqref{eq:test-inexact} holds for every $H\ge\frac{L+c}{1-\theta}$, so the accepted curvatures are at
most $\bar H_c$.
\item[(b)] Every accepted step from $u$ satisfies $f(z)\le f(u)-\frac12\Dec_{\bar H_c}(u)+E$ with
$E=\eF+\ef+\beta+\frac{\eJ^{2}}{\bar H_c}+\xi^{x}$. Hence both methods satisfy
$\min_{k\le N}\norm{G_{\bar H_c}(u_k)}^{2}\le4\bar H_c\bigl(\frac{\Delta}{N}+E+2\ef\bigr)$.
\item[(c)] In the setting of \cref{thm:accel-general}, $\Delta_K$ for \cref{alg:agn} is at most the right-hand side of
\eqref{eq:accel-general} plus
\[
 \frac{M_K}{M_1}\Bigl(\frac{K+3}{3}\bar E+\frac98\,\eJ B\Bigr),\qquad \bar E=\beta+\xi^{x}+\xi^{v}+\eF+3\ef .
\]
\item[(d)] Under the error bound every accepted step from $u$ satisfies, for all $t\in[0,1]$,
\[
 \Delta(z)\le\Bigl(1-t\bigl(1-\tfrac{\eJ}\kappa\bigr)\Bigr)\Delta(u)+\frac{\bar H_ct^{2}\Delta(u)^{2}}{2\kappa^{2}}+\eF+\ef+\beta+\xi^{x}.
\]
\end{enumerate}
\end{theorem}

The allowance $\beta$ contains the term $\frac{\eJ^{2}}{2c}$. In (c) this second-order effect of the Jacobian error is
part of $\bar E$ and accumulates with the factor $\frac{K+3}{3}$, like the residual errors, while the first-order
term $\eJ B$ does not accumulate. In (d) the Jacobian error changes the contraction factor and, through $\beta$,
leaves a floor of order $\eJ^{2}/c$; \cref{lem:nd-step} removes this floor for nondegenerate systems. A single
model error $\delta_{\rm m}$ that does not distinguish residuals from Jacobians would give $2K\delta_{\rm m}$ in (c)
\citep{devolder2014first,yudin2026optimal}.

\begin{proof}[Proof of \cref{thm:inexact-adaptive}]
(a) Let $s=\norm{z-u}$. By \cref{lem:basic}(a), \eqref{eq:model-error} and $\eJ s\le\frac{\eJ^{2}}{2c}+\frac c2s^{2}$,
\[
 \fhat(z)\le f(z)+\ef\le m_u(z)+\frac L2s^{2}+\ef\le\mhat_u(z)+\eF+\ef+\frac{\eJ^{2}}{2c}+\frac{L+c}2s^{2},
\]
which is at most the right-hand side of \eqref{eq:test-inexact} if $\beta\ge \eF+\ef+\frac{\eJ^{2}}{2c}$ and $(1-\theta)H\ge L+c$. The bound on accepted curvatures follows as in \cref{lem:backtracking}.

(b) Let $T=T_{\bar H_c}(u)$ be the exact step at the curvature $\bar H_c$, $t=\norm{T-u}$ and $s=\norm{z-u}$. By
$f\le\fhat+\ef$, the test, the inexact solve, $H\le\bar H_c$ (part (a)) and \eqref{eq:model-error},
\begin{align*}
 f(z)&\le\fhat(z)+\ef\le\mhat_u(z)+\frac H2s^{2}+\beta+\ef\le\mhat_u(T)+\frac H2t^{2}+\xi^{x}+\beta+\ef\\
 &\le m_u(T)+\frac{\bar H_c}2t^{2}+\eJ t+\eF+\xi^{x}+\beta+\ef=f(u)-\Dec_{\bar H_c}(u)+\eJ t+\eF+\ef+\beta+\xi^{x}.
\end{align*}
By \cref{lem:basic}(b), $\frac{\bar H_c}2t^{2}\le\Dec_{\bar H_c}(u)$, so $\eJ t\le\frac{\bar H_c}4t^{2}+\frac{\eJ^{2}}{\bar H_c}\le\frac12\Dec_{\bar
H_c}(u)+\frac{\eJ^{2}}{\bar H_c}$, which proves the first claim. Comparing with $T_{2\bar H_c}(u)$ instead, and using $2\Dec_{2\bar H_c}\ge\Dec_{\bar
H_c}$, improves $\frac{\eJ^{2}}{\bar H_c}$ to $\frac{\eJ^{2}}{2\bar H_c}$.

With measured comparisons, $\fhat(y_k)\le\fhat(x_{k-1})$ implies $f(y_k)\le f(x_{k-1})+2\ef$, and choosing $x_k$ by
measured values gives $f(x_k)\le\min\{f(z_k),f(w_k)\}+2\ef$. In either branch of either method, therefore,
\begin{equation}\label{eq:inexact-certified}
 f(x_k)\le f(x_{k-1})-\frac12\Dec_{\bar H_c}(u_k)+E_k+2e_{f,k} .
\end{equation}
Summing, $\frac12\sum_{k\le N}\Dec_{\bar H_c}(u_k)\le f(x_0)-f(x_N)+N(E+2\ef)\le\Delta+N(E+2\ef)$, and
$\norm{G_{\bar H_c}(u_k)}^{2}\le2\bar H_c\Dec_{\bar H_c}(u_k)$ gives the stationarity bound.

(c) We repeat Steps 1--5 of the proof of \cref{thm:accel-general} with measured quantities, with the notation used there and
$\hat\psi_k$ the measured objective of the momentum step. Step~1: by $f\le\fhat+\ef$, \eqref{eq:test-inexact} and the inexact
solve at the comparison point $\hat w$,
$f(z_k)\le\hat\psi_k(v_k)+(1-a)g(x_{k-1})+\xi^{x}+\beta+\ef$. Step~2: by the definition of $\xi^{v}$,
$\hat\psi_k(v_k)\le\hat\psi_k(x^{*})-\frac{Ma^{2}}2D_k+\xi^{v}$. Step~3: by the second bound in \eqref{eq:model-error},
the loss term of $\hat\psi_k(x^{*})$ is at most $\phi_y(\hat w^{*})+\eF+a\eJ B$, and the pair and chord bounds are unchanged.
Finally $f(x_k)\le f(z_k)+2\ef$ by the measured comparison. Hence \eqref{eq:one-iter} holds with $e_k$ replaced by
$e_k+\bar E+a_k\eJ B$. In Step~5 the
additional terms contribute $M_Ka_K^{2}\sum_{k\le K}\frac{\bar E+a_k\eJ B}{M_ka_k^{2}}\le\frac{M_K}{M_1}\bigl(\bar Ea_K^{2}\sum_{k\le
K}a_k^{-2}+\eJ Ba_K^{2}\sum_{k\le K}a_k^{-1}\bigr)$. Here
\[
 a_K^{2}\sum_{k=1}^{K}\frac1{a_k^{2}}=\frac{\sum_{j=2}^{K+1}j^{2}}{(K+1)^{2}}=\frac{(K+1)(K+2)(2K+3)-6}{6(K+1)^{2}}\le\frac{K+3}3,
 \qquad a_K^{2}\sum_{k=1}^{K}\frac1{a_k}=\frac{K(K+3)}{(K+1)^{2}}\le\frac98,
\]
the first because $\frac{(K+2)(2K+3)}{6}-\frac1{K+1}\le\frac{(K+3)(K+1)}{3}$ and the second because
$\frac{K(K+3)}{(K+1)^{2}}=1+\frac{K-1}{(K+1)^{2}}$ is maximal at $K=3$.

(d) Let $w$ be the LEB point of $u$, $w_t=u+t(w-u)$ and $s=\norm{z-u}$. As in (b),
$f(z)\le\mhat_u(w_t)+\frac H2\norm{w_t-u}^{2}+\xi^{x}+\beta+\ef$, and by \eqref{eq:model-error}, convexity of $m_u$ and the LEB,
\[
 \mhat_u(w_t)\le(1-t)f(u)+t\fstar+\eF+\eJ t\frac{\Delta(u)}\kappa,\qquad\frac H2\norm{w_t-u}^{2}\le\frac{\bar H_ct^{2}\Delta(u)^{2}}{2\kappa^{2}},
\]
which gives the claim.
\end{proof}

\paragraph{Level sets.} In \cref{thm:inexact-adaptive}(d) and \cref{cor:relative} the LEB and the model PL inequality are used at the
points $u_k$. With measured values, $f(u_k)\le f(x_{k-1})+2e_{f,k}$, and $f(x_k)$ can exceed $f(x_{k-1})$ by the errors, so $u_k$
need not lie in $\Lev$. We therefore assume these conditions on the enlarged set
$\{x:\ f(x)-\fstar\le D+2\sup_ke_{f,k}\}$, where $D=\Delta$ in \cref{cor:relative}(a) and $D=\max\{\Delta,\frac{\alpha+\nu\eta\fstar}{\ell-\eta}\}$ in
\cref{cor:relative}(b). Induction on $k$ shows $\Delta_k\le D$ in both cases. With exact values ($\ef=0$) and errors relative in
the sense of Polyak, $u_k\in\Lev$.

\subsection{Fixed curvature: proof of \cref{thm:inexact}}
\label{app:inexact-fixed}

In \cref{thm:inexact} every step uses the curvature $2L$, there is no test, the subproblems are solved exactly, and
the values are $\fhat=\phi(\Fhat)+g$, so that $\abs{\fhat-f}\le\eF$.

\begin{lemma}[Inexact upper-model inequality]\label{lem:star}
Let $z$ minimize $\mhat_u(\cdot)+L\norm{\cdot-u}^{2}$. Then for all $w\in\dom g$
\begin{align}
 f(z)&\le\mhat_u(w)+L\norm{w-u}^{2}+\eF+\frac{\eJ^{2}}{2L},\label{eq:star-hat}\\
 f(z)&\le m_u(w)+L\norm{w-u}^{2}+\eJ\norm{w-u}+2\eF+\frac{\eJ^{2}}{2L}.\label{eq:star}
\end{align}
\end{lemma}

\begin{proof}
Let $s=\norm{z-u}$. By \cref{lem:basic}(a), \eqref{eq:model-error} and $\eJ s\le\frac{\eJ^{2}}{2L}+\frac L2s^{2}$,
\[
 f(z)\le m_u(z)+\frac L2s^{2}\le\mhat_u(z)+\eF+\eJ s+\frac L2s^{2}\le\mhat_u(z)+Ls^{2}+\eF+\frac{\eJ^{2}}{2L}.
\]
The point $z$ minimizes $\mhat_u(\cdot)+L\norm{\cdot-u}^{2}$, which gives \eqref{eq:star-hat}, and
\eqref{eq:model-error} at $w$ gives \eqref{eq:star}.
\end{proof}

\begin{proof}[Proof of \cref{thm:inexact}]
\emph{(a)} Let $T=T_{2L}(u)$ and $t=\norm{T-u}$. Then $m_u(T)+Lt^{2}=f(u)-\Dec_{2L}(u)$ and
$Lt^{2}\le\Dec_{2L}(u)$ by \cref{lem:basic}(b), so $\eJ t\le\frac L2t^{2}+\frac{\eJ^{2}}{2L}\le\frac12\Dec_{2L}(u)+\frac{\eJ^{2}}{2L}$.
With $w=T$ in \eqref{eq:star},
\begin{equation}\label{eq:fixed-descent}
 f(z)\le f(u)-\frac12\Dec_{2L}(u)+2\eF+\frac{\eJ^{2}}{L}.
\end{equation}
In iteration $k$ the comparison selects a base $u_k$ with $\fhat(u_k)\le\fhat(x_{k-1})$, hence
$f(u_k)\le f(x_{k-1})+2\eF$, and \cref{alg:agn} chooses between two points by their measured values, hence
$f(x_k)\le f(\bar z_k)+2\eF$ for the step $\bar z_k$ from $u_k$. With \eqref{eq:fixed-descent},
\[
 f(x_k)\le f(x_{k-1})-\frac12\Dec_{2L}(u_k)+6\eF+\frac{\eJ^{2}}{L}.
\]
Summing over $k\le N$ and using $f(x_N)\ge\fstar$ gives
$\min_{k\le N}\Dec_{2L}(u_k)\le\frac{2\Delta}{N}+12\eF+\frac{2\eJ^{2}}{L}$, and
$\norm{G_{2L}(u)}^{2}\le4L\,\Dec_{2L}(u)$ by \cref{lem:basic}(b).

\emph{(b), first bound.} Let $w$ be the point of \eqref{eq:leb} for $u$ and $w_t=u+t(w-u)$. Convexity of $m_u$ and
$m_u(u)=f(u)$ give $m_u(w_t)\le(1-t)f(u)+t\fstar$, and $\norm{w_t-u}\le t\Delta(u)/\kappa$. Inserting $w_t$ into
\eqref{eq:star} gives the claim. The second bound of (b) is \cref{lem:nd-step} below with $\gamma=1$, $\mu=\kappa^{2}$
and $H=2L$.

\emph{(c)} We repeat the proof of \cref{thm:accel-general} with $M_k=H_k=2L$ and measured quantities. Let
$\hat\psi_k$ be the objective of \eqref{eq:aux} built from $\Fhat(y_k),\Jhat(y_k)$, and use the notation of that
proof. By \eqref{eq:star-hat} at $w=\hat w$ and the convexity of $g$,
$f(z_k)\le\hat\psi_k(v_k)+(1-a)g(x_{k-1})+\eF+\frac{\eJ^{2}}{2L}$. By strong convexity,
$\hat\psi_k(v_k)\le\hat\psi_k(x^{*})-La^{2}D_k$. By the second bound in \eqref{eq:model-error}, the loss term of
$\hat\psi_k(x^{*})$ is at most $\phi_y(\hat w^{*})+\eF+a\eJ B$, and
$\phi_y(\hat w^{*})\le(1-a)\phi_y(x_{k-1})+a\phi_y(x^{*})$ with $\phi_y+g\le f$ because the model is minorizing.
Finally $f(x_k)\le f(z_k)+2\eF$. Together,
\[
 \Delta_k\le(1-a_k)\Delta_{k-1}+La_k^{2}(D_{k-1}-D_k)+4\eF+\frac{\eJ^{2}}{2L}+a_k\eJ B .
\]
Dividing by $2La_k^{2}$ and summing as in Step~5 of the proof of \cref{thm:accel-general} gives
\[
 \Delta_K\le\frac{4LR^{2}}{(K+1)^{2}}+\Bigl(4\eF+\frac{\eJ^{2}}{2L}\Bigr)a_K^{2}\sum_{k=1}^{K}\frac1{a_k^{2}}+\eJ B\,a_K^{2}\sum_{k=1}^{K}\frac1{a_k},
\]
and the two sums are at most $\frac{K+3}{3}$ and $\frac98$ by the computation in the proof of
\cref{thm:inexact-adaptive}(c).
\end{proof}

\paragraph{Sufficient accuracies.} \Cref{tab:accuracy} lists accuracies that suffice for the three goals of
\cref{thm:inexact}; the arithmetic follows the table.

\begin{table}[H]
\caption{Accuracies of the linearizations that suffice for the goal by \cref{thm:inexact} and by the
schedule of \cref{thm:root}. In the last row $K=\sqrt{12LR^{2}/\eps}$, and the Jacobian error must also
satisfy $\eJ^{2}\le L\eps/(K+3)$.}
\label{tab:accuracy}
\centering\small
\renewcommand{\arraystretch}{1.5}
\begin{tabular}{@{}>{\raggedright\arraybackslash}p{3.3cm}cc@{}}
\toprule
Goal & $\eF$ (residual) & $\eJ$ (Jacobian)\\
\midrule
Any problem:\newline $\norm{G_{2L}(x)}\le\eps$ & $\dfrac{\eps^{2}}{144L}$ & $\dfrac{\eps}{5}$\\
Nondegenerate system:\newline $\norm{F(x)}\le\eps$ & $\min\Bigl\{\dfrac{\eps}{16},\dfrac{\kappa^{2}}{200L}\Bigr\}$ & $\dfrac{\kappa}{10}$\\
Convex-like, \algname{AGN}:\newline $f(x)-\fstar\le\eps$ & $\dfrac{\eps}{8(K+3)}$ & $\dfrac{\eps}{4B}$\\
\bottomrule
\end{tabular}
\end{table}

\paragraph{The accuracies of \cref{tab:accuracy}.} \emph{First row.} With $\eF=\frac{\eps^{2}}{144L}$ and
$\eJ=\frac\eps5$, part (a) gives
$\min_{k\le N}\norm{G_{2L}(u_k)}^{2}\le\frac{8L\Delta}{N}+\frac{\eps^{2}}3+\frac{8\eps^{2}}{25}\le\eps^{2}$ for
$N\ge24L\Delta/\eps^{2}$. \emph{Second row.} The schedule \eqref{eq:schedule} with $H=2L$ and $\gamma=1$ asks for
$\eJ\le\frac\kappa{10}$, for the residual accuracy $\frac{\kappa^{2}}{200L}$ in the first phase, and for
$\frac{\tau_j}{16}>\frac\eps{16}$ in the second phase, because $\tau_j>\eps$ for $j<J$. \emph{Third row.} Let $K\ge\sqrt{12LR^{2}/\eps}$, $\eF\le\frac{\eps}{8(K+3)}$, $\eJ\le\frac{\eps}{4B}$ and
$\eJ^{2}\le\frac{L\eps}{K+3}$. The four terms of part (c) are then at most $\frac\eps3$, $\frac\eps6$, $\frac\eps6$ and
$\frac{9\eps}{32}$, and their sum is less than $\eps$.

\subsection{Nondegenerate systems: no floor from the Jacobian error}
\label{app:nd-step}

\begin{lemma}[Inexact step at a nondegenerate point]\label{lem:nd-step}
Let $g=0$, let $\phi$ be $\gamma$-sharp, let $J(u)J(u)^{\T}\succeq\mu I$ and $\eJ<\sqrt\mu$, and let $z=u+d$, where $d$
minimizes $\phi\bigl(\Fhat(u)+\Jhat(u)d\bigr)+\frac H2\norm d^{2}$ for some $H\ge L$. Then
\begin{align}
 \norm d&\le\frac{\norm{F(u)}+\eF}{\sqrt\mu-\eJ},\label{eq:nd-length}\\
 f(z)&\le\eF+\eJ\,\frac{\norm{F(u)}+\eF}{\sqrt\mu-\eJ}+\frac H2\Bigl(\frac{\norm{F(u)}+\eF}{\sqrt\mu-\eJ}\Bigr)^{2}.\label{eq:nd-value}
\end{align}
Since $\norm{F(u)}\le f(u)/\gamma$, the right-hand side of \eqref{eq:nd-value} is at most
\[
 \eF+\frac{\eJ}{\kappa_J}\bigl(f(u)+\gamma\eF\bigr)+\frac{H}{2\kappa_J^{2}}\bigl(f(u)+\gamma\eF\bigr)^{2},\qquad\kappa_J=\gamma\bigl(\sqrt\mu-\eJ\bigr).
\]
\end{lemma}

\begin{proof}
Write $\Fhat=\Fhat(u)$, $\Jhat=\Jhat(u)$ and $\hat Q(d')=\phi(\Fhat+\Jhat d')+\frac H2\norm{d'}^{2}$. The smallest singular
value of $J(u)$ is at least $\sqrt\mu$, so that of $\Jhat$ is at least $\sqrt\mu-\eJ>0$ by Weyl's inequality. Hence
$\Jhat\Jhat^{\T}$ is invertible, and $\hat d=-\Jhat^{\T}(\Jhat\Jhat^{\T})^{-1}\Fhat$ satisfies
\[
 \Fhat+\Jhat\hat d=0,\qquad\norm{\hat d}\le\frac{\norm{\Fhat}}{\sqrt\mu-\eJ}\le\frac{\norm{F(u)}+\eF}{\sqrt\mu-\eJ}.
\]
Since $d$ minimizes $\hat Q$ and $\phi(0)=0$,
\begin{equation}\label{eq:nd-compare}
 \phi(\Fhat+\Jhat d)+\frac H2\norm d^{2}\le\hat Q(\hat d)=\frac H2\norm{\hat d}^{2}.
\end{equation}
As $\phi\ge0$, this gives $\norm d\le\norm{\hat d}$, which is \eqref{eq:nd-length}. By \cref{lem:basic}(a),
\eqref{eq:model-error}, \eqref{eq:nd-compare}, $H\ge L$ and $\norm d\le\norm{\hat d}$,
\begin{align*}
 f(z)&\le\phi\bigl(F(u)+J(u)d\bigr)+\frac L2\norm d^{2}\le\phi(\Fhat+\Jhat d)+\eF+\eJ\norm d+\frac L2\norm d^{2}\\
 &\le\frac H2\norm{\hat d}^{2}-\frac{H-L}{2}\norm d^{2}+\eF+\eJ\norm d\le\frac H2\norm{\hat d}^{2}+\eF+\eJ\norm{\hat d},
\end{align*}
which is \eqref{eq:nd-value}.
\end{proof}

The lemma does not use a test, and the bound on $\norm d$ is what distinguishes it from
\cref{thm:inexact-adaptive}(d): there the tilt $\eJ\norm d$ of the model is bounded through the quadratic term, which
costs $\eJ^{2}/(2c)$, and here through the length of the step, which is proportional to the residual. We checked
\eqref{eq:nd-length}, \eqref{eq:nd-value}, the first bound of \cref{thm:inexact}(b) and \cref{lem:root-step}
numerically on several thousand random systems (script \texttt{experiments/check\_new\_lemmas.py}); no violation
occurred.

\subsection{Relative and mixed errors}
\label{app:relative}

Let $E_k^{+}=E_k+2e_{f,k}$ collect all errors of iteration $k$, with $E_k$ the quantity $E$ of
\cref{thm:inexact-adaptive}(b) for the error levels of that iteration. The errors are \emph{relative} in the sense
of \citet{polyak1987introduction} if $E_k^{+}\le\eta\,\Dec_{\bar H_c}(u_k)$, a fraction of the model decrease (the analog
of a gradient error $\norm{\hat g-\nabla f}\le\eta\norm{\nabla f}$); in the sense of \citet{nemirovski1983problem}, who
measure accuracy relative to the variation of $f$, if $E_k^{+}\le\eta\Delta_{k-1}$; and in the relative scale of
\citet{nesterov2009unconstrained} if $f\ge0$ and $E_k^{+}\le\eta f(x_{k-1})$. For instance, residual errors
$\norm{\Fhat-F}\le\eta\norm F$ with a $\gamma$-sharp $\phi$ and $g\ge0$ give $\eF\le\eta f/\gamma$. The errors are
\emph{mixed} if an absolute part $\alpha$ is added.

\begin{corollary}[Relative and mixed errors]\label{cor:relative}
Let the model PL inequality hold and $\ell=\frac\lambda2\min\{1,H_{\rm ref}/\bar H_c\}$.
\begin{enumerate}\itemsep1pt
\item[(a)] Let the errors be of Polyak type with $\eta<\frac12$. Then
$f(x_k)\le f(x_{k-1})-(\frac12-\eta)\Dec_{\bar H_c}(u_k)$. Hence
$\min_{k\le N}\norm{G_{\bar H_c}(u_k)}^{2}\le\frac{4\bar H_c\Delta}{(1-2\eta)N}$ (this part does not need the PL inequality), and
$\Delta_N\le(1+(1-2\eta)\ell)^{-N}\Delta$: there is no floor.
\item[(b)] Let $E_k^{+}\le\alpha+\eta(\Delta_{k-1}+\nu\fstar)$ with $\eta<\ell$, where $\nu=0$ for errors of
Nemirovski--Yudin type and $\nu=1$ for errors in Nesterov's relative scale. Then
\[
 \Delta_N\le(1-\ell+\eta)^{N}\Delta+\frac{\alpha+\nu\eta\fstar}{\ell-\eta}.
\]
\end{enumerate}
\end{corollary}

Thus relative errors leave no floor at a root in all three senses. The floors of absolute parts and of errors in
Nesterov's scale with $\fstar>0$ cannot be removed: with mixed errors the best accuracy after $k$ observations is
known exactly (\cref{thm:interval}), and for $\fstar>0$ residual errors relative in Nesterov's scale force an
excess of order $\eta\fstar$ for $\phi=\norm\cdot_1$ and of order $\eta^{2}\fstar$ for $\phi=\norm\cdot$
(\cref{prop:relative-lower}). For the Euclidean norm the floor of (b) is thus of first order in $\eta$ and the lower
bound of second order.

\begin{proof}[Proof of \cref{cor:relative}]
By the model PL inequality and \cref{lem:basic}(c), as in the proof of \cref{thm:transfer-general}(d),
$\frac12\Dec_{\bar H_c}(u)\ge\frac\lambda2\min\{1,H_{\rm ref}/\bar H_c\}\Delta(u)=\ell\Delta(u)$.

(a) By \eqref{eq:inexact-certified} and $E_k^{+}\le\eta\Dec_{\bar H_c}(u_k)$,
$f(x_k)\le f(x_{k-1})-(\frac12-\eta)\Dec_{\bar H_c}(u_k)$. Summing and using $\norm{G_{\bar H_c}}^{2}\le2\bar H_c\Dec_{\bar H_c}$
gives the stationarity bound. The same certificate from $u_k$, $f(x_k)\le f(u_k)-(\frac12-\eta)\Dec_{\bar H_c}(u_k)$, shows
$\Delta_k\le\Delta(u_k)$. Hence $\Delta_k\le\Delta_{k-1}-(1-2\eta)\ell\Delta(u_k)\le\Delta_{k-1}-(1-2\eta)\ell\Delta_k$, that is,
$\Delta_k\le\Delta_{k-1}/(1+(1-2\eta)\ell)$.

(b) If the comparison succeeds, $\Delta_k\le(1-\ell)\Delta(y_k)+E_k\le(1-\ell)\Delta_{k-1}+E_k+2e_{f,k}$ by (b) of
\cref{thm:inexact-adaptive} and $\Delta(y_k)\le\Delta_{k-1}+2e_{f,k}$; otherwise $\Delta_k\le\Delta(w_k)+2e_{f,k}\le(1-\ell)\Delta_{k-1}+E_k^{+}$.
Thus $\Delta_k\le(1-\ell)\Delta_{k-1}+E_k^{+}\le(1-\ell+\eta)\Delta_{k-1}+\alpha+\nu\eta\fstar$, and unrolling,
$\Delta_N\le(1-\ell+\eta)^{N}\Delta+(\alpha+\nu\eta\fstar)\sum_{j<N}(1-\ell+\eta)^{j}$.
\end{proof}

\begin{proposition}[Floors under relative residual errors]\label{prop:relative-lower}
Let $\eta\in(0,1]$, $n=1$, $m=2$, $g=0$ and $F_\pm(x)=(x\mp\eta,\,1)$. At every query $x$ the observations
$\Fhat(x)=(x,1)$, $\Jhat(x)=(1,0)^{\T}$ and $\fhat(x)=\phi(\Fhat(x))$ are admissible for both instances:
$\norm{\Fhat(x)-F_\pm(x)}=\eta\le\eta\norm{F_\pm(x)}$, $\Jhat=J$ and $\abs{\fhat(x)-f_\pm(x)}\le\eta\le\eta f_\pm(x)$. For
$\phi=\norm\cdot_1$, $\fstar=1$ on both instances and every output $\hat x$ has $\max_\pm\bigl(f_\pm(\hat x)-\fstar\bigr)\ge\eta=\eta\fstar$.
For $\phi=\norm\cdot$, $\fstar=1$ and $\max_\pm\bigl(f_\pm(\hat x)-\fstar\bigr)\ge\sqrt{1+\eta^{2}}-1\ge\frac{\eta^{2}}{1+\sqrt2}$.
\end{proposition}

\begin{proof}
The admissibility claims follow from $\norm{F_\pm(x)}\ge1$ and the $1$-Lipschitz continuity of the norms in the
coordinate $x$. The two instances produce identical transcripts, so every method returns the same $\hat x$ on both, and
$\max_\pm\abs{\hat x\mp\eta}\ge\eta$. For $\phi=\norm\cdot_1$ this is the
excess; for $\phi=\norm\cdot$ the excess is $\sqrt{(\hat x\mp\eta)^{2}+1}-1\ge\sqrt{\eta^{2}+1}-1=\eta^{2}/(\sqrt{1+\eta^{2}}+1)$.
\end{proof}

The $\ell_1$ norm on $\R^{2}$ is $\sqrt2$-Lipschitz. Dividing $\phi$ by $\sqrt2$ gives an instance of \cref{ass:standing}
with the same ratio of the excess to $\fstar$. The Jacobians are constant, so any $L>0$ is admissible.

\subsection{Selecting a point from saved models}

\begin{lemma}[Selection]\label{lem:select}
Let $M>0$, let $u_1,\dots,u_N$ be the visited points, and let the measured linearizations at them have errors at most $\eF$ and $\eJ$. Let
$\hat T_k$ and $T_k$ minimize the measured and the exact $Q_{u_k,M}$, $\hat s_k=\norm{\hat T_k-u_k}$ and
$\hat k\in\argmin_k\hat s_k$. Then
\[
 \norm{G_M(u_{\hat k})}^{2}\le16\min_{k\le N}\norm{G_M(u_k)}^{2}+40M\eF+50\eJ^{2}.
\]
\end{lemma}

\begin{proof}
Fix $k$, put $h=\norm{T_k-\hat T_k}$, $s=\hat s_k$ and $t=\norm{T_k-u_k}$. Adding the strong-convexity inequalities of the
exact and the measured objective at their minimizers, and using \eqref{eq:model-error},
$Mh^{2}\le2\eF+\eJ(s+t)$. Since $t\le s+h$, this gives $Mh^{2}\le2\eF+\eJ(2s+h)$, and with $\eJ h\le\frac M2h^{2}+\frac{\eJ^{2}}{2M}$ and
$8M\eJ s\le2M^{2}s^{2}+8\eJ^{2}$,
\[
 M^{2}t^{2}\le2M^{2}s^{2}+2M^{2}h^{2}\le4M^{2}s^{2}+8M\eF+10\eJ^{2}.
\]
Exchanging the roles of the two minimizers gives
$M^{2}s^{2}\le4M^{2}t^{2}+8M\eF+10\eJ^{2}$. With $\norm{G_M(u_k)}=Mt$, the minimality of $\hat s_{\hat k}$ gives the claim.
\end{proof}

No new oracle call is needed: the saved measured linearizations are reused, and one subproblem per visited point is
solved at the common curvature $M$. If $\bar H_c$ is unknown, $M=M_N$ (the largest accepted curvature) can be used. Since
$\norm{T_H(u)-u}$ is nonincreasing in $H$ (\cref{lem:basic}(d)), $\norm{G_{\bar H_c}(u)}\le\frac{\bar H_c}{M_N}\norm{G_{M_N}(u)}$.

\section{Proofs for Section~\ref{sec:stochastic}: Sampled Linearizations}
\label{app:stochastic}

Here $F$ and $J$ are means of samples, either over a finite population, $F=\frac1T\sum_{i\le T}F_i$, or over a
distribution, $F=\E_\zeta F(\cdot,\zeta)$. A generic estimated quantity $Z$ is either $F(u)\in\R^{m}$ or
$J(u)\in\R^{m\times n}$, and we measure matrices in the Frobenius norm, which bounds the spectral norm of
\cref{def:inexact}. Both are Euclidean spaces. Residual calls estimate $F(z)$ and return
$\fhat(z)=\phi(\Fhat(z))+g(z)$, so $\ef\le\norm{\Fhat(z)-F(z)}$ because $\phi$ is $1$-Lipschitz.

\subsection{Sampling without replacement}

\begin{lemma}[Finite population]\label{lem:finite}
Let $z_1,\dots,z_T$ be points of a Euclidean space, $T\ge2$, $\bar z=\frac1T\sum_iz_i$ and $\sigma^{2}=\frac1T\sum_i\norm{z_i-\bar z}^{2}$, and let
$S$ be a uniformly random subset of $\{1,\dots,T\}$ of size $b\in[1,T]$. Then
\begin{equation}\label{eq:finite}
 \E\Bigl\|\frac1b\sum_{i\in S}z_i-\bar z\Bigr\|^{2}=\frac{\sigma^{2}(T-b)}{b(T-1)} .
\end{equation}
In particular the mean squared error is at most $e^{2}$ if and only if
$b\ge T\sigma^{2}/(\sigma^{2}+(T-1)e^{2})$. The right-hand side of \eqref{eq:finite} is also the minimax risk over all
adaptive designs that observe $b$ distinct terms (\cref{prop:finite-minimax}).
\end{lemma}

\begin{proof}
Let $w_i=z_i-\bar z$, so $\sum_iw_i=0$ and $\sum_{i\ne j}\ip{w_i}{w_j}=-\sum_i\norm{w_i}^{2}$. Since $\Prob(i\in S)=\frac bT$ and
$\Prob(i,j\in S)=\frac{b(b-1)}{T(T-1)}$ for $i\ne j$,
\[
 \E\Bigl\|\frac1b\sum_{i\in S}w_i\Bigr\|^{2}=\frac1{b^{2}}\Bigl(\frac bT-\frac{b(b-1)}{T(T-1)}\Bigr)\sum_i\norm{w_i}^{2}=\frac{T-b}{b(T-1)}\cdot\frac1T\sum_i\norm{w_i}^{2}.
\]
The last claim is a rearrangement.
\end{proof}

For confidence bounds, draw $k$ independent blocks, each a uniformly random $b$-subset. By \cref{lem:finite} and Chebyshev's
inequality each block mean is farther than $R=\sqrt8\,\sigma\sqrt{(T-b)/(b(T-1))}$ from $\bar z$ with probability at most $\frac18$, so
steps (3) and (4) of the proof of \cref{lem:mom} give the radius $3R$ with probability $1-2^{-k/2}$. The radius vanishes at
$b=T$: a full batch is exact, so the batches saturate at the number of terms. A single block drawn \emph{with} replacement has
mean squared error $\sigma^{2}/b$ instead, which does not vanish for $b\ge T$.

\subsection{Heavy tails}

\begin{lemma}[Median of means]\label{lem:mom}
Let $Z_1,\dots,Z_{kb}$ be independent copies of a random vector $Z$ in a Euclidean space with $\E\norm{Z-\E Z}^{t}\le\sigma^{t}$,
$t\in(1,2]$, and let $k$ be odd. Let $\mu_1,\dots,\mu_k$ be the means of $k$ disjoint blocks of $b$ samples, and let $\hat\jmath$ minimize
over $j$ the median of the $k$ numbers $\norm{\mu_j-\mu_i}$, $i\le k$ (the zero distance to itself included). Then
\[
 \Prob\Bigl(\norm{\mu_{\hat\jmath}-\E Z}\le6\cdot8^{1/t}\sigma b^{-(1-1/t)}\Bigr)\ge1-2^{-k/2}.
\]
\end{lemma}

\begin{proof}
(1) \emph{Block moments.} Let $Y$ be a centered random vector with $\E\norm Y^{t}<\infty$ and $x$ a fixed vector. By the
parallelogram law and the concavity of $s\mapsto s^{t/2}$,
$\norm{x+y}^{t}+\norm{x-y}^{t}\le2\bigl(\norm x^{2}+\norm y^{2}\bigr)^{t/2}\le2\bigl(\norm x^{t}+\norm y^{t}\bigr)$ for all $y$,
and by Jensen's inequality $\norm x^{t}=\norm{\E(x-Y)}^{t}\le\E\norm{x-Y}^{t}$. Taking expectations in the first
inequality at $y=Y$ and subtracting the second gives
\[
 \E\norm{x+Y}^{t}\le\norm x^{t}+2\,\E\norm Y^{t}\le\norm x^{t}+2^{t}\,\E\norm Y^{t}.
\]
Conditioning on the first $i$ summands and induction over $i$ give
$\E\norm{\sum_{i\le b}(Z_i-\E Z)}^{t}\le2^{t}b\sigma^{t}$, so $\E\norm{\mu_j-\E Z}^{t}\le2^{t}\sigma^{t}b^{1-t}$.

(2) \emph{Good blocks.} If $\sigma=0$ every sample equals its mean almost surely, so the estimate is exact. For $\sigma>0$, by Markov's inequality, block $j$ is \emph{good}, $\norm{\mu_j-\E Z}<R$ with
$R=2\cdot8^{1/t}\sigma b^{-(1-1/t)}$, with probability at least $\frac78$.

(3) \emph{Selection.} Suppose at least $\frac{k+1}2$ blocks are good. For a good block $j$, at least $\frac{k+1}2$ of the distances
$\norm{\mu_j-\mu_i}$ are below $2R$, so its median is below $2R$, and so is the median of $\hat\jmath$. Hence at least $\frac{k+1}2$ blocks
lie within $2R$ of $\mu_{\hat\jmath}$, and one of them, say $i$, is good, because the two sets have more than $k$ elements in total.
Then $\norm{\mu_{\hat\jmath}-\E Z}\le\norm{\mu_{\hat\jmath}-\mu_i}+\norm{\mu_i-\E Z}\le3R$.

(4) \emph{Tail.} The blocks are independent, so the probability that at least $\frac{k+1}2$ of them are bad is at most
$\binom{k}{(k+1)/2}8^{-(k+1)/2}\le2^{k}8^{-k/2}=2^{-k/2}$.
\end{proof}

With the constant $2$ in place of $2^{t}$ in step (1), the same proof gives the smaller radius
$3\cdot16^{1/t}\sigma b^{-(1-1/t)}$. We keep the constant of the lemma for simplicity.

\subsection{Stationary points: the batch rule}

\paragraph{Sample counts for stationarity.}
By the first row of \cref{tab:accuracy} and \eqref{eq:price}, batches of the sizes
\begin{equation*}
 b_F\asymp\Bigl(\frac{\sigma_FL}{\eps^{2}}\Bigr)^{\frac{t}{t-1}},\qquad
 b_J\asymp\Bigl(\frac{\sigma_J}{\eps}\Bigr)^{\frac{t}{t-1}}
\end{equation*}
in each of $N=O(L\Delta/\eps^{2})$ linearizations give a point with $\norm{G}\le\eps$ with high
probability (\cref{prop:batch}). The Jacobian batch is much smaller than the residual batch. For
$t=2$ the totals are of the orders $\eps^{-6}$ and $\eps^{-4}$, as for the mini-batch stochastic GN
method of \citet{trandinh2020stochastic}; variance reduction lowers these orders
\citep{zhang2022stochastic}. Our contribution in this regime is the extension to heavy tails, to
high probability and to finite sums sampled without replacement (\cref{app:stochastic}). A
number of residual samples of the order of $b_F$ is also necessary in \emph{total} for any method
(\cref{prop:batch}), but the optimal total remains open.

\begin{proposition}[Batch rule]\label{prop:batch}
Let the residual and Jacobian samples satisfy \eqref{eq:moments}, and let $\bar H_c$ and $c\le\bar H_c/2$ be as in
\cref{thm:inexact-adaptive}. Run $N=\lceil8\bar H_c\Delta/\eps^{2}\rceil$ iterations of \cref{alg:agn} or
\cref{alg:agnr} with the test \eqref{eq:test-inexact}, and let query $j$ (a linearization or a residual call) use
fresh samples in $k_j=\lceil2\log_2(2j(j+1)/\delta)\rceil$ blocks (rounded up to an odd number) of the sizes
\[
 b_F\ge\Bigl(\frac{576\cdot8^{1/t}\sigma_F\bar H_c}{\eps^{2}}\Bigr)^{\frac t{t-1}},\qquad
 b_J\ge\Bigl(\frac{6\cdot8^{1/t}\sigma_J}{\eps}\sqrt{\frac{32\bar H_c}{c}}\Bigr)^{\frac t{t-1}}.
\]
With probability at least $1-\delta$, both methods visit a point $u_k$ with $\norm{G_{\bar H_c}(u_k)}\le\eps$.
Conversely, for $\eps^{2}\le\sigma_F\bar H_c/8$, every method that outputs such a point with probability $1-\delta$ on
all affine instances uses at least
$\log\frac1{2\delta}\big/\bigl(2\,(2(4\eps^{2}/\bar H_c)^{t}/\sigma_F^{t})^{\frac1{t-1}}\bigr)$ residual samples, which is of
the order of $b_F\log\frac1{2\delta}$.
\end{proposition}

\begin{proof}[Proof of \cref{prop:batch}]
\emph{Targets.} Fix the targets $\bar e_F=\frac{\eps^{2}}{96\bar H_c}$ for the errors $\eF,\ef$ of residuals and values, $\bar e_J=\eps\sqrt{c/(32\bar H_c)}$
for the Jacobian error, $\xi^{x}\le\frac{\eps^{2}}{32\bar H_c}$ for the solver, and the allowance $\beta=2\bar e_F+\frac{\bar e_J^{2}}{2c}$.
If $\eF,\ef\le\bar e_F$ and $\eJ\le\bar e_J$ at every query, then, with $E$ of \cref{thm:inexact-adaptive}(b) and $c\le\bar H_c/2$,
\[
 E+2\ef\le4\bar e_F+2\bar e_F+\frac{\bar e_J^{2}}{2c}+\frac{\bar e_J^{2}}{\bar H_c}+\xi^{x}\le\Bigl(\frac{6}{96}+\frac1{64}+\frac1{64}+\frac1{32}\Bigr)\frac{\eps^{2}}{\bar H_c}=\frac{\eps^{2}}{8\bar H_c}.
\]
With $N=\lceil8\bar H_c\Delta/\eps^{2}\rceil$, also $\frac\Delta N\le\frac{\eps^{2}}{8\bar H_c}$, so \cref{thm:inexact-adaptive}(b) gives
$\min_{k\le N}\norm{G_{\bar H_c}(u_k)}^{2}\le4\bar H_c\cdot\frac{\eps^{2}}{4\bar H_c}=\eps^{2}$.

\emph{Batches.} By \cref{lem:mom}, a block estimate meets the residual target $\bar e_F$ if
$b_F\ge\bigl(576\cdot8^{1/t}\sigma_F\bar H_c/\eps^{2}\bigr)^{\frac t{t-1}}$ and the Jacobian target $\bar e_J$ if
$b_J\ge\bigl(6\cdot8^{1/t}\sigma_J\sqrt{32\bar H_c/c}/\eps\bigr)^{\frac t{t-1}}$, each with failure probability at most $2^{-k_j/2}$. For example, $c=L$
and $H_0\le\frac{4L}{1-\theta}$ give $\bar H_c/c=\frac4{1-\theta}$. The ratio $b_J/b_F$ is of the order of
$(\sigma_J\eps/(\sigma_F\bar H_c))^{\frac t{t-1}}$ up to the factor $(\bar H_c/c)^{\frac{t}{2(t-1)}}$.

\emph{Confidence.} Query $j$ makes at most two estimates, $F$ and $J$ at a linearization and $F$ at a residual call, with fresh
samples. Since $k_j\ge2\log_2\frac{2j(j+1)}\delta$, each estimate fails with conditional probability at most
$2^{-k_j/2}\le\frac{\delta}{2j(j+1)}$ given the history, so query $j$ fails with probability at most $\frac\delta{j(j+1)}$. Since $\sum_{j\ge1}\frac1{j(j+1)}=1$, all queries succeed with probability at
least $1-\delta$, whatever their random number. On this event the
deterministic argument above applies.

\emph{Converse.} \Cref{lem:mean-lower}(b) with $M=\bar H_c$ and $a=4\eps^{2}/\bar H_c\le\sigma_F/2$ gives the lower bound
$\log\frac1{2\delta}\big/\bigl(2(2a^{t}/\sigma_F^{t})^{1/(t-1)}\bigr)=\Omega\bigl((\sigma_F\bar H_c/\eps^{2})^{\frac t{t-1}}\log\frac1{2\delta}\bigr)$.
\end{proof}

Any upper bound $H'\ge\bar H_c$ can replace $\bar H_c$ in $N$, the targets and the batch sizes, because all terms in
$4\bar H_c(\frac\Delta N+E+2\ef)$ then become smaller. On the same event, \cref{lem:select} with $M=\bar H_c$ selects a visited point with
$\norm{G_{\bar H_c}}^{2}\le16\eps^{2}+40\bar H_c\bar e_F+50\bar e_J^{2}\le17.3\,\eps^{2}$, using $c\le\bar H_c/2$.

\paragraph{Expected values.} If $\dom g$ lies in a convex compact set of diameter $B$, then $\norm{G_{\bar H_c}(u)}=\bar H_c\norm{T_{\bar
H_c}(u)-u}\le\bar H_cB$ for all $u\in\dom g$. Hence, on the event of \cref{prop:batch} and off it,
\[
 \E\min_{k\le N}\norm{G_{\bar H_c}(u_k)}^{2}\le\eps^{2}+\delta\bar H_c^{2}B^{2}.
\]
The choice $\delta=\eps^{2}/(\bar H_c^{2}B^{2})$
gives $2\eps^{2}$ at the price of a factor $\log\frac{\bar H_cB}{\eps}$ in the block counts. In the same way, $\E[f(x_N)-\fstar]$ is at most the
high-probability bound plus $\delta\bigl(\sup_{\dom g}f-\fstar\bigr)$, and $f$ is bounded on the compact set if it is continuous there.

\subsection{Roots of nondegenerate systems: proof of \cref{thm:root}}
\label{app:root}

We prove the theorem for a $\gamma$-sharp loss and a general curvature $H\ge2L$. The setting is: $g=0$, $\phi$ is
$\gamma$-sharp, $\Delta\ge f(x_0)$ is a known bound, $J(x)J(x)^{\T}\succeq\mu I$ on the set $\{x:\ f(x)\le\Delta\}$, and
$\kappa=\gamma\sqrt\mu$. Then $\fstar=0$, and the error bound \eqref{eq:leb} holds on this set
(\cref{lem:leb-examples}(a), whose proof applies to every level). The main text is the case $\gamma=1$, $H=2L$,
$\Delta=f(x_0)$. Every step is $z=u+d$, where $d$ minimizes $\phi(\Fhat(u)+\Jhat(u)d)+\frac H2\norm d^{2}$ for
estimates with errors $\eF$ and $\eJ$.

\begin{lemma}[One inexact step]\label{lem:root-step}
Let $f(u)\le\Delta$, $H\ge2L$ and $\eJ\le\frac\kappa{10}$, and write $s=Hf(u)/\kappa^{2}$ and $s^{+}=Hf(z)/\kappa^{2}$.
\begin{enumerate}\itemsep1pt
\item[(i)] If $\eF\le\frac{\kappa^{2}}{100H}$, then $s^{+}\le\mathcal B(s)$, where
\[
 \mathcal B(s)=s-\frac38\ \text{ for }s\ge\frac9{10},\qquad\mathcal B(s)=\frac s{10}+\frac{s^{2}}2+\frac3{100}\ \text{ for }s<\frac9{10}.
\]
On $[0,\infty)$ the function $\mathcal B$ is continuous and nondecreasing, and $\mathcal B(s)<s$ for $s>\frac1{6}$.
\item[(ii)] If $f(u)\le\tau\le\frac{\kappa^{2}}{6H}$ and $\eF\le\frac\tau{16}$, then $f(z)\le\frac\tau2$.
\end{enumerate}
\end{lemma}

\begin{proof}
(i) As in the proof of \cref{lem:star}, with $\eJ\norm{z-u}\le\frac{\eJ^{2}}{2(H-L)}+\frac{H-L}{2}\norm{z-u}^{2}$ and
$H-L\ge\frac H2$,
\[
 f(z)\le m_u(w)+\frac H2\norm{w-u}^{2}+\eJ\norm{w-u}+2\eF+\frac{\eJ^{2}}{H}\qquad\text{for all }w .
\]
With the points $w_t$ of the error bound, as in the proof of \cref{thm:inexact}(b), and after multiplication by
$H/\kappa^{2}$,
\[
 s^{+}\le\Bigl(1-t+t\,\frac{\eJ}\kappa\Bigr)s+\frac{t^{2}s^{2}}2+\frac{2H\eF}{\kappa^{2}}+\frac{\eJ^{2}}{\kappa^{2}}
 \le\Bigl(1-\frac{9t}{10}\Bigr)s+\frac{t^{2}s^{2}}2+\frac3{100},\qquad t\in[0,1].
\]
For $s\ge\frac9{10}$ the choice $t=\frac{9}{10s}$ gives $s-\frac{81}{100}+\frac{81}{200}+\frac3{100}=s-\frac38$, and for
$s<\frac9{10}$ the choice $t=1$ gives the second branch. Both branches are increasing and take the value
$\frac{21}{40}$ at $s=\frac9{10}$. Finally $\mathcal B(s)<s$ is clear for $s\ge\frac9{10}$, and for
$\frac16<s<\frac9{10}$ it reads $\frac{s^{2}}2-\frac{9s}{10}+\frac3{100}<0$, which holds because the roots of this
quadratic are $0.034\ldots$ and $1.766\ldots$.

(ii) We apply \cref{lem:nd-step}. Since $\gamma\le1$, $\kappa_J=\kappa-\gamma\eJ\ge\frac9{10}\kappa$, hence
$\frac{\eJ}{\kappa_J}\le\frac19$ and $\frac{H}{2\kappa_J^{2}}\le\frac{50H}{81\kappa^{2}}$. Moreover
$f(u)+\gamma\eF\le\frac{17}{16}\tau$ and $\frac{H\tau}{\kappa^{2}}\le\frac16$. Therefore
\[
 f(z)\le\frac\tau{16}+\frac19\cdot\frac{17}{16}\tau+\frac{50}{81}\cdot\frac16\cdot\Bigl(\frac{17}{16}\Bigr)^{2}\tau
 <\bigl(0.063+0.119+0.117\bigr)\tau<\frac\tau2 .\qedhere
\]
\end{proof}

\paragraph{Schedule.} If $\Delta\le\eps$, the initial point already meets the target. Otherwise let $s_0=H\Delta/\kappa^{2}$ and $s_{k+1}=\mathcal B(s_k)$, and let $K_1$ be the first index
with $s_k\le\frac16$. By \cref{lem:root-step}(i) the sequence decreases up to this index. If $s_0\ge\frac9{10}$, at most $\frac83(s_0-\frac9{10})+1$ terms are at least $\frac9{10}$. After a term below $\frac9{10}$ the next
three terms are below $\mathcal B(\frac9{10})=0.525$, $\mathcal B(0.525)<0.221$ and $\mathcal B(0.221)<0.077<\frac16$.
Hence
\begin{equation}\label{eq:K1}
 K_1\le\frac83s_0+3,\qquad\text{and}\qquad K_1\le21\,s_0\ \text{ if }K_1>0 ,
\end{equation}
the second bound because $K_1>0$ means $s_0>\frac16$. Let $\tau_0=\kappa^{2}s_{K_1}/H\le\frac{\kappa^{2}}{6H}$,
$\tau_j=2^{-j}\tau_0$ and $J=\max\{0,\lceil\log_2(\tau_0/\eps)\rceil\}$. The schedule asks for
\begin{equation}\label{eq:schedule}
 \eJ\le\frac{\kappa}{10}\ \text{ always},\qquad\eF\le\frac{\kappa^{2}}{100H}\ \text{ in the first $K_1$ iterations},\qquad
 \eF\le\frac{\tau_j}{16}\ \text{ in iteration }K_1+j,\ 0\le j<J .
\end{equation}
We call the first $K_1$ iterations the first phase and the remaining $J$ iterations the second phase.

\begin{theorem}[General form of \cref{thm:root}]\label{thm:root-general}
If $\Delta\le\eps$, return $x_0$ without sampling. Otherwise, let the samples satisfy \eqref{eq:moments}, let $\delta\in(0,1)$ and $N=K_1+J$. Let every
estimate be a median of means of fresh samples with the block sizes
\[
 b_{F}=\max\Bigl\{1,\Bigl\lceil\Bigl(\frac{C_t\sigma_F}{\eF}\Bigr)^{\frac t{t-1}}\Bigr\rceil\Bigr\},\qquad
 b_J=\max\Bigl\{1,\Bigl\lceil\Bigl(\frac{10\,C_t\sigma_J}{\kappa}\Bigr)^{\frac t{t-1}}\Bigr\rceil\Bigr\},\qquad C_t=6\cdot8^{1/t},
\]
for the accuracies $\eF$ of \eqref{eq:schedule}. The number of blocks is the smallest odd integer that is at least
\begin{align*}
 &2\log_2\frac{4N}{\delta}&&\text{for every Jacobian estimate and for the residual estimates of the first phase,}\\
 &\min\Bigl\{2\log_2\frac4\delta+2(J-j),\ 2\log_2\frac{4N}{\delta}\Bigr\}&&\text{for the residual estimate of iteration $K_1+j$, $0\le j<J$.}
\end{align*}
Then with probability at least $1-\delta$,
$f(x_i)\le\kappa^{2}s_i/H$ for $i\le K_1$ and $f(x_{K_1+j})\le\tau_j$ for $j\le J$; in particular $f(x_N)\le\eps$. The
method uses $N\le\frac83\cdot\frac{H\Delta}{\kappa^{2}}+\log_2^{+}\frac{\kappa^{2}}{6H\eps}+4$ linearizations and, with
$\bar k=2\log_2\frac{4N}{\delta}+2$, at most
\begin{align*}
 &\bar k\,K_1\Bigl(\frac{100\,C_t\sigma_FH}{\kappa^{2}}\Bigr)^{\frac t{t-1}}
 +\Bigl(\log_2\frac4\delta+2\Bigr)\Bigl(\frac{32\,C_t\sigma_F}{\eps}\Bigr)^{\frac t{t-1}}+\bar k\,N
 &&\text{residual samples,}\\
 &\bar k\,N\,\biggl[\Bigl(\frac{10\,C_t\sigma_J}{\kappa}\Bigr)^{\frac t{t-1}}+1\biggr]&&\text{Jacobian samples.}
\end{align*}
\end{theorem}

The block numbers of the second phase decrease along the iterations. The early iterations of this phase have small
batches, so a high confidence is cheap there, and the last iterations, whose batches are the largest, use about
$2\log_2\frac4\delta$ blocks. This is why the leading term of the residual count carries the factor $\log\frac1\delta$
and not $\log\frac N\delta$.

\begin{proof}
\emph{Accuracy.} By \cref{lem:mom}, a median of means of $q$ blocks of size $b$ has error at most
$C_t\sigma b^{-(1-1/t)}$ with probability at least $1-2^{-q/2}$, conditionally on the past,
because the samples are fresh. The block sizes are chosen so that this error is at most the required accuracy;
for the Jacobian the Frobenius norm bounds the spectral norm. The numbers $K_1$, $J$ and $N$ are fixed in advance.
The $N$ Jacobian estimates and the $K_1\le N$ residual estimates of the first phase fail with probability at most
$\frac{\delta}{4N}$ each, in total at most $\frac\delta2$. The residual estimate of iteration $K_1+j$ fails with
probability at most
\[
 \max\Bigl\{\frac\delta4\,2^{-(J-j)},\ \frac{\delta}{4N}\Bigr\}\le\frac\delta4\,2^{-(J-j)}+\frac{\delta}{4N},
\]
and the sum of these bounds over $0\le j<J$ is at most $\frac\delta4+\frac\delta4$. Hence with probability at least
$1-\delta$ all estimates meet \eqref{eq:schedule}. We argue on this event.

\emph{Induction.} We have $f(x_0)\le\Delta=\kappa^{2}s_0/H$. If $i<K_1$ and $Hf(x_i)/\kappa^{2}\le s_i$, then
\cref{lem:root-step}(i) and the monotonicity of $\mathcal B$ give
$Hf(x_{i+1})/\kappa^{2}\le\mathcal B(s_i)=s_{i+1}\le s_0$. In particular all these points satisfy
$f\le\Delta$, so the nondegeneracy assumption applies at them. For $i=K_1$ this gives $f(x_{K_1})\le\tau_0$, and
\cref{lem:root-step}(ii) with $\tau=\tau_j$ gives $f(x_{K_1+j+1})\le\tau_{j+1}$ for $j<J$. Finally
$\tau_J\le\eps$ by the choice of $J$, or $J=0$ and $\tau_0\le\eps$.

\emph{Counts.} $N=K_1+J$ with \eqref{eq:K1} and $J\le\log_2^{+}\frac{\tau_0}{\eps}+1\le\log_2^{+}\frac{\kappa^{2}}{6H\eps}+1$.
Every number of blocks is at most $\bar k$, because rounding up to an odd integer adds less than $2$. Hence each
Jacobian estimate uses at most $\bar kb_J$ samples and each residual estimate of the first phase at most
$\bar k[1+(100C_t\sigma_FH/\kappa^{2})^{\frac t{t-1}}]$. Let $\varsigma=\frac t{t-1}\ge2$. The residual estimate of
iteration $K_1+j$ uses $k_j\max\{1,\lceil(16C_t\sigma_F2^{j}/\tau_0)^{\varsigma}\rceil\}$ samples with a number of blocks
$k_j\le2\log_2\frac4\delta+2(J-j)+2$. With $i=J-j$ and $2^{-i\varsigma}\le4^{-i}$,
\[
 \sum_{j=0}^{J-1}k_j2^{j\varsigma}\le2^{J\varsigma}\sum_{i\ge1}\Bigl(2\log_2\frac4\delta+2+2i\Bigr)4^{-i}
 =2^{J\varsigma}\Bigl(\frac23\log_2\frac4\delta+\frac{14}9\Bigr)\le\Bigl(\log_2\frac4\delta+2\Bigr)\Bigl(\frac{2\tau_0}{\eps}\Bigr)^{\varsigma},
\]
because $\sum_{i\ge1}4^{-i}=\frac13$, $\sum_{i\ge1}i4^{-i}=\frac49$ and $2^{J}<2\tau_0/\eps$ for $J\ge1$. This gives the
second term of the residual count. The ceilings add at most one sample per block, in total at most $\bar kN$.
\end{proof}

\begin{proof}[Proof of \cref{thm:root}]
For $H=2L$, $\gamma=1$ and $\Delta=f(x_0)$, \cref{thm:root-general} gives
$N\le\frac{16}{3}\frac{L\Delta}{\kappa^{2}}+\log_2^{+}\frac{\kappa^{2}}{12L\eps}+4$, and the description of the schedule in
\cref{sec:root} is \eqref{eq:schedule}. By \eqref{eq:K1}, $K_1\le42L\Delta/\kappa^{2}$. We may assume $N\ge1$. Since
$\delta<\frac12$, both $\ln\frac N\delta$ and $\ln\frac1\delta$ are at least $\ln2$, and therefore
\[
 \bar k=2\log_2\frac N\delta+6\le12\ln\frac N\delta,\qquad\log_2\frac4\delta+2=\log_2\frac1\delta+4\le8\ln\frac1\delta .
\]
With $C_t\le48$, the sample counts of \cref{thm:root-general} are at most those of \cref{thm:root} with $c=10^{4}$:
the three terms of the residual count are at most
$504\ln\frac N\delta\cdot\frac{L\Delta}{\kappa^{2}}\bigl(\frac{9600\,\sigma_FL}{\kappa^{2}}\bigr)^{\varsigma}$,
$8\ln\frac1\delta\,\bigl(\frac{1536\,\sigma_F}{\eps}\bigr)^{\varsigma}$ and $12N\ln\frac N\delta$, and the Jacobian
count is at most $12N\ln\frac N\delta\,\bigl[\bigl(\frac{480\,\sigma_J}{\kappa}\bigr)^{\varsigma}+1\bigr]$. The lower bound
is \cref{lem:mean-lower}(b). For $\delta\le\frac14$ we have $\ln\frac1\delta\le2\ln\frac1{2\delta}$, so the first term
of the bound on $n_F$ is at most $2c\,(2c)^{\varsigma}$ times the lower bound.
\end{proof}

\paragraph{Remarks.} (i) In the second phase the block size grows by the factor $2^{t/(t-1)}$ per iteration, that
is, by $4$ for finite variance, so the cost of this phase is dominated by its last iterations.
(ii) In a finite sum of $T$ terms the block estimates can be replaced by means over batches drawn without
replacement. By \cref{lem:finite} a full batch has zero error. Once both batches reach $T$, the method is the exact GN method and its local rate is quadratic. (iii) The schedule needs $\kappa$, $L$, $\Delta$ and the noise
levels. A practical rule, used in \cref{sec:experiments}, grows the residual batch by a fixed factor in every
iteration and keeps the Jacobian batch constant.

\paragraph{Relation to stochastic approximation.} For finite variance the order
$\sigma_F^{2}/\eps^{2}$ is classical: averaged stochastic approximation attains it asymptotically
\citep{robbins1951stochastic,polyak1992acceleration}, with Jacobian estimates when $J$ is not
positive definite \citep{ruppert1985newton}, and stochastic gradient methods attain it for the
squared residual. All of these use one Jacobian sample (or none) per residual sample and need
light tails or clipping. \Cref{thm:root} shows what the GN structure adds: a nonasymptotic bound
with high probability under heavy tails, a leading term free of conditioning, and a logarithmic number of Jacobian batches. In \cref{fig:sampling} the residual of the method stays
within the factor $1.25$ of $\sigma_F/\sqrt n$, the error of the mean of all $n$ residual samples
used so far, and the method uses three orders of magnitude fewer Jacobian samples than stochastic
gradient descent. In a finite sum the batches saturate at the number
of terms, after which the method is the exact GN method (\cref{lem:finite}).

\subsection{Loopless control variates}
\label{app:loopless}

\begin{proposition}[Loopless control variates]\label{prop:loopless}
Let $F=\frac1T\sum_{i\le T}F_i$ or $F=\E_\zeta F(\cdot,\zeta)$, and let the component Jacobians be $L_{\max}$-Lipschitz in the Frobenius
norm. Let $z_1,z_2,\dots$ be the points at which the method estimates $F$ or $J$, with $\norm{z_j-z_{j-1}}\le D$. The snapshot is
$s_1=z_1$, and for $j\ge2$ it is $s_j=z_j$ with probability $\varpi\in(0,1]$ on a fresh Bernoulli draw after $z_j$ is chosen, and $s_j=s_{j-1}$
otherwise. At a refresh $F(s_j)$ and $J(s_j)$ are computed exactly. With fresh batches $B_j$, $B_j'$ of sizes $b$, $b_J$, sampled with
replacement, let $d_j=z_j-s_j$ and
\[
 \Fhat(z_j)=F(s_j)+J(s_j)d_j+\frac1b\sum_{i\in B_j}\bigl(F_i(z_j)-F_i(s_j)-J_i(s_j)d_j\bigr),\quad
 \Jhat(z_j)=J(s_j)+\frac1{b_J}\sum_{i\in B'_j}\bigl(J_i(z_j)-J_i(s_j)\bigr).
\]
\begin{enumerate}\itemsep1pt
\item[(a)] Given $z_j$ and $s_j$ the estimates are unbiased, $\norm{\Fhat(z_j)-F(z_j)}\le L_{\max}\norm{d_j}^{2}$ and
$\norm{\Jhat(z_j)-J(z_j)}\le2L_{\max}\norm{d_j}$.
\item[(b)] $\E\bigl[\norm{\Fhat(z_j)-F(z_j)}^{2}\mid z_j,s_j\bigr]\le\frac{L_{\max}^{2}\norm{d_j}^{4}}{4b}$ and
$\E\bigl[\norm{\Jhat(z_j)-J(z_j)}_F^{2}\mid z_j,s_j\bigr]\le\frac{L_{\max}^{2}\norm{d_j}^{2}}{b_J}$.
\item[(c)] With $\bar\varpi=1-\varpi$, $\E\norm{d_j}^{2}\le D^{2}\frac{\bar\varpi(1+\bar\varpi)}{\varpi^{2}}=D^{2}\frac{(1-\varpi)(2-\varpi)}{\varpi^{2}}$ and
$\E\norm{d_j}^{4}\le D^{4}\frac{\bar\varpi(1+11\bar\varpi+11\bar\varpi^{2}+\bar\varpi^{3})}{\varpi^{4}}$.
\end{enumerate}
\end{proposition}

\begin{proof}
(a) Unbiasedness holds because the batch terms are averages of independent copies of quantities with means
$F(z_j)-F(s_j)-J(s_j)d_j$ and $J(z_j)-J(s_j)$. Each correction satisfies $\norm{F_i(s+d)-F_i(s)-J_i(s)d}\le\frac{L_{\max}}2\norm d^{2}$ and
$\norm{J_i(s+d)-J_i(s)}\le L_{\max}\norm d$, and so do their means. The triangle
inequality gives the bounds.

(b) The variance of a mean of $b$ independent copies is at most the second moment of one copy divided by $b$.

(c) Let $A_j$ be the number of calls since the last refresh. Then $\norm{d_j}\le A_jD$ by the triangle inequality, and
$\Prob(A_j\ge i)\le\bar\varpi^{i}$. Hence $\E A_j^{r}=\sum_{i\ge1}(i^{r}-(i-1)^{r})\Prob(A_j\ge i)\le\sum_{i\ge1}(i^{r}-(i-1)^{r})\bar\varpi^{i}$, which equals
$\frac{\bar\varpi(1+\bar\varpi)}{(1-\bar\varpi)^{2}}$ for $r=2$ and $\frac{\bar\varpi(1+11\bar\varpi+11\bar\varpi^{2}+\bar\varpi^{3})}{(1-\bar\varpi)^{4}}$ for $r=4$.
\end{proof}

For $t=2$, part (b) gives the conditional variance bounds $L_{\max}^{2}\norm{d_j}^{4}/4$ and
$L_{\max}^{2}\norm{d_j}^{2}$ for single residual and Jacobian corrections. The batch rule of \cref{prop:batch} can use
these bounds once $z_j$ and $s_j$ are known. Part (c) bounds their expectations over the refreshes.
The residual correction uses the fourth moment of the age. The expected cost per call is $b+b_J$ samples plus $\varpi$ times the cost of a
snapshot, for example $\varpi T$ in a finite sum, and $\varpi\asymp b/T$ balances the two. If the snapshot itself is estimated with
errors $u$ for $F(s)$ and $v$ for $J(s)$, and the correction batch with error $e$, the residual estimate has error at most
$u+v\norm{d_j}+e$.

\section{Hidden Convexity: Proof of Proposition~\ref{prop:hidden}}
\label{app:hidden}

Throughout this appendix $f$ is hidden convex on $X=\dom g$ in the sense of \citet{fatkhullin2024hidden}:
$f(x)=\mathcal H(c(x))$ for $x\in X$, the set $U=c(X)$ is convex, $\mathcal H$ is convex on $U$, the map $c:X\to U$ is
a bijection with $\norm{c(x)-c(y)}\ge\mu_c\norm{x-y}$, and $\mathcal H$ attains its minimum over $U$ at $c(x^{*})$, so
that $\fstar=f(x^{*})$. Constraints are allowed: they are part of $g$.

\begin{proposition}[GN under hidden convexity]\label{prop:hidden}
Let \cref{ass:standing} hold and let $f$ be hidden convex. Every accepted GN step $z=T_H(u)$ with
$H\le2L$ satisfies, for all $t\in[0,1]$,
\begin{equation}\label{eq:hidden-step}
 f(z)-\fstar\le(1-t)\bigl(f(u)-\fstar\bigr)+\frac{3Lt^{2}}{2\mu_c^{2}}\norm{c(u)-c(x^{*})}^{2}.
\end{equation}
Consequently, for \cref{alg:agn,alg:agnr}:
\begin{parts}
\item[(a)] if $\norm{c(u)-c(x^{*})}\le D$ on the level set of $x_0$, then for all $N\ge1$
\begin{equation*}
 f(x_N)-\fstar\le\frac{6LD^{2}}{\mu_c^{2}(N+3)};
\end{equation*}
\item[(b)] if $\mathcal H(v)-\mathcal H(c(x^{*}))\ge\frac{\mu_{\mathcal H}}{2}\norm{v-c(x^{*})}^{2}$ on
$c(X)$, then
\begin{equation*}
 f(x_N)-\fstar\le\Bigl(1-\min\Bigl\{\frac12,\frac{\mu_{\mathcal H}\mu_c^{2}}{12L}\Bigr\}\Bigr)^{N}\Delta;
\end{equation*}
\item[(c)] if $\mathcal H(v)-\mathcal H(c(x^{*}))\ge\gamma_{\mathcal H}\norm{v-c(x^{*})}$ on $c(X)$,
then \cref{thm:transfer}(c) holds with $\kappa=\sqrt{2/3}\,\gamma_{\mathcal H}\mu_c$.
\end{parts}
\end{proposition}

\paragraph{What the structure buys.} The comparison with the black-box results has three parts.
First, for nonsmooth compositions the GN method needs $O(1/\eps)$ linearizations by (a), while the
bound for the subgradient method is $\widetilde O(1/\eps^{3})$ even without noise. Under hidden
strong convexity the GN method converges linearly by (b), where the subgradient bound is
$\widetilde O(1/\eps)$, and under hidden sharpness it converges quadratically at the end. Second, for stochastic least squares, which is hidden strongly convex with
$c=F$, the projected stochastic gradient method needs a number of samples of order $\eps^{-2}$ to
reach $\norm{F}\le\eps$, with a constant that depends on the conditioning, and one Jacobian sample
per residual sample. \Cref{thm:root} attains the optimal number of residual samples with
logarithmically many Jacobian batches. Third, the two oracle models differ: an unbiased
stochastic gradient of $f$ is not available from samples of $F$ when $\phi$ is nonlinear, and
conversely the GN method needs the factorization $f=\phi\circ F+g$. For merely hidden convex
problems with a stochastic oracle our analysis does not improve the order $\eps^{-3}$ of
\citet{fatkhullin2024hidden}, and whether linearizations help there is open
(\cref{app:future}).

\begin{lemma}[The curve of hidden convexity]\label{lem:curve-hidden}
For $u\in X$ and $t\in[0,1]$ let $u_t=c^{-1}\bigl((1-t)c(u)+tc(x^{*})\bigr)$. Then $u_t\in X$,
\[
 f(u_t)\le(1-t)f(u)+t\fstar\qquad\text{and}\qquad\norm{u_t-u}\le\frac t{\mu_c}\norm{c(u)-c(x^{*})}.
\]
\end{lemma}

\begin{proof}
The point $(1-t)c(u)+tc(x^{*})$ lies in $U$ because $U$ is convex, so $u_t$ is well defined and lies in $X$. Convexity
of $\mathcal H$ gives $f(u_t)=\mathcal H\bigl((1-t)c(u)+tc(x^{*})\bigr)\le(1-t)\mathcal H(c(u))+t\mathcal H(c(x^{*}))$, and
$\mu_c\norm{u_t-u}\le\norm{c(u_t)-c(u)}=t\norm{c(x^{*})-c(u)}$. This is Proposition~3 of \citet{fatkhullin2024hidden}.
\end{proof}

\begin{proof}[Proof of \cref{prop:hidden}]
We prove the statements for the general rule of \cref{app:facts}, with $\Hbar$ in place of $2L$. Let $z=T_H(u)$ be an
accepted step with $H\le\Hbar$ from $u\in\Lev$. By the upper-model inequality of \cref{lem:basic}(e) and the model bound
of \cref{lem:basic}(a), for all $w\in\dom g$,
\[
 f(z)\le m_u(w)+\frac{\Hbar}2\norm{w-u}^{2}\le f(w)+\frac{\Hbar+L}{2}\norm{w-u}^{2}.
\]
With $w=u_t$ and \cref{lem:curve-hidden},
\begin{equation}\label{eq:hidden-general}
 \Delta(z)\le(1-t)\Delta(u)+\frac{(\Hbar+L)t^{2}}{2\mu_c^{2}}\norm{c(u)-c(x^{*})}^{2},\qquad t\in[0,1].
\end{equation}
For $\Hbar=2L$ this is \eqref{eq:hidden-step}.

(a) Let $A=(\Hbar+L)D^{2}/\mu_c^{2}$. Minimizing the right-hand side of \eqref{eq:hidden-general} over $t$ gives the
one-step bound
\[
 \Gamma(s)=s-\frac{s^{2}}{2A}\ \text{ for }s\le A,\qquad\Gamma(s)=\frac A2\ \text{ for }s>A,
\]
with $t=\min\{1,s/A\}$. It is nondecreasing, so \cref{thm:transfer-general}(a) gives $\Delta_k\le\Gamma(\Delta_{k-1})$ for
both methods. Hence $\Delta_1\le\frac A2$, and for $k\ge2$ with $\Delta_k>0$,
\[
 \frac1{\Delta_k}\ge\frac{1}{\Delta_{k-1}\bigl(1-\frac{\Delta_{k-1}}{2A}\bigr)}\ge\frac1{\Delta_{k-1}}+\frac1{2A},
\]
so $\frac1{\Delta_N}\ge\frac2A+\frac{N-1}{2A}=\frac{N+3}{2A}$. For $\Hbar=2L$ this is the claim.

(b) By the growth condition, $\norm{c(u)-c(x^{*})}^{2}\le2\Delta(u)/\mu_{\mathcal H}$, and \eqref{eq:hidden-general}
gives $\Delta(z)\le(1-t+bt^{2})\Delta(u)$ with $b=\frac{\Hbar+L}{\mu_{\mathcal H}\mu_c^{2}}$. The minimum of $1-t+bt^{2}$ over
$[0,1]$ is $1-\frac1{4b}$ if $b\ge\frac12$ and $b<\frac12$ otherwise, so it is at most $1-\min\{\frac12,\frac1{4b}\}$. A
linear one-step bound is nondecreasing, and \cref{thm:transfer-general}(a) applies. For $\Hbar=2L$,
$\frac1{4b}=\frac{\mu_{\mathcal H}\mu_c^{2}}{12L}$.

(c) By the growth condition, $\norm{c(u)-c(x^{*})}\le\Delta(u)/\gamma_{\mathcal H}$, and \eqref{eq:hidden-general} becomes
\[
 \Delta(z)\le(1-t)\Delta(u)+\frac{\Hbar t^{2}}{2\kappa^{2}}\Delta(u)^{2},\qquad
 \kappa^{2}=\frac{\Hbar}{\Hbar+L}\,\gamma_{\mathcal H}^{2}\mu_c^{2}.
\]
This is the inequality \eqref{eq:leb-family}, from which \cref{thm:transfer-general}(c) was derived. For
$\Hbar=2L$, $\kappa^{2}=\frac23\gamma_{\mathcal H}^{2}\mu_c^{2}$.
\end{proof}

\paragraph{The case $c=F$.} If $g=0$, $f=\phi\circ F$, and $F$ itself is the hidden map, the proposition can be
sharpened. The inequality $\norm{F(x)-F(y)}\ge\mu_c\norm{x-y}$ implies $\norm{J(u)h}\ge\mu_c\norm h$ for all $h$, so for a
square system the point $w=u+J(u)^{-1}\bigl(c(x^{*})-F(u)\bigr)$ satisfies $m_u(w)=\phi(c(x^{*}))=\fstar$ and
$\norm{w-u}\le\norm{F(u)-c(x^{*})}/\mu_c$. The argument of \cref{thm:transfer-general}(c) then gives
\eqref{eq:hidden-general} with $\Hbar$ in place of $\Hbar+L$. For a sharp loss this is the nondegenerate case of
\cref{lem:leb-examples}, which also covers maps $F:\R^{n}\to\R^{m}$ with $m<n$ that are not invertible.

\paragraph{Comparison with the black-box rates.} \citet{fatkhullin2024hidden} assume that $f$ is $\ell$-weakly convex
with (stochastic) subgradients bounded by $G_F$, or $L_f$-smooth with gradient noise of variance $\sigma^{2}$, and
that the diameter $D_U$ of $U$ is finite. For a composition \eqref{eq:problem} with a $1$-Lipschitz loss, $\ell$ is our
$L$. Their bounds for the projected subgradient and gradient methods are, up to logarithmic factors,
\begin{align*}
 &\frac{\ell D_U^{2}}{\mu_c^{2}\eps}+\frac{\ell D_U^{4}G_F^{2}}{\mu_c^{4}\eps^{3}}&&\text{(nonsmooth, hidden convex)},&
 &\frac{\ell}{\mu_c^{2}\mu_{\mathcal H}}+\frac{\ell G_F^{2}}{\mu_c^{4}\mu_{\mathcal H}^{2}\eps}&&\text{(nonsmooth, hidden strongly convex)},\\
 &\frac{L_fD_U^{2}}{\mu_c^{2}\eps}+\frac{L_fD_U^{4}\sigma^{2}}{\mu_c^{4}\eps^{3}}&&\text{(smooth, hidden convex)},&
 &\frac{L_f}{\mu_c^{2}\mu_{\mathcal H}}+\frac{L_f\sigma^{2}}{\mu_c^{4}\mu_{\mathcal H}^{2}\eps}&&\text{(smooth, hidden strongly convex)}
\end{align*}
iterations (their Theorems~2, 3, 5 and~6, stated for the gap of a Moreau envelope of the objective). In the
nonsmooth cases the second term is present without noise, because $G_F$ bounds the subgradients themselves. Part (a)
of \cref{prop:hidden} gives $6LD^{2}/(\mu_c^{2}\eps)$ linearizations for the same class of compositions with exact
linearizations, which matches their first term and removes the second. Part (b) gives a linear rate, that is, of the order of
$\frac{L}{\mu_c^{2}\mu_{\mathcal H}}\log\frac1\eps$ linearizations, which again corresponds to their first term, and
part (c) gives quadratic convergence at the end. The price is the oracle: the GN method needs the factorization of $f$ and the Jacobian of $F$.
For stochastic least squares with a bijective inverse-Lipschitz residual map of convex image containing zero, $f=\frac12\norm{F}^{2}$ is hidden strongly convex with $c=F$ and
$\mathcal H=\frac12\norm\cdot^{2}$, and their Theorem~6 with Corollary~3 gives a number of stochastic gradients of
order $\eps^{-2}$ for $\norm{F(x)}\le\eps$, each of which uses one residual and one Jacobian sample. \Cref{thm:root}
has the same order in the residual samples, with a leading term that does not depend on the conditioning and is
optimal, and a number of Jacobian batches of order $\log(1/\eps)$.

\section{Sketched Linearizations}
\label{app:sketch}

In this appendix $\phi=\norm\cdot$, $g=0$, $\eta\in[0,1)$ and $c_\eta=\sqrt{(1+\eta)/(1-\eta)}$.

\begin{definition}[Subspace embedding]\label{def:embedding}
A matrix
$S\in\R^{l\times m}$ is an \emph{$\eta$-embedding} of a subspace $V\subseteq\R^{m}$ if
\[
 \forall v\in V,\qquad (1-\eta)\norm v^{2}\le\norm{Sv}^{2}\le(1+\eta)\norm v^{2}.
\]
\end{definition}

\subsection{Sketch-and-solve}

\begin{proposition}[Sketch-and-solve]\label{prop:sketch}
Let $F(y)\ne0$, let $S$ be an $\eta$-embedding of $\range[F(y),J(y)]$, and let
$\mhat_y(z)=\frac{\norm{F(y)}}{\norm{SF(y)}}\norm{S(F(y)+J(y)(z-y))}$. Consider the test
\begin{equation}\label{eq:sketch-test}
 f(z)\le\mhat_y(z)+(1-\theta)\tfrac H2\norm{z-y}^{2}+\beta,\qquad\beta=(c_\eta-1)\mhat_y(z),
\end{equation}
which is \eqref{eq:test-inexact} with the true residual, for the exact minimizer $z$ of
$\mhat_y(\cdot)+\frac H2\norm{\cdot-y}^{2}$.
\begin{enumerate}\itemsep1pt
\item[(i)] $m_y(z)/c_\eta\le\mhat_y(z)\le c_\eta m_y(z)$ for all $z$.
\item[(ii)] \eqref{eq:sketch-test} holds for every $H\ge L/(1-\theta)$, so backtracking accepts curvatures at most $\bar H$.
\item[(iii)] Every accepted step satisfies $f(z)\le c_\eta^{2}\bigl(m_y(w)+\frac{\bar H}2\norm{w-y}^{2}\bigr)$ for all $w$. In particular
$f(z)\le\frac{1+\eta}{1-\eta}\bigl(f(y)-\Dec_{\bar H}(y)\bigr)$.
\end{enumerate}
\end{proposition}

\begin{proof}
(i) For $v=F(y)+J(y)(z-y)\in\range[F(y),J(y)]$ we have $\sqrt{1-\eta}\norm v\le\norm{Sv}\le\sqrt{1+\eta}\norm v$, and the same
bounds hold for $v=F(y)$. Hence the ratio $\mhat_y(z)/m_y(z)=\frac{\norm{F(y)}}{\norm{SF(y)}}\cdot\frac{\norm{Sv}}{\norm v}$ lies in
$[\sqrt{(1-\eta)/(1+\eta)},\sqrt{(1+\eta)/(1-\eta)}]$ (both sides vanish if $v=0$).

(ii) By \cref{lem:basic}(a) and (i), $f(z)\le m_y(z)+\frac L2\norm{z-y}^{2}\le c_\eta\mhat_y(z)+(1-\theta)\frac
H2\norm{z-y}^{2}$ if $(1-\theta)H\ge L$, and $c_\eta\mhat_y(z)=\mhat_y(z)+\beta$. The bound on accepted curvatures follows as
in \cref{lem:backtracking}.

(iii) By \eqref{eq:sketch-test}, $c_\eta\ge1$ and $1-\theta\le1$, then by the minimality of $z$ and by (i),
\[
 f(z)\le c_\eta\Bigl(\mhat_y(z)+\frac H2\norm{z-y}^{2}\Bigr)\le c_\eta\Bigl(\mhat_y(w)+\frac H2\norm{w-y}^{2}\Bigr)\le
 c_\eta^{2}\Bigl(m_y(w)+\frac{H}2\norm{w-y}^{2}\Bigr)
\]
for all $w$, and $H\le\bar H$. Minimizing over $w$ gives the second claim, since $c_\eta^{2}=\frac{1+\eta}{1-\eta}$.
\end{proof}

\paragraph{Consequences.} The one-step bounds of \cref{thm:transfer-general}(c),(d) and \cref{lem:pl-examples} are derived from the
upper-model inequality $f(z)\le m_u(w)+\frac{\bar H}2\norm{w-u}^{2}$ alone. By (iii) they hold for sketched steps with an
extra factor $c_\eta^{2}$, and the comparisons of both methods use exact residuals here.
\begin{itemize}\itemsep1pt
\item \emph{Root, $\fstar=0$.} Every such bound $\Gamma$ becomes $c_\eta^{2}\Gamma$. If $c_\eta^{2}\Gamma(s)\le s$ for all $s$ on
$[0,\Delta]$, the values $f(x_k)$ do not increase, all points $u_k$ lie in $\Lev$, and the proof of \cref{thm:transfer-general}(a) gives
$\Delta_k\le c_\eta^{2}\Gamma(\Delta_{k-1})$. Under the LEB this condition holds if $\eta=0$, or if $0<\eta\le\frac13$ and
$\Delta\le\frac{(1+\eta)\kappa^{2}}{4\eta\bar H}$, and the local rate stays quadratic:
$\Delta_{k+1}\le\frac{c_\eta^{2}\bar H}{2\kappa^{2}}\Delta_k^{2}$ once $\bar H\Delta_k<\kappa^{2}$.
\item \emph{Model PL inequality, $\fstar\ge0$.} With $\lambda'=\lambda\min\{1,H_{\rm ref}/\bar H\}$, (iii) and the argument of
\cref{thm:transfer-general}(d) give $\Delta(z)\le c_\eta^{2}(1-\lambda')\Delta(u)+(c_\eta^{2}-1)\fstar$. If $\eta<\lambda'/(2-\lambda')$, then
$c_\eta^{2}(1-\lambda')<1$ and
\[
 \Delta_N\le\bigl(c_\eta^{2}(1-\lambda')\bigr)^{N}\Delta+\frac{2\eta\fstar}{(1+\eta)\lambda'-2\eta},
\]
provided the model PL inequality holds on $\{x:\ \Delta(x)\le\max\{\Delta,\frac{2\eta\fstar}{(1+\eta)\lambda'-2\eta}\}\}$, which contains
all iterates by induction. The floor is of order $\eta\fstar/\lambda'$ and vanishes at a root.
\end{itemize}

\subsection{Gaussian embeddings}

\begin{lemma}[Gaussian sketch]\label{lem:gauss}
Let $V\subseteq\R^{m}$ be a fixed subspace of dimension $d$, let $\eta,\delta\in(0,1)$, and let $S\in\R^{l\times m}$ have
independent $\mathcal N(0,1/l)$ entries. If $l\ge32\eta^{-2}\bigl(d\ln9+\ln\frac2\delta\bigr)$, then $S$ is an
$\eta$-embedding of $V$ with probability at least $1-\delta$.
\end{lemma}

\begin{proof}
Let the columns of $U\in\R^{m\times d}$ form an orthonormal basis of $V$ and $A=U^{\T}S^{\T}SU-I_d$, a symmetric matrix. The
claim is $\norm A\le\eta$. For a unit $x\in\R^{d}$ the vector $SUx$ has independent $\mathcal N(0,1/l)$ entries, so
$l\norm{SUx}^{2}$ has the $\chi^{2}_l$ law and, by the Chernoff bound with $t-\ln(1+t)\ge t^{2}/4$ and $-t-\ln(1-t)\ge t^{2}/2$ on
$[0,1)$,
\[
 \Prob\bigl(\abs{x^{\T}Ax}>t\bigr)=\Prob\bigl(\abs{\norm{SUx}^{2}-1}>t\bigr)\le2e^{-lt^{2}/8},\qquad t\in(0,1).
\]
Let $\mathcal N$ be a maximal $\frac14$-separated subset of the unit sphere of $\R^{d}$. It is a $\frac14$-net, and $\abs{\mathcal
N}\le9^{d}$ by comparing volumes. Choose a unit $x$ with $\norm A=\abs{x^{\T}Ax}$ and $y\in\mathcal N$ with $\norm{x-y}\le\frac14$. Then
$\abs{x^{\T}Ax-y^{\T}Ay}\le\abs{\ip{Ax}{x-y}}+\abs{\ip{A(x-y)}{y}}\le\frac12\norm A$, so $\max_{y\in\mathcal N}\abs{y^{\T}Ay}\le\frac\eta2$
implies $\norm A\le\eta$. With $t=\frac\eta2$ and the union bound over $\mathcal N$, the failure
probability is at most $2\cdot9^{d}e^{-l\eta^{2}/32}\le\delta$.
\end{proof}

For a linearization at $y$ the relevant subspace is $\range[F(y),J(y)]$, of dimension $d\le n+1$. A fresh sketch drawn after $y$
is independent of $y$, so the lemma applies conditionally on the past, and failure probabilities $\delta_j$ of the
linearizations add up. Sparse embeddings (CountSketch) need $l=O(d^{2}/(\eta^{2}\delta))$ rows and are applied in
$O(\mathrm{nnz}(J))$ time, and subsampled randomized trigonometric transforms need $l=O(\eta^{-2}(d+\ln m)\ln d)$ rows for a
constant failure probability and are applied in $O(mn\log m)$ time \citep{woodruff2014sketching,clarkson2017low,tropp2011improved}.

\subsection{Sketch-and-precondition}

\begin{proposition}[Preconditioned ridge steps]\label{prop:precond}
Let $S$ be an $\eta$-embedding of $\range J(y)$. Write $(SJ(y))^{\T}SJ(y)=V\Sigma^2V^{\T}$ with
$V\in\R^{n\times n}$ orthogonal and $\Sigma$ diagonal and nonnegative. For $\lambda>0$ let $P=V(\Sigma^{2}+\lambda I)^{-1/2}$. Then
$A=\bigl[\begin{smallmatrix}J(y)\\ \sqrt\lambda I\end{smallmatrix}\bigr]$ satisfies
$\frac{\norm w^{2}}{1+\eta}\le\norm{APw}^{2}\le\frac{\norm w^{2}}{1-\eta}$ for all $w\in\R^{n}$, so the condition number of $AP$ is at
most $c_\eta$. Let $d_k=Pw_k$, where $w_k$ is the $k$-th LSQR iterate for $\min_w\norm{APw+(F(y),0)}$ from $w_0=0$, and
$\mathcal R(d)=\norm{F(y)+J(y)d}^{2}+\lambda\norm d^{2}$. Then
\[
 \mathcal R(d_k)-\min\mathcal R\le4\rho^{2k}\norm{F(y)}^{2},\qquad\rho=\frac{c_\eta-1}{c_\eta+1}.
\]
For the three-squares surrogate with $\tau=\norm{F(y)}>0$ and $\lambda=H\tau$,
the objective gap is at most $2\rho^{2k}f(y)$. For $\tau=0$ the zero step solves the norm model.
Using the surrogate in place of the norm subproblem also incurs the model defect in \cref{lem:ts-defect}.
\end{proposition}

\begin{proof}
Since $V^{\T}(J^{\T}S^{\T}SJ+\lambda I)V=\Sigma^{2}+\lambda I$, we get $\norm{SJPw}^{2}+\lambda\norm{Pw}^{2}=\norm w^{2}$. The embedding gives
$\norm{SJPw}^{2}/(1+\eta)\le\norm{JPw}^{2}\le\norm{SJPw}^{2}/(1-\eta)$, and adding $\lambda\norm{Pw}^{2}$ proves the bounds on
$\norm{APw}^{2}=\norm{JPw}^{2}+\lambda\norm{Pw}^{2}$. LSQR is mathematically equivalent to the conjugate gradient method on the normal
equations, so the least-squares gap $\norm{AP(w_k-w_*)}^{2}$ is at most $4\rho^{2k}\norm{APw_*}^{2}$, and
$\norm{APw_*}\le\norm{F(y)}$ because $APw_*$ is a projection of $-(F(y),0)$. The gap equals $\mathcal R(d_k)-\min\mathcal R$. The
three-squares objective is $\frac\tau2+\frac{\mathcal R(d)}{2\tau}$, which gives the last claim.
\end{proof}

The cost of one linearization is the sketch ($O(\mathrm{nnz}(J))$ for CountSketch), one SVD of the $l\times n$ matrix $SJ$
($O(ln^{2})$), and $k=O(\log\frac1{\rm tol})$ LSQR iterations with one product by $J$, one by $J^{\T}$ and two by $V$ each. For
dense $J$ this is $O(mn\log\frac1{\rm tol}+ln^{2})$ instead of $O(mn^{2})$ for a dense SVD. The preconditioner depends on
$\lambda$ only through $(\Sigma^{2}+\lambda I)^{-1/2}$, so the same SVD serves all trial curvatures of a backtracking and all
iterations of the secular equation of the norm model (\cref{app:implementation}). By \cref{prop:precond} the error is relative to
$f(y)$ in Nesterov's scale, so a fixed number of LSQR iterations suffices at a root, and $k\ge\log\frac{2f(y)}{\xi}\big/(2\ln\frac1\rho)$
iterations give an absolute error $\xi$.

If the data are inexact as well, with $\norm{\Fhat(y)-F(y)}\le \eF$ and $\norm{\Jhat(y)-J(y)}\le \eJ$, and $S$ is an $\eta$-embedding of
$\range[\Fhat(y),\Jhat(y)]$, then $\abs{\norm{Sv}-\norm v}\le\eta\norm v$ on this subspace, and the uncalibrated sketched model
$\norm{S(\Fhat(y)+\Jhat(y)(z-y))}$ differs from $m_y(z)$ by at most $(1+\eta)(\eF+\eJ\norm{z-y})+\eta\,m_y(z)$. The absolute part and the part relative to the model value then enter
\cref{thm:inexact-adaptive,cor:relative} separately.

\section{Lower Bounds}
\label{app:lower}

\paragraph{Methods of GN type.} Following \citet{yudin2026optimal}, a method is of GN type if it calls the
linearization oracle at points $x_0,x_1,\dots$ with
\[
 x_k\in x_0+\operatorname{span}\bigl\{\Jhat(x_i)^{\T}u:\ u\in\R^{m},\ i<k\bigr\},
\]
where $\Jhat$ is the \emph{observed} Jacobian, and between two calls it may evaluate residuals at points of this
set. The choices may depend on all previous answers and on independent randomization. For $g=0$ both methods of this
paper are of GN type: every step $T_H(y)-y$ and every momentum step lies in $\range J(y)^{\T}$ by the optimality
condition, and $y_k$ is an affine combination of earlier points.

\paragraph{The lower bounds of \cref{tab:det} hold for every oracle of this paper.} Inexact oracles of every type
admit exact answers, since the error bounds are upper bounds. A finite sum with identical terms and a sampled
oracle with zero variance return exact values. A sketched oracle returns $(SF(x),SJ(x))$, computed from
$(F(x),J(x))$ and an independent $S$, and the rows of $SJ(x)$ lie in the row space of $J(x)$, so the span generated by
the observed Jacobians is contained in the span generated by the exact ones. The lower bounds of
\citet{yudin2026optimal} hold pathwise for randomized methods of GN type, so no method of GN type with any of these
oracles needs fewer linearizations on all instances than the last row of \cref{tab:det} states.

\subsection{Accuracy barriers: proof of \cref{prop:necessary}}

\begin{proposition}[What is necessary]\label{prop:necessary}
\begin{parts}
\item[(a)] For all $M,\eF>0$ there are two one-dimensional systems with exact Jacobians and the
same inexact residuals of error $\eF$ such that every method has
$\norm{G_M}\ge\sqrt{M\eF}$ at its output on one of them. There is another such pair for which
every output has $\norm{F}\ge\eF$ on one of the two systems.
\item[(b)] For all $M,\eJ>0$ there is a system with exact residuals and Jacobian error $\eJ$ on
which every method of GN type stays at a point with $\norm{G_M}\ge\eJ$.
\end{parts}
\end{proposition}

Hence the orders $\eF\sim\eps^{2}/L$ and $\eJ\sim\eps$ of the first row of \cref{tab:accuracy} and
the order $\eF\sim\eps$ of the second row cannot be improved.

\begin{proof}[Proof of \cref{prop:necessary}]
(a) Let $n=m=1$, $\phi=\abs\cdot$, $g=0$, $d=\sqrt{\eF/M}$, $s=Md=\sqrt{M\eF}$ and $F_\pm(x)=s(x\mp d)$. The oracle
answers $\Fhat(x)=sx$ and $\Jhat(x)=s$ on both instances. The Jacobian is exact, and the error of the residual is
$\abs{\Fhat-F_\pm}=sd=\eF$. The transcripts coincide, so with the same internal randomness every method has the same output
$\hat x$ on both instances. For the scalar model $s\abs{z\mp d}$ the GN step is a soft-thresholding step, and
$\norm{G_M(x)}=\min\{s,M\abs{x\mp d}\}$. Since $\max\{\abs{\hat x-d},\abs{\hat x+d}\}\ge d$, one of the two instances has
$\norm{G_M(\hat x)}\ge\min\{s,Md\}=\sqrt{M\eF}$. For the second claim take $F_\pm(x)=x\mp\eF$ with the answers
$\Fhat(x)=x$ and $\Jhat(x)=1$: every output satisfies $\max_\pm\abs{F_\pm(\hat x)}=\max_\pm\abs{\hat x\mp\eF}\ge\eF$.

(b) Let $n=m=1$, $\phi=\abs\cdot$, $g=0$ and $F(x)=\eJ(x-d)$ with $d\ge\eJ/M$ and $x_0=0$. The oracle returns $F$
exactly and $\Jhat\equiv0$, an error $\eJ$. The span of the observed Jacobians is $\{0\}$, so every method of GN type
stays at $x_0$, where $\norm{G_M(0)}=\min\{\eJ,Md\}=\eJ$.
\end{proof}

Part (a) holds for every fixed random seed and uses only the equality of transcripts. For a randomized method, at least one of the two instances attains the stated lower bound with probability at least one half.

\subsection{Mixed errors: the exact minimax accuracy in one dimension}

For errors with an absolute and a relative part the best achievable accuracy can be computed exactly for one linear
equation. Let $\mathcal W(w)=\min\bigl\{w,\max\bigl\{\frac{2\alpha}{1-\eta},\frac{2\alpha+\eta w}{1+\eta}\bigr\}\bigr\}$.

\begin{theorem}[Exact minimax error with mixed errors]\label{thm:interval}
Consider the equation $F(x)=s(x-z)=0$ with a known slope $s\ne0$ and an unknown root $z$ in an interval $I_0$ of width
$W$, and let a call at any $x\in\R$ return $Y$ with $\abs{Y-(x-z)}\le\alpha+\eta\abs{x-z}$, where $\alpha\ge0$ and
$\eta\in[0,1)$; this is a residual with the mixed error $\abs{\Fhat-F}\le\abs s\alpha+\eta\abs F$. Over deterministic adaptive methods that make $k$ calls and
then output $\hat z$, the worst-case error $\sup\abs{\hat z-z}$, over $z\in I_0$ and admissible answers, equals $\mathcal
W^{\circ k}(W)/2$, the $k$-fold composition of $\mathcal W$ applied to $W$. The method that queries the midpoint of the current set of compatible
roots and returns its midpoint attains this value.
\end{theorem}

\begin{proof}
Let $P=\frac{2\alpha}{1-\eta}$ and $C(w)=\frac{2\alpha+\eta w}{1+\eta}$, so $\mathcal W(w)=\min\{w,\max\{P,C(w)\}\}$, a nondecreasing function.

\emph{Compatibility.} An answer $Y$ at $x$ is compatible with a root $z$ if $\abs{Y-t}\le\alpha+\eta\abs t$ for $t=x-z$. Two roots
$l\le u$ admit a common answer if and only if
\begin{equation}\label{eq:compat}
 u-l\le2\alpha+\eta\bigl(\abs{x-l}+\abs{x-u}\bigr),
\end{equation}
because the two answer intervals have centers $x-l$ and $x-u$ and radii $\alpha+\eta\abs{x-l}$ and $\alpha+\eta\abs{x-u}$. The endpoints $t-\alpha-\eta\abs t$ and $t+\alpha+\eta\abs t$ of the answer interval
are increasing in $t$ because $\eta<1$, so an answer compatible with $l$ and $u$ is compatible with every root between them. Hence the roots compatible with all answers form an interval.

\emph{Upper bound.} Let the current interval have width $w$ and let the method query its midpoint $x$. Take two roots $l\le u$ of
the interval that remain compatible, and let $d=u-l$. If $l\le x\le u$, the distances in \eqref{eq:compat} add up to $d$, so $d\le
2\alpha+\eta d$ and $d\le P$. If both lie on one side of $x$, the farther one is at distance at most $\frac w2$, so the distances add
up to at most $w-d$ and $d\le C(w)$. Hence the new width is at most $\mathcal W(w)$, after $k$ calls it is
at most $\mathcal W^{\circ k}(W)$ by monotonicity, and the midpoint is within half of it from every compatible root.

\emph{Lower bound.} Let the method query any $x$, also outside the current interval of width $w$. If $C(w)\le P$, the adversary
keeps any subinterval of length $\min\{w,P\}=\mathcal W(w)$: its endpoints satisfy \eqref{eq:compat} because their distances to
$x$ add up to at least their separation $d$, and $d\le2\alpha+\eta d$. If $C(w)>P$, then $\eta>0$ and $C(w)<\frac w2$: subtracting
$(1-\eta)C>2\alpha$ from $(1+\eta)C=2\alpha+\eta w$ gives $2\eta C<\eta w$. Then $\mathcal W(w)=C(w)$. The adversary keeps the
subinterval of length $C(w)$ at the endpoint of the current interval that is farther from $x$. This endpoint is at distance $D\ge\frac
w2>C(w)$, so the subinterval lies on one side of $x$, and the distances of its endpoints add up to $2D-C(w)\ge w-C(w)$, so
\eqref{eq:compat} holds by the definition of $C(w)$. In both cases one answer is compatible with a whole subinterval of width
$\mathcal W(w)$. After $k$ calls an interval of width $\mathcal W^{\circ k}(W)$ of roots is compatible with
all answers, and the output is at distance at least half of it from one of its endpoints.
\end{proof}

For $\alpha=0$ the map is $\mathcal W(w)=\frac{\eta}{1+\eta}w$: each observation contracts the uncertainty by this exact factor. For
$\alpha>0$ the widths decrease to the fixed point $P$, so the error plateau is $\frac{\alpha}{1-\eta}$. The update is implementable: it
inverts the two monotone endpoint functions. It also applies to nonlinear scalar equations: if $\abs{\Fhat-F(x)}\le\alpha+\eta\abs{F(x)}$
and the measured slope $A\ne0$ satisfies $\abs{F(x)-At}\le e\abs t+d$ for $t=x-z$ (for example $e=\abs{J(x)-A}$ and $d=\frac L2t^{2}$), then $Y=\Fhat/A$
obeys the observation model with $\alpha'=\frac{\alpha+(1+\eta)d}{\abs A}$ and $\eta'=\eta+\frac{(1+\eta)e}{\abs A}$, which gives guaranteed enclosures of the root whenever $\eta'<1$.

\subsection{Sample barriers}

\begin{lemma}[Heavy-tailed mean estimation and its consequences]\label{lem:mean-lower}
Let $t\in(1,2]$, $\sigma>0$ and $0<\delta<\frac12$.
\begin{enumerate}\itemsep1pt
\item[(a)] For every $a\in(0,\frac\sigma2]$ there are two laws on $\R$ with means $\pm a$ and $t$-th central moment at most
$\sigma^{t}$ such that every procedure that decides between them from $n$ independent samples with error probability at
most $\delta$ under both laws needs
\[
 n\ge\frac{\log\frac1{2\delta}}{2\,(2a^{t}/\sigma^{t})^{\frac1{t-1}}} .
\]
\item[(b)] Let $g=0$ and $\phi=\abs\cdot$. For every $M>0$ and $\eps>0$ with $4\eps^{2}/M\le\frac\sigma2$, every method that
finds a point with $\norm{G_M(x)}\le\eps$ with probability $1-\delta$ on all one-dimensional affine instances with
exact Jacobian and residual noise of $t$-th central moment at most $\sigma^{t}$ needs at least the number of residual
samples in (a) with $a=4\eps^{2}/M$. For every $\kappa>0$ and $0<\eps<\frac\sigma2$, every method that finds a point with
$\abs{F(x)}\le\eps$ with probability $1-\delta$ on all such instances with $F'\equiv\kappa$ needs at least
\[
 \Bigl(\frac{\sigma}{2\eps}\Bigr)^{\frac t{t-1}}\log\frac1{2\delta}
\]
residual samples.
\end{enumerate}
\end{lemma}

\begin{proof}
(a) Let $\pi=(2a^{t}/\sigma^{t})^{1/(t-1)}$. Then $\pi\le\frac12$ because $a\le\frac\sigma2$. Under $P_\pm$ let $X=\pm a/\pi$
with probability $\pi$ and $X=0$ otherwise. The means are $\pm a$, and
$\E\abs{X-\E X}^{t}=(1-\pi)a^{t}+\pi\abs{a/\pi-a}^{t}\le2a^{t}\pi^{1-t}=\sigma^{t}$. With $n$ samples, the event that all
samples vanish has probability $(1-\pi)^{n}$ under both laws, and on it the procedure sees the same transcript and
makes the same decision (in law). Hence the two error probabilities add up to at least $(1-\pi)^{n}$. If both are at
most $\delta$, then $n\ge\log\frac1{2\delta}/(-\log(1-\pi))\ge\log\frac1{2\delta}/(2\pi)$, because
$-\log(1-\pi)\le2\pi$ for $\pi\le\frac12$.

(b) \emph{Stationarity.} Let $F(x,\zeta)=2\eps x-X(\zeta)$ with $X$ from (a) and $a=4\eps^{2}/M$, so that
$F_\pm(x)=2\eps(x\mp d)$ with $d=a/(2\eps)=2\eps/M$. By the formula for $G_M$ in the proof of \cref{prop:necessary},
$\norm{G_M(x)}\le\eps$ if and only if $\abs{x\mp d}\le\eps/M$. These two sets are disjoint, so an output with
$\norm{G_M}\le\eps$ decides between the two laws. Every residual sample reveals one sample of $X$, and the Jacobian
$2\eps$ carries no information.

\emph{Root.} Let $F(x,\zeta)=\kappa x-X(\zeta)$ with $X$ from (a) and some $a\in(\eps,\frac\sigma2]$. Then
$F_\pm(x)=\kappa x\mp a$, and $\abs{F_\pm(\hat x)}\le\eps<a$ implies that $\hat x$ has the sign of the mean. Hence the
bound of (a) holds for every such $a$, and letting $a\downarrow\eps$ gives
$n\ge\log\frac1{2\delta}\big/\bigl(2\,(2\eps^{t}/\sigma^{t})^{\frac1{t-1}}\bigr)=(\frac{\sigma}{2\eps})^{\frac t{t-1}}\log\frac1{2\delta}$,
since $2\cdot2^{\frac1{t-1}}=2^{\frac t{t-1}}$.
\end{proof}

\paragraph{A fixed sketch can fail.} Let $S\in\R^{l\times m}$ be fixed with $Sv=0$ for a unit vector $v$, and for
$n=1$ and $d\in\R$ let $F_d(x)=(x-d)v$, so that $f_d(x)=\abs{x-d}$ and $\fstar=0$. The sketched data $SF_d(x)=0$ and
$SJ_d(x)=0$ do not depend on $d$. The unnormalized sketched residual is identically zero, so its regularized step stays at the base point.
The normalization in \cref{prop:sketch} is undefined when $F_d(x)\ne0$. The observed Jacobian rows are zero, so every
method of GN type with this sketch stays at $x_0$. Every method that sees only sketched data has the same output $\hat x$ on $F_d$ and $F_{-d}$, so $\max_\pm f_{\pm d}(\hat x)\ge\abs d$.
This is why the sketches of \cref{app:sketch} are drawn afresh for every linearization.

\subsection{Finite populations}

For finite sums with high probability the analogous barrier is a hidden component. Let the population be either all zeros or
have the single nonzero entry $T\sigma/\sqrt{T-1}$ at a uniformly random index. Both have population variance at most $\sigma^{2}$, and
the means are $0$ and $\sigma/\sqrt{T-1}$. A design that observes $b$ distinct components misses the hidden index with
probability $1-\frac bT$, and then its transcript is the all-zero one. As in the proof of \cref{lem:mean-lower}(a), an estimate with error below
$\sigma/(2\sqrt{T-1})$ fails with probability at least $\frac12(1-\frac bT)$ on one of the two populations, so failure probability $\delta$
requires $b\ge T(1-2\delta)$, which tends to $T$ as $\delta\to0$. In mean square, by
contrast, \eqref{eq:finite} reaches the squared error $\sigma^{2}/(4(T-1))$ with $b\ge\frac45T$ for every population.

\begin{proposition}[Finite-population minimax risk]\label{prop:finite-minimax}
Let $T\ge2$, $1\le b\le T$ and $\sigma\ge0$. Consider populations $z\in\R^{T}$ with $\frac1T\sum_i(z_i-\bar z)^{2}\le\sigma^{2}$, and estimators of
$\bar z$ that observe $b$ distinct entries chosen adaptively (each index may depend on the values seen so far and on
independent randomization). Then
\[
 \inf_{\text{design, estimator}}\ \sup_z\ \E(\hat z-\bar z)^{2}=\frac{\sigma^{2}(T-b)}{b(T-1)},
\]
and the mean of a uniformly random $b$-subset attains the infimum. The same holds for vectors in any positive dimension with $\sigma^{2}$ the population
variance, and for the root $\bar z/s$ of $F=\frac1T\sum_iF_i$ with $F_i(x)=sx-z_i$, $s\ne0$ known, after division by $s^{2}$.
\end{proposition}

\begin{proof}
The upper bound is \cref{lem:finite}. For the lower bound assume $b<T$ and $\sigma>0$. Let $D$ be uniform on the sphere of radius
$\sqrt T\sigma$ in the $(T-1)$-dimensional space $\{\mathbf 1\}^{\perp}$, let $\theta$ be uniform on $[-A,A]$ and independent of $D$, and let
$z=\theta\mathbf 1+D$. Every such population has variance $\sigma^{2}$ and mean $\theta$.

\emph{Adaptivity does not help.} The law of $z$ is invariant under permutations of the coordinates, so given the observed entries
and the seed the unobserved ones are exchangeable. Revealing the entries $z_1,z_2,\dots$ in this fixed order instead of the
requested indices therefore does not change the joint law of the transcript and $\theta$, by induction over the calls, and every
design-estimator pair has the risk of an estimator $h(z_1,\dots,z_b,U)$ with independent $U$.

\emph{Reflection.} Let $q=\mathbf 1_{\{1,\dots,b\}}/b-\mathbf 1/T\in\{\mathbf 1\}^{\perp}$, so $\norm q^{2}=\frac{T-b}{bT}$ and $u=\ip Dq=\frac1b\sum_{i\le b}D_i$. The data
are equivalent to $(y,c)$ with $y=\theta+u$ and $c_i=D_i-u$, $i\le b$. The reflection $D\mapsto D-2\ip Dq\,q/\norm q^{2}$ preserves the law of
$D$, maps $u$ to $-u$ and keeps every $c_i$, because $q_i/\norm q^{2}=1$ for $i\le b$. Moreover $\abs u\le\sqrt T\sigma\norm q=R:=\sigma\sqrt{(T-b)/b}$.
For $A>R$ and fixed $D$, the variable $y$ is uniform on $[-A+u,A+u]\supseteq[-A+R,A-R]$. Restricting to the smaller interval, pairing $D$ with
its reflection, and using $\frac12\bigl((h-y+u)^{2}+(h-y-u)^{2}\bigr)=(h-y)^{2}+u^{2}$ give the Bayes risk
lower bound $(1-\frac RA)\E u^{2}$. By isotropy,
$\E u^{2}=\norm q^{2}\frac{T\sigma^{2}}{T-1}=\frac{\sigma^{2}(T-b)}{b(T-1)}$. The minimax risk is at least
every Bayes risk, and $A\to\infty$ gives the claim. For vectors, embed the scalar prior
in one coordinate. For the root, each component query reveals $z_i$, the Jacobian $s$ carries no information, and the squared
error scales by $s^{-2}$.
\end{proof}

This is the classical minimax property of the sample mean \citep{bickel1981minimax}, extended to adaptive designs.

\section{Implementation and Numerical Linear Algebra}
\label{app:implementation}

This appendix describes how the subproblems are solved, how the code relates to \cref{alg:agn,alg:agnr}, and how the
baselines are implemented. The code is in the directory \texttt{experiments/agnlib} of the supplementary material.

\subsection{Euclidean residuals}

For $\phi=\norm\cdot$ and $g=0$ one iteration needs the steps $\min_d\Phi_H(d)$, $\Phi_H(d)=\norm{F+Jd}+\frac H2\norm d^{2}$, for several
curvatures: the trial curvatures of the backtracking and the curvature $M_k$ of the momentum step, which for $g=0$ is
$V_{M,a}(y,v)=v+(T_M(y)-y)/a$. All of them come from one thin SVD $J=U\operatorname{diag}(s)V^{\T}$, computed once per
linearization in $O(mn^{2})$ operations ($m\ge n$). Singular values below $\epsilon_{\rm mach}\max\{m,n\}s_{\max}$ are dropped. Let
$c=U^{\T}F$ and $\varrho=\norm{F-Uc}$, the part of the residual outside $\range J$.

\paragraph{Example: systems of equations.} For $\phi=\norm\cdot$ and $g=0$ write $b=F(y_k)$,
$A=J(y_k)$ and let $d_H=-(A^{\T}A+\lambda_HI)^{-1}A^{\T}b$ be the Levenberg--Marquardt direction
when the predicted residual is nonzero. Its damping solves $\lambda_H=H\norm{b+Ad_H}$. If the predicted residual vanishes, use the minimum-norm solution $d_H=-A^+b$ as described below. Then
\begin{equation*}
 z_k=y_k+d_{H_k},\qquad v_k=v_{k-1}+\frac{k+1}{2}\,d_{M_k}.
\end{equation*}
Both updates come from one factorization of $A$. Near a nondegenerate root the damping vanishes
and the direction is the minimum-norm Newton correction when the zero-residual condition below holds. Far from a root the long steps of $v_k$ can overshoot,
and the comparison detects exactly these iterations. With the explicit damping
$\lambda_H=H\norm{b}$ of the method of three squares the same two algorithms need no scalar
equation for the damping. We call them \algname{ATS} and \algname{ATS-R}.

\emph{Ridge steps.} For $\lambda>0$ the step $d(\lambda)=-(J^{\T}J+\lambda I)^{-1}J^{\T}F=-V\operatorname{diag}\bigl(\frac{s}{s^{2}+\lambda}\bigr)c$ has the
linearized residual norm $\ell(\lambda)=\bigl(\varrho^{2}+\norm{\lambda c/(s^{2}+\lambda)}^{2}\bigr)^{1/2}$. Both cost $O(nr)$ for rank $r$.

\emph{Secular equation.} If $F+Jd\ne0$ at the minimizer, the optimality condition
$J^{\T}(F+Jd)/\norm{F+Jd}+Hd=0$ says $d=d(H\tau)$ with $\tau=\norm{F+Jd}$, that is, $\tau$ is a root of
\[
 \psi(t)=\Bigl(\frac{\varrho^{2}}{t^{2}}+\Bigl\|\frac{Hc}{s^{2}+Ht}\Bigr\|^{2}\Bigr)^{1/2}-1 .
\]
The function $\psi$ is decreasing on $(0,\infty)$ and $\psi(\norm F)\le0$, because $\ell(\lambda)\le\norm F$. If $\varrho>0$, then
$\psi(0+)=\infty$ and the root lies in $(0,\norm F]$. We find it by Brent's method. If $\varrho=0$ and $\norm{Hc/s^{2}}\le1$, the
minimizer is $d=-J^{+}F$ with $F+Jd=0$: the dual vector $w=U\operatorname{diag}(H/s^{2})c$ has $\norm w\le1$ and $J^{\T}w=-Hd$. Otherwise the
root lies in $(0,\norm F]$ again.

\emph{Three squares.} The step of the method of three squares is the ridge step with $\lambda=H\norm F$. It needs no root
finding. It is also a certified approximate minimizer of $\Phi_H$: with $\ell=\norm{F+Jd}\le\tau=\norm F$, the vector $u=(F+Jd)/\tau$
satisfies $\norm u\le1$ and $J^{\T}u=-Hd$, so for every $w$
\[
 \Phi_H(d)+\frac H2\norm{w-d}^{2}\le\Phi_H(w)+\ell\Bigl(1-\frac\ell\tau\Bigr),\qquad \ell\Bigl(1-\frac\ell\tau\Bigr)\le\frac\tau4 .
\]
This is an inexact solve in the strong sense of \cref{def:inexact}, with an error that vanishes when $\ell=\tau$ or $\ell=0$. The
code can refine the step by the secular equation whenever the certificate exceeds a tolerance. This option was not used in the
reported experiments.

\emph{Krylov solvers.} For large sparse $J$ the ridge steps can be computed by LSQR with damping $\sqrt\lambda$
\citep{paige1982lsqr}. The Golub--Kahan bidiagonalization of $J$ started from $F$ does not depend on $\lambda$, so after $k$ steps
the steps for all damping values, and hence all trial curvatures and all iterations of the secular equation, come from one
$(k+1)\times k$ bidiagonal least-squares problem. LSMR has the same property \citep{fong2011lsmr}. A Krylov step stays in
$\range J^{\T}$, so the methods remain of GN type. With the $\lambda$-dependent preconditioner of \cref{prop:precond}, our
sketch-and-precondition code restarts LSQR for each curvature, with tolerances $10^{-12}$ and at most 500 iterations.

\subsection{Scalar residuals with an \texorpdfstring{$\ell_1$}{l1} term}

For $m=1$, $\phi\in\{\abs\cdot,\max\{\cdot,0\}\}$ and $g=\lambda\norm\cdot_1$ the subproblem
$\min_d\phi(r+j^{\T}d)+\lambda\norm{p+d}_1+\frac H2\norm d^{2}$, with center $p$, is solved through its dual. Write $\phi(u)=\max_{\varsigma\in[\varsigma_0,1]}\varsigma u$
with $\varsigma_0=-1$ for $\abs\cdot$ and $\varsigma_0=0$ for $\max\{\cdot,0\}$. For fixed $\varsigma$ the inner minimizer is
$d(\varsigma)=\operatorname{soft}(p-\varsigma j/H,\lambda/H)-p$, and the derivative of the concave dual function is
$\gamma(\varsigma)=r+j^{\T}d(\varsigma)$, a nonincreasing function. If $\gamma(1)\ge0$ the answer is $d(1)$; if $\gamma(\varsigma_0)\le0$ it is $d(\varsigma_0)$;
otherwise the root of $\gamma$ is found by 80 bisection steps, or in closed form $\varsigma=rH/\norm j^{2}$ if $\lambda=0$. The primal minimizer is
$d(\varsigma^{*})$ because the Lagrangian is strongly convex in $d$. For the step from $y$ the center is $p=y$. For the momentum step,
the substitution $w=v+e/a$ turns \eqref{eq:aux} into the same problem in $e$ with curvature $M$ and center $p=av$, because
$ag(v+e/a)=\lambda\norm{av+e}_1$. Then $v_k=v_{k-1}+e/a$.

\subsection{From the algorithms to the code}

\paragraph{Parameters.} In all experiments $H_0=1$, $\theta=0$ and $\sigma=10$, that is, the backtracking starts from a tenth of the last
accepted curvature. The test \eqref{eq:test} is checked with the relative
tolerance $10^{-13}\max\{1,\abs{\rm rhs}\}$ to absorb rounding. The starting curvature of a backtracking is floored at $10^{-12}$, and a
trial is accepted as a safeguard when $H>10^{30}$.

\paragraph{Differences from \cref{alg:agn,alg:agnr}.} We list every deviation of the code from the algorithms as stated.
\begin{itemize}\itemsep1pt
\item \Cref{alg:agnr}: the residual at $y$ is not evaluated at $k=1$, where $y=v=x_{i-1}$ and the comparison cannot fail. This saves one residual
evaluation and does not change the iterates.
\item \Cref{alg:agn}: the backtracking of the second step from $x_{k-1}$ starts from the last curvature accepted for such a step
divided by $\sigma$ (from $H_k$ at the first such step), not from $H_k/\sigma$. Accepted curvatures stay below $\bar H$, so
\cref{thm:transfer-general,thm:accel-general} hold unchanged. Only the trial count of \cref{lem:backtracking} for these steps changes.
\item Sketch-and-solve (\cref{fig:sketch}) uses a fresh sketch per linearization with $l=4n$ rows and the allowance $\beta=0$, not the
allowance of \cref{prop:sketch}. With $l=4n$, CountSketch and uniform row sampling have no worst-case embedding guarantee. These
runs therefore illustrate the method and are not covered by \cref{prop:sketch}.
\item Injected errors (\cref{fig:inexact}) use the allowance $\beta=2(e_{\rm abs}+e_{\rm rel}\fhat(y))/(1-e_{\rm rel})$, the bound on the value
errors at the center and at the trial point. The Jacobian term $\eJ^{2}/(2c)$ of \cref{thm:inexact-adaptive} is omitted.
\item The stochastic method (\cref{fig:stochastic}) is a practical variant of \cref{alg:agnr} described in \cref{app:experiments}. It
uses geometric batch growth instead of the fixed batches of \cref{prop:batch}, a geometric median of block means instead of
the selection rule of \cref{lem:mom} \citep{minsker2015geometric}, and small-batch increments for the values at $y_t$ and at
trial points.
\end{itemize}

\subsection{Baselines}

\algname{GN} and \algname{TS} are the prox-linear method and the method of three squares with the same backtracking as our
methods. \algname{APL-8} is Algorithm~8 of \citet{drusvyatskiy2019efficiency} with the fixed curvature $\tilde\mu=2L$, run only when a
Lipschitz constant $L$ is known for the instance. Its iterates $x_k=y_k+d_k$ are not safeguarded. \algname{APL-12} is their
Algorithm~12 with the backtracking of Algorithm~11, step curvature $\mu=1/(\alpha t)$ and test curvature $1/t=\alpha\mu$, $\alpha=\eta=\frac12$
(our $\theta=1-\alpha$). Its step size only decreases, so its curvature never decreases. \algname{LM} is MINPACK's \texttt{lmder}
through \texttt{scipy.optimize.least\_squares(method="lm")} with the analytic Jacobian, tolerances $10^{-15}$ and at most $100$
residual evaluations per allowed linearization. Its trace records the best residual norm after every residual evaluation and
counts Jacobian evaluations as linearizations. LM applies only to Euclidean residuals.

\subsection{Cost per linearization}

With a dense Jacobian the SVD costs $O(mn^{2})$, each trial step $O(nr)$ plus one residual evaluation, and the secular equation
$O(r)$ per evaluation of $\psi$. In Python the SVD dominates the time of all GN-type methods on our dense instances, which is
why LM, whose QR-based steps are implemented in Fortran, is faster in time on small Euclidean problems even when it needs
more linearizations. For $m\gg n$, sketch-and-precondition replaces the SVD of $J$ by an SVD of the $l\times n$ matrix $SJ$ and
$O(\log\frac1{\rm tol})$ products with $J$ and $J^{\T}$ (\cref{prop:precond}).

\section{Experimental Details and Additional Results}
\label{app:experiments}

\subsection{Environment and protocol}

All experiments ran on one laptop with an Apple M2 Max processor (12 cores) and 96\,GB of memory under macOS (Darwin 27.2.0),
with Python 3.12.0, NumPy 2.4.2 and SciPy 1.15.3 \citep{harris2020array,virtanen2020scipy}. NumPy, which computes all SVDs and
QR factorizations of our code, uses Apple's Accelerate library for BLAS and LAPACK. SciPy, which provides MINPACK, LSQR and the ODE
solver, is linked to OpenBLAS 0.3.29. Figures were made with Matplotlib 3.10.1 \citep{hunter2007matplotlib}. Every run used one
thread: the variables \texttt{VECLIB\_MAXIMUM\_THREADS}, \texttt{OPENBLAS\_NUM\_THREADS}, \texttt{OMP\_NUM\_THREADS} and related
ones were set to $1$ before NumPy was loaded, and threadpoolctl 3.7.0 limited the thread pools. The deterministic runs were repeated three times and the fastest run was kept (one
run if it took longer than $5$\,s). The iterates do not depend on the repetition. The budget was 5000 linearizations and 60\,s per
run, and runs stopped at $f(x)-f_{\rm ref}\le10^{-12}(f(x_0)-f_{\rm ref})$. The reference value $\fstar$ of an instance is the smaller of
the certified or independently computed value $f_{\rm ref}$ and the best value found by any method. A linearization is one
Jacobian evaluation. Residual evaluations of trial points are recorded separately. Times include everything except problem
construction. The two experiments behind \cref{fig:regimes}(a) and \cref{fig:sampling} were run separately on a Linux
virtual machine (two cores of an Intel Xeon processor at 2.3\,GHz) with Python 3.13.18, NumPy 2.5.3 and SciPy 1.18.1. They
report only counts of linearizations and samples, which do not depend on the hardware. \Cref{fig:regimes,fig:sampling} were
drawn on the same machine with Matplotlib 3.11.2.

\subsection{Problems}

\Cref{tab:problems} lists the deterministic instances. The NIST StRD problems are the nine nonlinear regression problems
with the difficulty labels given in their data files, each from both certified starting points. The objective $f=\norm F$ is the Euclidean norm
of the residual vector and $f_{\rm ref}$ is the square root of the certified residual sum of squares \citep{nist1999strd}. The
Nesterov--Chebyshev--Rosenbrock (NCR) system \citep{jarre2013nesterov} is $F_1=\frac12(x_1-1)$, $F_{i+1}=x_{i+1}-2x_i^{2}+1$, from $x_0=(-1,1,\dots,1)$. The soft
Bellman residual is $F(V)=V-\mathcal T(V)$ for an entropy-regularized \citep{haarnoja2017reinforcement} Markov decision process with 60 states, 4 actions,
discount $0.95$, temperature $0.05$, random transition kernels and Gaussian rewards. Here $\mathcal T$ is the soft Bellman operator and
$x_0=0$. Softplus regression has $F(x)=\operatorname{softplus}(Ax)-b$ with $A\in\R^{1000\times100}$ of condition number $10^{3}$ and noise
level $0.5$. The WDBC data \citep{wolberg1995wdbc} have 569 samples and 30 standardized features plus an intercept. The logistic
residual vectors are the per-sample losses $\log(1+e^{-d_i^{\T}x})$ together with $\sqrt\mu\,x$. The $\ell_1$-regularized
problems are $f(x)=\max\{F(x),0\}+\lambda\norm x_1$ with $F(x)=1+\frac1N\sum_i\log(1+e^{-d_i^{\T}x})>0$, convex, so the model is
minorizing. The synthetic instance has $N=2000$ AR(1) Gaussian features with correlation $0.95$, $n=400$ and a 20-sparse
ground truth. For them $f_{\rm ref}$ comes from L-BFGS-B on the split form $x=u-w$, $u,w\ge0$, with three starts.

\begin{table}[H]
\caption{Deterministic instances: $m$ residuals, $n$ variables, whether $\fstar=0$ and whether a Lipschitz constant of $J$ is
available for \algname{APL-8}.}
\label{tab:problems}
\centering\small
\begin{tabular}{llrrcc}
\toprule
Group & Instances & $m$ & $n$ & $\fstar=0$ & $L$ known\\
\midrule
NIST StRD, lower difficulty & Misra1a & 14 & 2 & no & no\\
NIST StRD, average difficulty & Lanczos1 & 24 & 6 & no & no\\
NIST StRD, higher difficulty & MGH09, Thurber, Eckerle4, Rat43, & 6--154 & 2--7 & no & no\\
 & BoxBOD, Bennett5, MGH10 & & & & \\
NCR system & $n=6,8$ & $n$ & $n$ & yes & yes\\
Soft Bellman residual & 60 states & 60 & 60 & yes & coarse estimate\\
Softplus regression & noise $0.5$ & 1000 & 100 & no & yes\\
WDBC logistic residuals & $\mu=10^{-2},10^{-4}$ & 600 & 31 & no & yes\\
$\ell_1$-logistic, WDBC & $\lambda=10^{-3},10^{-4}$ & 1 & 31 & no & yes\\
$\ell_1$-logistic, synthetic & $\lambda=10^{-3}$ & 1 & 400 & no & yes\\
\bottomrule
\end{tabular}
\end{table}

\begin{table}[H]
\caption{Deterministic benchmark, $27$ instances. For each group: the number of instances solved to
the relative gap $10^{-8}$ within $5000$ linearizations and $60$ seconds, and the geometric means of
the ratios to the best method in linearizations and in time (an unsolved instance counts as $64$).
One instance of the first group is solved by no method. Best values are in bold.}
\label{tab:summary}
\centering\small
\begin{tabular}{@{}lcccccc@{}}
\toprule
 & \multicolumn{3}{c}{Systems and least squares (24 instances)} & \multicolumn{3}{c}{$\ell_1$-regularized logistic regression (3 instances)} \\
\cmidrule(lr){2-4}\cmidrule(l){5-7}
Method & solved & linearizations & time & solved & linearizations & time \\
\midrule
GN (prox-linear) & \textbf{23} & 1.58 & 8.05 & 2 & 7.24 & 6.54 \\
Three squares (TS) & \textbf{23} & 1.42 & 3.51 & \multicolumn{3}{c}{not applicable} \\
Levenberg--Marquardt (MINPACK) & \textbf{23} & \textbf{1.25} & \textbf{1.03} & \multicolumn{3}{c}{not applicable} \\
Accelerated prox-linear & 8 & 51.02 & 71.13 & 0 & 64.00 & 64.00 \\
\midrule
\algname{AGN} (\cref{alg:agn}) & \textbf{23} & 2.75 & 16.82 & 2 & 9.46 & 9.62 \\
\algname{AGN-R} (\cref{alg:agnr}) & \textbf{23} & 1.49 & 8.11 & \textbf{3} & \textbf{1.00} & \textbf{1.00} \\
\algname{ATS-R} (three squares, restarts) & \textbf{23} & 1.37 & 3.61 & \multicolumn{3}{c}{not applicable} \\
\bottomrule
\end{tabular}

\end{table}

\paragraph{Benchmark.} \Cref{tab:summary} summarizes $27$ instances: nine NIST nonlinear regression
problems from both certified starting points \citep{nist1999strd}, the
Nesterov--Chebyshev--Rosenbrock system, a soft Bellman residual, softplus regression, logistic
residual vectors, and three $\ell_1$-regularized logistic regressions. On the $\ell_1$-regularized
problems \algname{AGN-R} is the only method that solves all three instances. On systems and least
squares, the accelerated methods with restarts need about as many linearizations as their plain
counterparts ($1.49$ against $1.58$ for the norm model, $1.37$ against $1.42$ for three squares),
as the lower bound for nondegenerate systems suggests, and they win on some of the hardest
instances: NIST MGH09 from its first start takes $66$ linearizations with \algname{AGN-R} and $321$
with Levenberg--Marquardt. Overall, Levenberg--Marquardt needs the fewest linearizations on
Euclidean residuals and is by far the fastest in time, because its steps are compiled code while
ours perform a dense singular value decomposition in Python. \algname{AGN} pays for its second
linearization: it is the method with the complete worst-case theory, and \algname{AGN-R} is the one
we recommend in practice.

\subsection{Deterministic results}

\begin{figure}[H]
\centering
\includegraphics[width=0.85\textwidth]{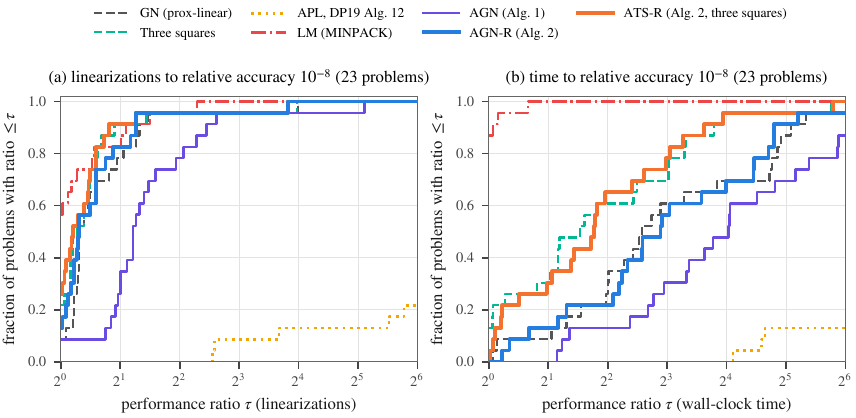}
\caption{Performance profiles on the Euclidean instances solved by at least one method: the fraction of instances on which a
method reaches relative accuracy $10^{-8}$ within the factor $\tau$ of the best method, in linearizations (a) and in time (b).}
\label{fig:profiles}
\end{figure}

\begin{figure}[H]
\centering
\includegraphics[width=\textwidth]{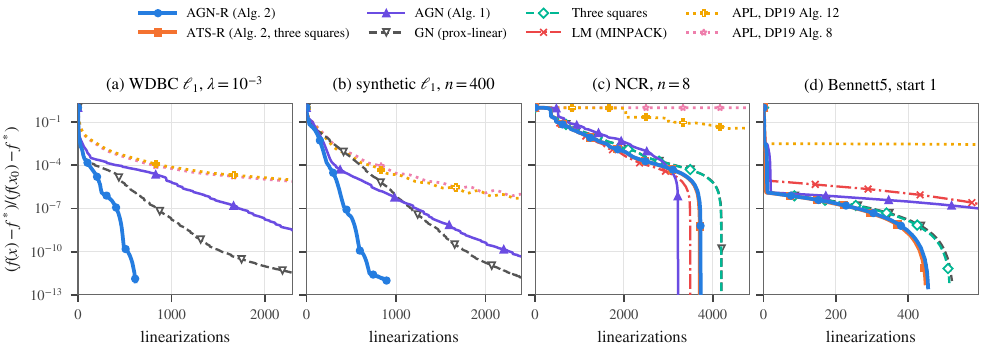}
\caption{Relative gap against linearizations. (a), (b): $\ell_1$-regularized logistic regression, where the
model is minorizing; (c): Nesterov--Chebyshev--Rosenbrock system, $n=8$; (d): NIST Bennett5 from start 1.}
\label{fig:curves}
\end{figure}

\Cref{tab:det-lin,tab:det-time} give the linearizations and the times to relative accuracy $10^{-8}$ for every instance, and
\cref{fig:profiles,fig:curves} show performance profiles and convergence curves on four instances. \Cref{tab:summary-full}
is the summary of \cref{tab:summary} with one more baseline: \algname{APL-8} is the accelerated prox-linear method with the
fixed curvature $2L$, and \algname{APL-12}, called ``accelerated prox-linear'' in the main text, is its variant with
backtracking (\cref{app:implementation}). In the summaries, MGH10 from start 1, which no method
solves, is excluded from the ratios, and times are floored at $0.1$\,ms. \algname{APL-8} needs $L$ and is run only on the
instances with a known (or, for the soft Bellman residual, roughly estimated) constant. It reaches the target on none of them.

\begin{table}[H]
\caption{Summary of the deterministic benchmark with all baselines: instances solved, and geometric means of the ratios to
the best method in linearizations and in time (an unsolved instance counts as $64$). Best values in bold.}
\label{tab:summary-full}
\centering\small
\begin{tabular}{lrrrrrr}
\toprule
 & \multicolumn{3}{c}{Euclidean residuals (24 problems)} & \multicolumn{3}{c}{$\ell_1$-logistic (3 problems)} \\
\cmidrule(lr){2-4}\cmidrule(lr){5-7}
Method & solved & lin. ratio & time ratio & solved & lin. ratio & time ratio \\
\midrule
GN & \textbf{23/24} & 1.58 & 8.05 & 2/3 & 7.24 & 6.54 \\
TS & \textbf{23/24} & 1.42 & 3.51 & n/a & n/a & n/a \\
APL-8 & 0/6 & 64.00 & 64.00 & 0/3 & 64.00 & 64.00 \\
APL-12 & 8/24 & 51.02 & 71.13 & 0/3 & 64.00 & 64.00 \\
LM & \textbf{23/24} & \textbf{1.25} & \textbf{1.03} & n/a & n/a & n/a \\
AGN & \textbf{23/24} & 2.75 & 16.82 & 2/3 & 9.46 & 9.62 \\
AGN-R & \textbf{23/24} & 1.49 & 8.11 & \textbf{3/3} & \textbf{1.00} & \textbf{1.00} \\
ATS-R & \textbf{23/24} & 1.37 & 3.61 & n/a & n/a & n/a \\
\bottomrule
\end{tabular}

\end{table}

\begin{table}[H]
\caption{Linearizations to relative accuracy $10^{-8}$. ``--'': target not reached within the budget; n/a: not applicable
(\algname{APL-8} needs $L$; TS, LM and \algname{ATS-R} need Euclidean residuals). Best values in bold.}
\label{tab:det-lin}
\centering\small
\begin{tabular}{lrrrrrrrr}
\toprule
Problem & GN & TS & APL-8 & APL-12 & LM & AGN & AGN-R & ATS-R \\
\midrule
Misra1a-1 & 30 & 19 & {\color{gray}n/a} & -- & \textbf{12} & 58 & 27 & 18 \\
Misra1a-2 & 7 & 6 & {\color{gray}n/a} & 218 & \textbf{4} & 12 & 6 & 7 \\
MGH09-1 & 77 & 74 & {\color{gray}n/a} & -- & 321 & 152 & \textbf{66} & 67 \\
MGH09-2 & 7 & \textbf{6} & {\color{gray}n/a} & 76 & 17 & 12 & 7 & \textbf{6} \\
Thurber-1 & 16 & 17 & {\color{gray}n/a} & -- & \textbf{13} & 30 & 16 & 17 \\
Thurber-2 & 24 & 11 & {\color{gray}n/a} & -- & \textbf{10} & 61 & 24 & 11 \\
Eckerle4-1 & 17 & 16 & {\color{gray}n/a} & -- & \textbf{14} & 30 & 17 & 17 \\
Eckerle4-2 & \textbf{6} & \textbf{6} & {\color{gray}n/a} & 36 & \textbf{6} & 10 & \textbf{6} & \textbf{6} \\
Rat43-1 & 16 & \textbf{13} & {\color{gray}n/a} & -- & 19 & 34 & 16 & \textbf{13} \\
Rat43-2 & 6 & \textbf{5} & {\color{gray}n/a} & 229 & 6 & 10 & 6 & \textbf{5} \\
BoxBOD-1 & 11 & 10 & {\color{gray}n/a} & -- & 18 & 16 & 10 & \textbf{9} \\
BoxBOD-2 & 11 & 11 & {\color{gray}n/a} & 2246 & \textbf{8} & 20 & 12 & 11 \\
Bennett5-1 & 420 & 413 & {\color{gray}n/a} & -- & 771 & 838 & 367 & \textbf{363} \\
Bennett5-2 & 766 & 761 & {\color{gray}n/a} & -- & \textbf{280} & 1530 & 670 & 667 \\
MGH10-1 & -- & -- & {\color{gray}n/a} & -- & -- & -- & -- & -- \\
MGH10-2 & 214 & 208 & {\color{gray}n/a} & -- & \textbf{112} & 426 & 188 & 183 \\
Lanczos1-1 & 199 & 147 & {\color{gray}n/a} & 562 & \textbf{96} & 397 & 174 & 131 \\
Lanczos1-2 & 126 & 125 & {\color{gray}n/a} & 571 & \textbf{8} & 274 & 112 & 112 \\
NCR, $n=6$ & 569 & 559 & -- & -- & 472 & \textbf{466} & 502 & 495 \\
NCR, $n=8$ & 4198 & 4191 & -- & -- & 3494 & \textbf{3219} & 3726 & 3708 \\
Soft Bellman & 7 & 7 & -- & 344 & \textbf{5} & 12 & 7 & 7 \\
Softplus regr. & 12 & 12 & -- & -- & \textbf{8} & 22 & 12 & 12 \\
WDBC logistic, $\mu=0.01$ & 17 & \textbf{16} & -- & -- & 23 & 31 & 17 & 18 \\
WDBC logistic, $\mu=0.0001$ & \textbf{24} & 25 & -- & -- & 27 & 45 & \textbf{24} & 25 \\
WDBC $\ell_1$, $\lambda=0.001$ & 1063 & {\color{gray}n/a} & -- & -- & {\color{gray}n/a} & 2112 & \textbf{460} & {\color{gray}n/a} \\
WDBC $\ell_1$, $\lambda=0.0001$ & -- & {\color{gray}n/a} & -- & -- & {\color{gray}n/a} & -- & \textbf{2616} & {\color{gray}n/a} \\
Synth. $\ell_1$-logistic & 1356 & {\color{gray}n/a} & -- & -- & {\color{gray}n/a} & 1520 & \textbf{528} & {\color{gray}n/a} \\
\bottomrule
\end{tabular}

\end{table}

\begin{table}[H]
\caption{Milliseconds to relative accuracy $10^{-8}$ (one thread, fastest of three runs). Notation as in \cref{tab:det-lin}.}
\label{tab:det-time}
\centering\small
\begin{tabular}{lrrrrrrrr}
\toprule
Problem & GN & TS & APL-8 & APL-12 & LM & AGN & AGN-R & ATS-R \\
\midrule
Misra1a-1 & 5.8 & 1.1 & {\color{gray}n/a} & -- & \textbf{0.2} & 11.6 & 5.6 & 1.2 \\
Misra1a-2 & 0.5 & 0.2 & {\color{gray}n/a} & 13.2 & \textbf{0.1} & 1.4 & 0.6 & 0.3 \\
MGH09-1 & 24.6 & \textbf{6.3} & {\color{gray}n/a} & -- & 7.0 & 77.8 & 14.0 & 6.4 \\
MGH09-2 & 1.0 & 0.4 & {\color{gray}n/a} & 10.5 & \textbf{0.4} & 2.2 & 1.0 & 0.5 \\
Thurber-1 & 3.7 & 1.7 & {\color{gray}n/a} & -- & \textbf{0.6} & 9.3 & 4.1 & 2.0 \\
Thurber-2 & 5.2 & 1.1 & {\color{gray}n/a} & -- & \textbf{0.4} & 15.4 & 5.8 & 1.3 \\
Eckerle4-1 & 2.6 & 1.0 & {\color{gray}n/a} & -- & \textbf{0.3} & 6.2 & 3.3 & 1.1 \\
Eckerle4-2 & 0.6 & 0.3 & {\color{gray}n/a} & 2.5 & \textbf{0.1} & 1.1 & 0.7 & 0.4 \\
Rat43-1 & 3.0 & 0.9 & {\color{gray}n/a} & -- & \textbf{0.4} & 6.8 & 3.3 & 1.1 \\
Rat43-2 & 0.6 & 0.3 & {\color{gray}n/a} & 15.5 & \textbf{0.2} & 1.0 & 0.7 & 0.3 \\
BoxBOD-1 & 1.2 & 2.0 & {\color{gray}n/a} & -- & \textbf{0.2} & 2.4 & 1.2 & 0.5 \\
BoxBOD-2 & 1.2 & 0.5 & {\color{gray}n/a} & 162.5 & \textbf{0.4} & 2.7 & 1.8 & 0.6 \\
Bennett5-1 & 101.9 & 36.1 & {\color{gray}n/a} & -- & \textbf{17.7} & 288.5 & 133.1 & 57.9 \\
Bennett5-2 & 198.0 & 101.2 & {\color{gray}n/a} & -- & \textbf{6.6} & 526.6 & 182.2 & 80.5 \\
MGH10-1 & -- & -- & {\color{gray}n/a} & -- & -- & -- & -- & -- \\
MGH10-2 & 41.0 & 15.3 & {\color{gray}n/a} & -- & \textbf{1.6} & 91.3 & 40.6 & 15.0 \\
Lanczos1-1 & 78.9 & 19.4 & {\color{gray}n/a} & 46.8 & \textbf{2.0} & 131.9 & 43.0 & 15.4 \\
Lanczos1-2 & 28.9 & 11.3 & {\color{gray}n/a} & 46.4 & \textbf{0.2} & 112.8 & 28.3 & 11.5 \\
NCR, $n=6$ & 139.0 & 41.6 & -- & -- & \textbf{5.1} & 181.7 & 112.2 & 42.3 \\
NCR, $n=8$ & 1306.7 & 536.6 & -- & -- & \textbf{38.9} & 1088.2 & 1420.4 & 593.0 \\
Soft Bellman & 3.7 & 3.4 & -- & 173.0 & \textbf{0.6} & 6.4 & 3.7 & 3.3 \\
Softplus regr. & 54.6 & 54.6 & -- & -- & \textbf{52.4} & 133.9 & 83.1 & 56.1 \\
WDBC logistic, $\mu=0.01$ & 19.0 & \textbf{9.2} & -- & -- & 14.5 & 21.4 & 11.6 & 10.7 \\
WDBC logistic, $\mu=0.0001$ & 15.7 & \textbf{14.5} & -- & -- & 15.2 & 31.8 & 16.9 & 15.2 \\
WDBC $\ell_1$, $\lambda=0.001$ & 255.4 & {\color{gray}n/a} & -- & -- & {\color{gray}n/a} & 608.5 & \textbf{109.9} & {\color{gray}n/a} \\
WDBC $\ell_1$, $\lambda=0.0001$ & -- & {\color{gray}n/a} & -- & -- & {\color{gray}n/a} & -- & \textbf{773.1} & {\color{gray}n/a} \\
Synth. $\ell_1$-logistic & 5713.9 & {\color{gray}n/a} & -- & -- & {\color{gray}n/a} & 7656.2 & \textbf{3042.2} & {\color{gray}n/a} \\
\bottomrule
\end{tabular}

\end{table}

\FloatBarrier

\subsection{Inexact oracles}
\label{app:inexact-experiment}

\begin{figure}[H]
\centering
\includegraphics[width=\textwidth]{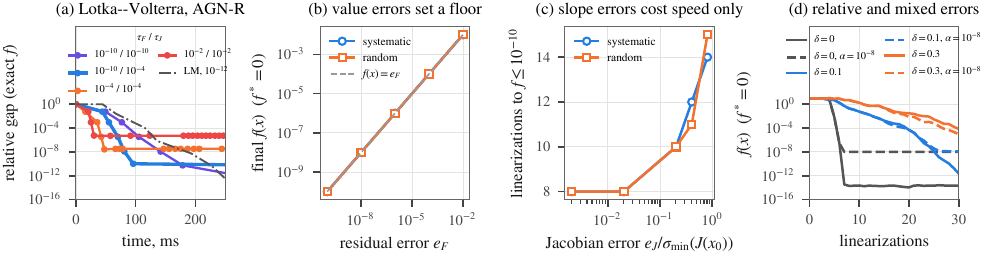}
\caption{Inexact oracles. (a) Lotka--Volterra fit with tolerances $\tau_F/\tau_J$, \algname{AGN-R}, and LM at tolerance $10^{-12}$. (b)
Residual errors $e_F$ set a floor $f\approx e_F$. (c) Jacobian errors below $\sigma_{\min}(J(x_0))$ only increase the number of
linearizations. (d) Relative errors of size $\delta$ leave no floor at the root, and an absolute part $\alpha$ sets one.}
\label{fig:inexact}
\end{figure}

\emph{Results.} In the Lotka--Volterra fit, whose residuals and Jacobians are integrated numerically, the tolerance of the
Jacobian can be raised from $10^{-10}$ to $10^{-4}$ without changing the number of linearizations, while the same tolerance
for the residuals misses the target, as \cref{thm:inexact} predicts (\cref{tab:lv}). Injected Jacobian errors of up to $0.8$
of the smallest singular value raise the number of linearizations from $8$ to at most $15$ and leave no floor, residual
errors leave a floor of their own size, and relative errors leave none at a root (\cref{fig:inexact}).

\emph{Lotka--Volterra model.} The residual compares the logarithms of the model populations with the hare and lynx pelt records
of the Hudson Bay Company for 1900--1920 (21 years, 42 residuals), as distributed with the Stan case study of
\citet{carpenter2018predator}. The six parameters (four rates and two initial populations) are optimized on the log scale. Residuals
are integrated by the DOP853 method with relative tolerance $\tau_F$ and absolute tolerance $10^{-3}\tau_F$, and Jacobians through the
14 forward sensitivity equations with tolerance $\tau_J$. The reference value $\fstar=1.42080$ comes from LM at tolerance $10^{-12}$
from two starts. Each method ran from four starting points with at most 60 linearizations, three times for timing.
\Cref{tab:lv} reports medians over the starts.

\begin{table}[H]
\caption{Lotka--Volterra fit with integration tolerances $\tau_F$ (residuals) and $\tau_J$ (Jacobians). Median over four starts of
the linearizations and milliseconds to relative gap $10^{-8}$ (true $f$), ``--'' if the target is missed from some start, and the
median final relative gap of \algname{AGN-R}. The fastest time is in bold.}
\label{tab:lv}
\centering\small
\begin{tabular}{llrrrr}
\toprule
$\tau_F$ & $\tau_J$ & AGN-R: lin. & AGN-R: ms & GN: ms & final rel. gap \\
\midrule
$10^{-10}$ & $10^{-10}$ & 6 & 220 & 182 & $1.4\mathrm{e}{-}16$ \\
$10^{-10}$ & $10^{-6}$ & 6 & 173 & 145 & $8.8\mathrm{e}{-}16$ \\
$10^{-10}$ & $10^{-4}$ & 6 & 168 & 133 & $1.9\mathrm{e}{-}11$ \\
$10^{-10}$ & $10^{-2}$ & -- & -- & -- & $4.3\mathrm{e}{-}08$ \\
$10^{-6}$ & $10^{-6}$ & 6 & 104 & \textbf{89} & $1.2\mathrm{e}{-}11$ \\
$10^{-4}$ & $10^{-4}$ & -- & -- & -- & $8.4\mathrm{e}{-}09$ \\
$10^{-2}$ & $10^{-2}$ & -- & -- & -- & $4.1\mathrm{e}{-}03$ \\
\bottomrule
\end{tabular}

\end{table}

\emph{Injected errors.} On the soft Bellman residual ($\fstar=0$, $\sigma_{\min}(J(x_0))\approx0.049$) the oracle returns $F+e_F u$ and
$J+e_JG$ with unit $u$ and $\norm G=1$, drawn once (systematic error) or at every call (random error). Relative and mixed errors
use $e_F=\alpha+\delta\norm F$ and $e_J=\delta\norm J$. \algname{AGN-R} ran for 80 linearizations with five seeds. The floor is the median
of the last ten true values.

\FloatBarrier

\subsection{Sketching}

\begin{figure}[H]
\centering
\includegraphics[width=0.85\textwidth]{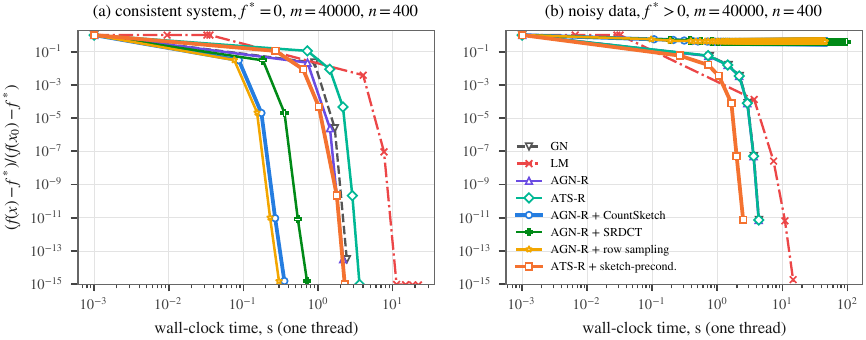}
\caption{Tall softplus regression, relative gap against single-thread wall-clock time. (a) Consistent system: sketch-and-solve
keeps the fast local convergence. (b) Noisy data: every sketch-and-solve variant stalls at a relative gap of about $0.4$, while
sketch-and-precondition converges and is faster than the dense methods.}
\label{fig:sketch}
\end{figure}

The tall softplus regression has $A\in\R^{40000\times400}$ with condition number $100$ and $b=\operatorname{softplus}(Ax_{\rm true})+\nu\xi$, with
$\nu=0$ ($\fstar=0$) or $\nu=0.1$ ($\fstar>0$, reference from LM). All sketches have $l=4n=1600$ rows and are drawn afresh at
every linearization: CountSketch, a subsampled randomized discrete cosine transform, and uniform row sampling for
sketch-and-solve, and CountSketch for sketch-and-precondition. The budget was 500 linearizations and 120\,s.
At a root, sketch-and-solve \algname{AGN-R} is ten times faster than the GN method. For $\fstar>0$ every sketch-and-solve
variant stalls, in line with the floor of order $\eta\fstar$ of \cref{app:sketch}, while sketch-and-precondition converges
(\cref{fig:sketch}).

\FloatBarrier

\subsection{Sampled linearizations}
\label{app:iv-experiment}

\emph{Model.} Nonlinear instrumental-variable regression estimated by the generalized method of moments
\citep{hansen1982large}: a sample is $(z,w,y)$
with instruments $z\sim\mathcal N(0,I_{20})$, regressors $w=\Pi z+v\in\R^{10}$ with $v\sim\mathcal N(0,0.25I)$, and
$y=\operatorname{softplus}(w^{\T}\theta^{*})+e$, where $e=v_1+\epsilon$ is correlated with $w$ and $\epsilon$ is standard Gaussian or Student $t_{1.5}$
(infinite variance). The moment map is $F(\theta)=\E[z(y-\operatorname{softplus}(w^{\T}\theta))]\in\R^{20}$ and $f=\norm F$, so $\fstar=0$ in the
population, and $f$ is evaluated on a fixed sample of $2\cdot10^{5}$ points with the noise-free mean. Jacobian samples do not
involve $y$ and are light-tailed. Every residual sample evaluation and every Jacobian sample evaluation counts toward the
budget of $10^{7}$.

\emph{Method.} The stochastic variant of \algname{AGN-R} (S-AGN-R) draws in iteration $t$ a residual batch of size $b_F=\lceil64\cdot2^{t}\rceil$ and
uses its first $b_J=\lceil b_F/\rho\rceil$ samples ($\rho\in\{1,16\}$) for the Jacobian and for increments. The residual at $x_{t-1}$ is
estimated from the whole batch, by the mean or by the geometric median of 15 block means (Weiszfeld iterations). The values at
$y_t$ and at trial points are this estimate plus small-batch increments $\widehat F_{b_J}(z)-\widehat F_{b_J}(x_{t-1})$, whose samples do not
contain the additive noise. The comparison, the restart and the backtracking are those of \cref{alg:agnr}. S-GN is the same method without extrapolation: it
takes plain GN steps from $x_{t-1}$ with the same batches. Adam \citep{kingma2015adam} minimizes
$\frac12\norm F^{2}$ with the unbiased gradient $\Jhat_{B_1}^{\T}\Fhat_{B_2}$ from two independent batches of 256 samples. Its learning
rate is the best of $\{3\cdot10^{-4},10^{-3},3\cdot10^{-3},10^{-2}\}$ in hindsight ($3\cdot10^{-4}$ for Gaussian and $10^{-3}$ for Student
noise). The sample average approximation (SAA + LM) draws $N\in\{10^{3},3\cdot10^{3},\dots,10^{6}\}$ samples once and runs MINPACK's LM on
their average to convergence, at the cost of $N$ sample evaluations per residual or Jacobian evaluation. Each point of its curve is
one $N$. The online runs use 20 seeds (Adam and SAA + LM, 10 seeds). The iterates of S-AGN-R coincide with those of S-GN up to
rounding on 13 of the 20 seeds with Gaussian noise and on 8 with Student noise. On the other seeds some comparisons succeed and the
trajectories differ, but the final values agree to a relative $2\cdot10^{-10}$, since both methods see the same batches.

\begin{figure}[H]
\centering
\includegraphics[width=\textwidth]{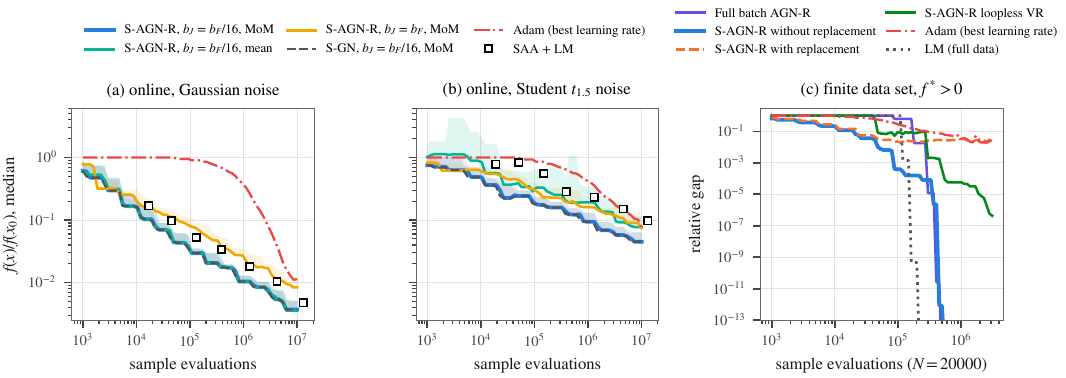}
\caption{Sampled linearizations: median (lines) and $90\%$ quantile (bands) of $f(x)/f(x_0)$ against sample evaluations. (a) Online,
Gaussian noise. (b) Online, Student $t_{1.5}$ noise. (c) Finite data set with $\fstar>0$, relative gap.}
\label{fig:stochastic}
\end{figure}

\emph{Results.} With $10^{7}$ sample evaluations, a Jacobian batch sixteen times smaller than the residual batch lowers the
median error by the factor $2.3$ (\cref{tab:stochastic}, \cref{fig:stochastic}). Acceleration brings no gain in this
regime, in agreement with the lower bound for nondegenerate systems.

\emph{Finite data set.} We use a fixed set of $N=20000$ samples with Gaussian noise. The system is over-identified, so $\fstar>0$, and $\fstar$
comes from LM on the full data. We compare batches without and with replacement ($\rho=16$, batches capped at $N$), the loopless
control variate with a fixed batch of 1000, $\rho=4$ and refresh probability $0.05$ (a full pass at each refresh), \algname{AGN-R} and LM
on the full data, and Adam with the best of the learning rates $\{10^{-3},3\cdot10^{-3},10^{-2}\}$ (three seeds each), with ten seeds and a
budget of $3\cdot10^{6}$ sample evaluations. Sampling without replacement reaches the relative gap $10^{-2}$ after $4.8\cdot10^{4}$ sample
evaluations (median over seeds), full-batch \algname{AGN-R} after $2.8\cdot10^{5}$ and LM after $1.2\cdot10^{5}$. The relative gap $10^{-8}$
takes $4.4\cdot10^{5}$, $3.8\cdot10^{5}$ and $1.6\cdot10^{5}$ evaluations. Sampling with replacement ends at the median relative gap
$2.4\cdot10^{-2}$, the loopless control variate at $4.4\cdot10^{-7}$, and the best Adam run at $1.8\cdot10^{-2}$. The control variate of the code is the first-order
version $F_i(z)-F_i(s)+F(s)$, not the second-order one of \cref{prop:loopless}.

\begin{table}[H]
\caption{Online instrumental-variable regression: $f(x)/f(x_0)$ at the budget of $10^{7}$ sample evaluations over 20 seeds (Adam: 10
seeds, best learning rate in hindsight). Best values in bold.}
\label{tab:stochastic}
\centering\small
\begin{tabular}{lrrrr}
\toprule
 & \multicolumn{2}{c}{Gaussian noise} & \multicolumn{2}{c}{Student $t_{1.5}$ noise} \\
\cmidrule(lr){2-3}\cmidrule(lr){4-5}
Method & median & 90\% quantile & median & 90\% quantile \\
\midrule
S-AGN-R, $b_J$ = $b_F$/16, MoM & $3.71\mathrm{e}{-}3$ & $5.17\mathrm{e}{-}3$ & {\boldmath$4.51\mathrm{e}{-}2$} & {\boldmath$6.35\mathrm{e}{-}2$} \\
S-AGN-R, $b_J$ = $b_F$/16, mean & {\boldmath$3.57\mathrm{e}{-}3$} & {\boldmath$4.97\mathrm{e}{-}3$} & $7.71\mathrm{e}{-}2$ & $1.15\mathrm{e}{-}1$ \\
S-AGN-R, $b_J$ = $b_F$, MoM & $8.43\mathrm{e}{-}3$ & $1.09\mathrm{e}{-}2$ & $7.51\mathrm{e}{-}2$ & $1.11\mathrm{e}{-}1$ \\
S-GN, $b_J$ = $b_F$/16, MoM & $3.71\mathrm{e}{-}3$ & $5.17\mathrm{e}{-}3$ & {\boldmath$4.51\mathrm{e}{-}2$} & {\boldmath$6.35\mathrm{e}{-}2$} \\
Adam (best lr in hindsight) & $1.14\mathrm{e}{-}2$ & $1.52\mathrm{e}{-}2$ & $7.59\mathrm{e}{-}2$ & $1.01\mathrm{e}{-}1$ \\
\bottomrule
\end{tabular}

\end{table}

\FloatBarrier

\subsection{The worst-case convex-like instance}
\label{app:hard-convex}

\Cref{fig:regimes}(a) uses the function $F(x)=\frac L4\bigl(\frac12x^{\T}Ax-x_1\bigr)$ with the tridiagonal matrix
$A=\operatorname{tridiag}(-1,2,-1)$, $n=200$, $L=1$ and $x_0=0$, the worst-case function for first-order methods
\citep{nesterov2018lectures}. It is written as the composition \eqref{eq:problem} with $m=1$, $\phi(u)=u$ and $g=0$. The
model is the tangent plane, which is a minorant, the GN step is $y-\nabla F(y)/H$ and the momentum step is
$v-\nabla F(y)/(Ma)$. All methods start from $H_0=L/8$ with $\theta=0$ and $\sigma=10$. The accelerated prox-linear method
uses the same test and never decreases its curvature. After $1000$ linearizations the gaps relative to the initial gap
are $5.7\cdot10^{-3}$ (GN), $2.9\cdot10^{-5}$ (accelerated prox-linear), $8.1\cdot10^{-6}$ (\algname{AGN}) and
$2.0\cdot10^{-6}$ (\algname{AGN-R}). The script is \texttt{experiments/run\_hard\_convex.py}.

\subsection{Sampled linearizations at a nondegenerate root}
\label{app:root-experiment}

\emph{Problem.} $F(x)=A(x-x^{*})+\frac{c}{2}\,\bigl(B(x-x^{*})\bigr)^{\odot2}$ with $n=m=20$, an orthogonal matrix $B$, the
square taken coordinatewise, $c=0.1$, and a matrix $A$ with singular values equally spaced between $0.3$ and $3$. The
Jacobian $A+c\operatorname{diag}(B(x-x^{*}))B$ is Lipschitz with $L=c$, and $\norm{x_0-x^{*}}=2$, so the smallest
singular value of the Jacobian is at least $0.1$ on the ball around $x^{*}$ through $x_0$. A residual sample is
$F(x)+\xi$ with independent coordinates $\xi_i$ that are standard Gaussian or Student $t_{1.5}$, and a Jacobian sample is
$J(x)+\Xi$ with independent Gaussian entries of standard deviation $0.05$. Thus $\sigma_F=\sqrt{20}$ in the Gaussian case.

\emph{Methods.} All GN variants take plain steps with the curvature $H=2L$. \emph{Growing residual batch, constant
Jacobian batch:} $b_F=256\cdot4^{j}$ in iteration $j$ for Gaussian noise and $256\cdot8^{j}$ for Student noise (the factors
$2^{t/(t-1)}$ for $t=2$ and $t=\frac32$), and $b_J=256$. The Student law has moments of orders strictly below $3/2$.
The factor $8$ uses the endpoint exponent as an experimental choice. \emph{Equal batches:} the same with $b_J=b_F$. \emph{Fixed
batches:} $b_F=1024$, $b_J=256$. For Student noise the residual estimate is the median-of-means selection of
\cref{lem:mom} with $9$ blocks, and for Gaussian noise it is the mean. Stochastic gradient descent minimizes
$\frac12\norm F^{2}$ with the unbiased gradient $\Jhat^{\T}\Fhat$ from independent batches of $20$ samples and the step
size $\eta_0/(1+k/k_0)$; we report the best of the nine combinations
$\eta_0\in\{0.03,0.1,0.2\}$, $k_0\in\{10^{2},10^{3},10^{4}\}$ by the final median ($\eta_0=0.1$ for Gaussian and $0.03$
for Student noise, $k_0=100$ in both cases). The budgets are $2\cdot10^{7}$ residual samples for Gaussian and
$2\cdot10^{6}$ for Student noise, and $2\cdot10^{6}$ for stochastic gradient descent. We use $20$ seeds ($5$ for
stochastic gradient descent).

\begin{figure}[H]
\centering
\includegraphics[width=\textwidth]{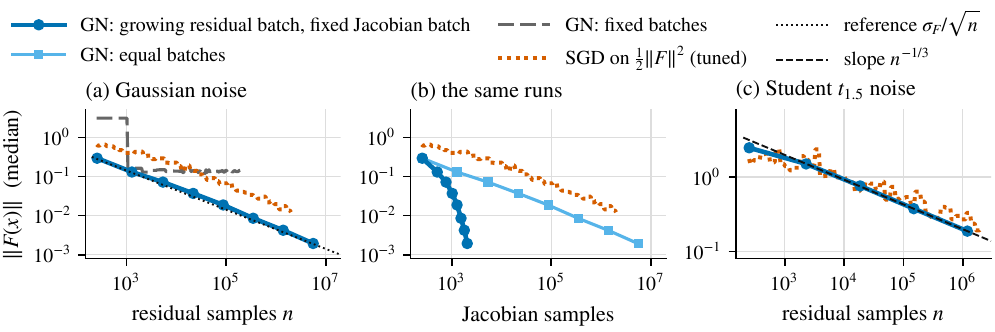}
\caption{Sampled linearizations at a nondegenerate root ($20$ equations, median of $20$ runs). (a)
With residual batches that grow by the factor $4$ the GN method follows the reference
$\sigma_F/\sqrt n$, the error of the mean of $n$ residual samples; with fixed batches it stalls. (b) A constant
Jacobian batch of $256$ samples gives the same accuracy as a growing one. (c) Under Student noise with infinite variance the reference slope is
$n^{-1/3}$.}
\label{fig:sampling}
\end{figure}

\emph{Results.} \Cref{fig:sampling} shows the runs and \cref{tab:root} lists the final values. With Gaussian noise the
GN method with growing residual batches reaches $\norm F=1.95\cdot10^{-3}$ with $5.6\cdot10^{6}$ residual samples and only
$2\cdot10^{3}$ Jacobian samples. Its median residual is between $1.03$ and $1.24$ times $\sigma_F/\sqrt n$ after every
iteration, where $n$ is the number of residual samples used so far; at the end $\sigma_F/\sqrt n=1.89\cdot10^{-3}$.
The last batch contains about three quarters of all samples, and the mean of this batch alone has an error of about
$\sqrt{4/3}\,\sigma_F/\sqrt n$. Tuned stochastic gradient descent reaches $1.2\cdot10^{-2}$ with $2\cdot10^{6}$ samples of
each kind; the GN method is below this value after $3.5\cdot10^{5}$ residual samples and $1.5\cdot10^{3}$ Jacobian
samples. Under Student $t_{1.5}$ noise both methods follow the $n^{-1/3}$ reference slope, and the difference in Jacobian
samples remains. With Student noise the plain mean has a better median than the median of means and a worse maximum over
the seeds ($0.34$ against $0.23$), as expected from an estimator that is not robust. The script is
\texttt{experiments/run\_root\_sampling.py}.

\begin{table}[H]
\caption{Sampled linearizations at a nondegenerate root: $\norm{F(x)}$ at the end of the budget (median and $90\%$
quantile over the seeds) and the numbers of samples used. Best values in bold.}
\label{tab:root}
\centering\small
\begin{tabular}{@{}llcccc@{}}
\toprule
Noise & Method & median & $90\%$ quantile & residual samples & Jacobian samples \\
\midrule
Gaussian & GN, growing residual batch, $b_J=256$ & $1.95\cdot10^{-3}$ & $2.49\cdot10^{-3}$ & $5.59\cdot10^{6}$ & $2.05\cdot10^{3}$ \\
 & GN, equal batches & {\boldmath$1.92\cdot10^{-3}$} & $2.49\cdot10^{-3}$ & $5.59\cdot10^{6}$ & $5.59\cdot10^{6}$ \\
 & GN, fixed batches & $1.29\cdot10^{-1}$ & $1.56\cdot10^{-1}$ & $2.00\cdot10^{5}$ & $4.99\cdot10^{4}$ \\
 & SGD on $\frac12\norm F^{2}$ (tuned) & $1.22\cdot10^{-2}$ & $1.39\cdot10^{-2}$ & $2.00\cdot10^{6}$ & $2.00\cdot10^{6}$ \\
\midrule
Student $t_{1.5}$ & GN, growing residual batch, $b_J=256$ & $1.87\cdot10^{-1}$ & $2.12\cdot10^{-1}$ & $1.20\cdot10^{6}$ & $1.28\cdot10^{3}$ \\
 & GN, growing batch, plain mean & {\boldmath$1.27\cdot10^{-1}$} & $1.61\cdot10^{-1}$ & $1.20\cdot10^{6}$ & $1.28\cdot10^{3}$ \\
 & GN, equal batches & $1.88\cdot10^{-1}$ & $2.12\cdot10^{-1}$ & $1.20\cdot10^{6}$ & $1.20\cdot10^{6}$ \\
 & GN, fixed batches & $1.83\cdot10^{0}$ & $2.37\cdot10^{0}$ & $1.99\cdot10^{5}$ & $5.02\cdot10^{4}$ \\
 & SGD on $\frac12\norm F^{2}$ (tuned) & $2.01\cdot10^{-1}$ & $2.90\cdot10^{-1}$ & $2.00\cdot10^{6}$ & $2.00\cdot10^{6}$ \\
\bottomrule
\end{tabular}

\end{table}

\subsection{Reproduction}

The experiment code is in \texttt{experiments/}. The command \texttt{bash experiments/run\_all.sh} runs all experiments sequentially
(about 30 minutes for the benchmark on our laptop, half of them for the sampled linearizations, and less than ten minutes
for the two additional experiments) and then \texttt{python3 experiments/make\_figures.py},
which writes the plots of this appendix as PDF and SVG and its results tables from the stored results.
\Cref{fig:regimes,fig:sampling} and \cref{tab:summary,tab:root} are written by
\texttt{experiments/make\_main\_figures.py} (\texttt{make figures} runs both scripts), and the two drawings of
\cref{fig:iteration,fig:kappa} are compiled from \texttt{paper/figures/src}. The inequalities of \cref{lem:nd-step,lem:root-step}
are checked numerically by \texttt{experiments/check\_new\_lemmas.py}. The deterministic, sketching and sampling scripts
also accept \texttt{--quick} for a short smoke test that writes separate files. The data files and their checksums are in
\texttt{experiments/data}.

\section{Formal Verification}
\label{app:lean}

The supplementary material contains formal proofs in Lean~4 \citep{moura2021lean} and
mathlib \citep{mathlib2020}. \Cref{tab:lean} groups the proofs by result.
The accompanying verification map gives the individual declarations.

The effective domain of the penalty is represented by a convex set, with a closed epigraph for
its restriction to that set. This also covers penalties whose effective domain is open.
The Taylor estimate uses the feasible segment inside the neighborhood of \cref{ass:standing}.
Separation of the epigraph gives an affine minorant, and the regularized subproblem has a
unique solution. For sampled data, a countable dense subset of the graph of the penalty
gives measurable approximations to the exact minimizer.

The iteration estimates are stated for points satisfying the comparisons of the algorithms.
This permits the same proof to cover both choices in the safeguard and the certified inexact
solves. For sampled roots, the proof follows the deterministic envelope until it reaches
the local regime. The number of samples is summed in reverse order during the local phase,
with the last residual batch indexed first.

\begin{table}[H]
\caption{Mathematical statements checked in the supplementary development.}
\label{tab:lean}
\centering\small
\begin{tabular}{@{}>{\raggedright\arraybackslash}p{0.34\textwidth}>{\raggedright\arraybackslash}p{0.60\textwidth}@{}}
\toprule
Result & Proofs \\
\midrule
Composite model (\cref{lem:basic,lem:pair,lem:backtracking}) &
Taylor estimate on a feasible segment, existence and uniqueness, stationarity, curvature comparisons and the acceptance test. \\
Transfer and acceleration (\cref{thm:transfer-general,thm:accel-general}) &
The accepted point for each safeguard, the two error-bound regimes, the potential inequality and its weighted sum. \\
Restarts and three squares (\cref{thm:restart-general,cor:uniform,lem:ts-defect}) &
Stage lengths and their sum, the quadratic phase, the surrogate defect and the damping equation. \\
Inexact linearizations (\cref{thm:inexact,thm:inexact-adaptive,cor:relative,lem:select}) &
The comparison with any feasible point, perturbation of a surjective Jacobian, the step-length bound, accumulated errors and the selection rule. \\
Sampled linearizations (\cref{lem:finite,lem:mom,prop:batch,prop:loopless}) &
Finite-population variance, moments of independent sums, majority selection, confidence over successive queries and moments of the reference age. \\
Sampled roots (\cref{lem:root-step,thm:root-general}) &
Entry into the local regime, halving of the residual bound, integer batch sizes, failure probability and sample counts. \\
Hidden convexity (\cref{lem:curve-hidden,prop:hidden}) &
Comparison along the inverse image of a line segment and the bounded, quadratic-growth and sharp-growth rates. \\
Sketching (\cref{prop:sketch,lem:gauss,prop:precond}) &
Model distortion, tails of Gaussian row projections, the sphere covering in the intrinsic dimension and the Chebyshev bound for LSQR. \\
Oracle lower bounds (\cref{app:lower}) &
Simulation of a weaker oracle, mixed-error decision trees, two-point testing, blind sketches, adaptive finite-population sampling and reflection of the spherical prior. \\
\bottomrule
\end{tabular}
\end{table}

\paragraph{Build.} The package specifies the Lean toolchain and the mathlib revision. From the
repository root, \texttt{make lean-cache} fetches the compiled dependencies and \texttt{make audit}
builds the development and checks the axioms of its declarations. Both commands use a build
directory outside the source tree. The imported proofs of \citet{yudin2026optimal} include four
files from LongTails \citep{tyurin2026longtails}.

\section{Resources}
\label{app:resources}

\paragraph{Data.} The nine NIST StRD nonlinear regression data files with certified values \citep{nist1999strd}, as
distributed by NIST. The Breast Cancer Wisconsin (Diagnostic) data set of the UCI Machine Learning Repository
\citep{wolberg1995wdbc}, DOI 10.24432/C5DW2B, under the CC~BY~4.0 license. The Hudson Bay lynx and hare records for
1900--1920 in the file distributed with the Stan case study of \citet{carpenter2018predator}. The data files and
their SHA-256 checksums are in \texttt{experiments/data}. All other instances are generated by the code from fixed
seeds.

\paragraph{Software.} Python with NumPy, SciPy and Matplotlib \citep{harris2020array,virtanen2020scipy,
hunter2007matplotlib} for the experiments and figures; the versions are given in \cref{app:experiments}. Lean~4, Lake
and mathlib for the formal proofs (\cref{app:lean}), together with the Lean development of
\citet{yudin2026optimal} and four files of LongTails \citep{tyurin2026longtails}. pdf\TeX{} and Bib\TeX{} with the
ICML 2027 style files for typesetting, and TikZ and Poppler's \texttt{pdftocairo} for the two drawings.

\paragraph{Hardware.} The benchmark of \cref{app:experiments} ran in a single thread on one laptop with an Apple M2
Max processor and 96\,GB of memory and takes about 30 minutes. The two additional experiments ran on a virtual
machine with two cores of an Intel Xeon processor and take less than ten minutes. No GPU or cluster was used.

\section{Open Problems and Future Work}
\label{app:future}

\paragraph{Adaptive methods.} \Cref{alg:agn,alg:agnr} estimate the Jacobian Lipschitz constant by backtracking, and the
bounds of \cref{thm:transfer,thm:accel} hold without knowledge of $\kappa$, $\mu$, $r$ or $\rho$. Three choices still depend on
quantities that are rarely known: the level $\fstar$ of the quarter restarts (\cref{thm:restart}), the allowance
$\beta\ge\eF+\ef+\eJ^{2}/(2c)$ of the inexact test (\cref{thm:inexact-adaptive}), and the batch sizes of \cref{prop:batch}, which depend on
$\sigma_F$, $\sigma_J$ and $\eps$. For the first, restarts can be triggered by the computed model decrease instead of the gap,
or run on a grid of levels as in the sharpness-adaptive schemes of \citet{roulet2020sharpness} and \citet{renegar2022simple};
for the second and the third, the error levels can be estimated from repeated calls or from the spread of the block means.
Whether such rules keep the orders of \cref{tab:det,tab:accuracy} is open.

\paragraph{$(L_0,L_1)$-smoothness.} If $\norm{J(x)-J(y)}\le(L_0+L_1\norm{J(x)})\norm{x-y}$ and $\norm{J}\le G$, then
the Jacobian bound in \cref{ass:standing} holds with $L=L_0+L_1G$. Moreover, the two-sided model bound holds at $y$
with the local constant $L_0+L_1\norm{J(y)}$, so the backtracking of \cref{sec:setting} accepts curvatures of this size.
Bounds in terms of the local constants are open, since the potential of \cref{thm:accel} is normalized by the running maximum
$M_k$, which keeps the largest curvature seen so far. Clipped steps, as for gradient methods \citep{zhang2020why}, and a
potential normalized by a local curvature are two possible routes.

\paragraph{Markov noise.} In \cref{prop:batch} the blocks of the median-of-means estimate are independent. If the samples come
from a Markov chain, as in reinforcement learning, consecutive samples are dependent, and the sample means are biased unless
the chain starts from its stationary law. Ergodic stochastic methods \citep{duchi2012ergodic} and accelerated methods with
Markovian noise \citep{beznosikov2023first} pay a factor of the order of the mixing time in the sample count, and we expect the
same for the batch sizes of \cref{prop:batch}, for example with blocks separated by gaps of a few mixing times. Heavy tails
under Markov sampling need more care, because the moment bound then holds only for the stationary law.

\paragraph{Hidden convexity.} \Cref{prop:hidden} uses hidden convexity only through the curve $u_t$, and
\cref{thm:root} covers the sharp case with $c=F$. Three questions remain. First, for merely hidden convex problems
with sampled linearizations, the inequality \eqref{eq:hidden-step} with errors requires a residual accuracy of the
order $\eps^{2}\mu_c^{2}/(LD^{2})$ in each of $O(LD^{2}/(\mu_c^{2}\eps))$ iterations, which gives a total of order
$\eps^{-5}$ residual samples for finite variance. This does not improve on the order $\eps^{-3}$ that
\citet{fatkhullin2024hidden} prove for stochastic subgradients of $f$, although the two oracles are not comparable,
and we do not know the optimal order for either. Second, the momentum of \cref{alg:agn} is not known to help under
hidden convexity, where the model is not minorizing in the original variables. Third, with a constraint set the
curve $u_t$ stays feasible while the Newton point of \cref{def:leb} may not, and a version of \cref{thm:root} with
constraints is open.

\paragraph{Other directions.} (i) \emph{Total sample count for stationary points.} \Cref{prop:batch} settles the batch
per linearization, and \cref{thm:root} the total number of residual samples at nondegenerate roots. For stationary
points of general problems the optimal total, with batches that grow along the run or with variance reduction as in
\citet{zhang2022stochastic}, is open. (ii)
\emph{Acceleration under relative errors.} For relative errors we prove the transfer regimes (\cref{cor:relative}) but not the
accelerated rate, whose potential accumulates errors additively. (iii) \emph{Compression.} In distributed least squares the
separate accuracies of \cref{thm:inexact} suggest compressing Jacobians with error $O(\eps)$ and residuals with error
$O(\eps^{2}/\bar H)$. The communication complexity of such schemes is open. (iv) \emph{Nonconvex constraints.} Constraints
enter through the convex function $g$. Manifold constraints would need retractions inside the model. (v) \emph{Higher-order
models.} Models that keep second-order information about $F$ could give local convergence of higher order at a higher cost per
step.

\end{document}